\documentclass[10pt]{article}
\usepackage[a4paper,margin=28mm]{geometry}
\usepackage[T1]{fontenc}
\usepackage{lmodern}
\usepackage{amsmath,amssymb,amsthm,mathtools,mathrsfs,booktabs,longtable,array}
\usepackage{microtype}
\usepackage{tikz}
\usepackage[hidelinks]{hyperref}
\hypersetup{pdftitle={Sharp optimal bounding constants of bounded ratios for Lorentzian matrices},pdfauthor={Hao Tang and Larry X.W. Wang}}
\numberwithin{equation}{section}
\newtheorem{theorem}{Theorem}[section]

\newtheorem{lemma}[theorem]{Lemma}
\newtheorem{proposition}[theorem]{Proposition}
\newtheorem{corollary}[theorem]{Corollary}
\newtheorem{conjecture}[theorem]{Conjecture}
\theoremstyle{definition}

\newtheorem{example}[theorem]{Example}
\theoremstyle{remark}
\newtheorem{remark}[theorem]{Remark}
\newcommand{\R}{\mathbb R}
\newcommand{\B}{\mathbb B}
\newcommand{\one}{\mathbf1}

\newcommand{\Z}{\mathbb Z}

\newcommand{\diag}{\operatorname{diag}}
\newcommand{\tr}{\operatorname{tr}}
\newcommand{\rank}{\operatorname{rank}}

\newcommand{\ind}{\mathbf 1}
\newcolumntype{L}[1]{>{\raggedright\arraybackslash}p{#1}}
\allowdisplaybreaks[1]

\title{\Large\bfseries Sharp optimal bounding constants of bounded ratios\\
for Lorentzian matrices}
\author{\normalsize Hao Tang$^{1}$ and Larry X.W. Wang$^{2}$\\[0.4em]
\small $^{1,2}$Center for Combinatorics, LPMC\\
\small Nankai University\\
\small Tianjin 300071, P. R. China\\
\small Email: $^{1}$\texttt{1910105@mail.nankai.edu.cn},\\
\small $^{2}$\texttt{wsw82@nankai.edu.cn}}
\date{}

\begin{document}
\maketitle
\noindent\textbf{Abstract.} Lorentzian matrices appear prominently in scattering problems in quantum field theory and in the theory of mixed
volumes in convex geometry. Bounded ratios of monomials in their entries  can be viewed as generalizations of the classical Alexandrov-Fenchel inequalities for mixed volumes. For two hypermetric types \[h_A(m)=(m-2,1,1,(-1)^{m-1}),\qquad h_B(m)=(-(m-2),-1,1^m),\]we determine the sharp constants \[C_A(m)=4,\qquad C_B(m)=2\left(\frac{m-1}{m-2}\right)^{\binom{m-1}{2}},\]respectively for every $m\ge3$.   The case $m=4$ settles the order $6$ of a conjecture proposed by Huang, Huh, Soskin and Wang. This fact encourages us to conjecture that the optimal bounding constant conjectured by them still holds for hypermetric types. We show that this conjecture is equivalent to $C(u_s)=2^s$ for the unit weights
$u_s=(1^{s+1},(-1)^s)$. Moreover, we demonstrate that \(C(u_s)<(4\sqrt{3})^s\) for every \(s\ge 1\). Finally, we give a lower bound for the optimal bounding constants of pure clique-web ratios.

\medskip
\noindent\textbf{Keywords:} Lorentzian matrices, bounded ratios, optimal bounding constants, hypermetric inequalities, clique-web inequalities.

\medskip
\noindent\textbf{AMS Classification (2020):}
Primary 15A45; Secondary 51M16, 15B48, 26D05.

\section{Introduction}\label{sec:intro}
For an integer $n\ge2$, we denote $\{1,\ldots,n\}$ by $[n]$.
A real symmetric, entrywise nonnegative matrix is called
\emph{Lorentzian} if it has at most one positive eigenvalue.
Denote the set of $n\times n$ Lorentzian matrices by $\mathcal L_n$,
and its subset of matrices with strictly positive entries by
$\mathcal L_n^+$. A geometric example of Lorentzian matrices can be obtained from the
Alexandrov--Fenchel inequality. If $K_1,\ldots,K_n$ and
$L_3,\ldots,L_\nu$ are convex bodies in $\mathbb R^\nu$ where $\nu\ge2$,
then the mixed-volume matrix
\[
 P=(p_{ij})_{i,j=1}^n,\qquad
 p_{ij}=V(K_i,K_j,L_3,\ldots,L_\nu),
\]
is Lorentzian, where $V$ denotes mixed volume~\cite{BH,HHSw,Schneider}. In particular,
\[
 p_{ii}p_{jj}\le p_{ij}^2.
\]
Spectral conditions on a matrix yield multiplicative inequalities
among geometric quantities. Shenfeld and van Handel~\cite{SvH19} used a Bochner-type identity
to explain the common structure of Alexandrov's proofs of the
Alexandrov--Fenchel inequality and its mixed-discriminant analogue.
Calvo Cortes, Frost and Sturmfels~\cite{CCFS} studied related
Lorentzian Gram matrices in the kinematics of particle scattering.

The property of having at most one positive eigenvalue is significant to the theory of Lorentzian polynomials
developed by Br\"and\'en and Huh~\cite{BH}. This class contains
homogeneous stable polynomials with nonnegative coefficients, volume
polynomials of convex bodies and projective varieties, and
basis generating polynomials of matroids. In degree two, a polynomial
$f(x)=\frac12x^TPx$ with nonnegative coefficients is Lorentzian
when its Hessian $P$ has at most one positive eigenvalue.
More generally, the characterization of Lorentzian polynomials uses
this spectral condition for quadratic derivatives together with
$M$-convexity of the support. Consequently, inequalities for Lorentzian
matrices also apply to the Hessian matrices of these quadratic
derivatives.

These developments belong to a broader connection between Hodge-type
relations and log-concavity in combinatorics. Huh and Katz~\cite{HK12}
proved log-concavity of the characteristic-polynomial coefficients
for realizable matroids using intersection theory. Adiprasito, Huh
and Katz~\cite{AHK18} established the hard Lefschetz theorem and
Hodge--Riemann relations for arbitrary matroids, obtaining the
corresponding log-concavity in full generality. Polynomial methods
also lead to quantitative applications: Anari, Oveis Gharan and
Vinzant~\cite{AOV21} used log-concavity and entropy to approximate
the number of matroid bases. Br\"and\'en and Huh~\cite{BH} proved the strongest form
of Mason's conjecture by showing that the homogenized independent-set
generating polynomial of a matroid is Lorentzian. Independently, Anari, Liu, Oveis Gharan and Vinzant~\cite{ALOV24} proved it by completely log-concave polynomials. Br\"and\'en and Leake~\cite{BL26}
extended Lorentzian polynomials to open convex cones, encompassing
Hodge--Riemann relations in degrees zero and one. The Alexandrov--Fenchel inequality involves only a single
$2\times2$ principal submatrix. To study products involving more
entries, we use the following notion of a bounded ratio.

Following \cite[Definition~1.1]{HHSw}, let
$X\subseteq\operatorname{Sym}_n(\mathbb R_{>0})$ be nonempty.
A real exponent vector $\alpha=(\alpha_{ij})_{1\le i\le j\le n}$
is a \emph{bounded ratio} on $X$ if there exists $C_0>0$ such that
\[
 P^\alpha:=\prod_{1\le i\le j\le n}p_{ij}^{\alpha_{ij}}\le C_0
 \qquad\text{for every }P=(p_{ij})\in X.
\]
Denote the set of these exponent vectors by $\operatorname{BR}(X)$.
For $\alpha\in\operatorname{BR}(X)$, its \emph{optimal bounding
constant} is defined by $f_X(\alpha)$, where
\[
 f_X(\alpha):=\inf\{C_0>0:P^\alpha\le C_0\text{ for every }P\in X\}
             =\sup_{P\in X}P^\alpha.
\]

Fallat and Johnson~\cite{FJ00} introduced bounded ratios to study
multiplicative determinantal inequalities. For positive definite matrices, Hall and Johnson~\cite{HJ08}
investigated ratios of products of principal minors and determined
the semigroup of bounded ratios in order four. They obtained inequalities that can not be derived by taking positive
powers of the Hadamard--Fischer inequalities and multiplying them
together and showed that some bounded ratios have optimal
bounding constants greater than one. For totally nonnegative matrices,
Fallat, Gekhtman and Johnson~\cite{FGJ03} studied multiplicative
principal-minor inequalities. Boocher and Froehle~\cite{BF08}
developed factorization results for ratios of products of two
minors of totally positive matrices. Soskin and Gekhtman~\cite{SG25}
proved that the full cone of bounded ratios of minors is polyhedral
and constructed ratios that can not be written as products of
their primitive ratios.
Gekhtman, Greenberg and Soskin~\cite{GGS26} described
the cone of bounded ratios in cluster variables for cluster algebras
of finite type and full rank and proved that every such ratio
is bounded by $1$ on the positive locus.

Yu~\cite{Yu15} described the tropical positive semidefinite cone using
$2\times2$ principal minors, and Baldi and Kummer~\cite{BK} used tropical
duality to characterize bounded ratios on semialgebraic subsets of the
positive orthant. For ternary Lorentzian polynomials with full support,
Bathija, Rohatgi, and Soskin~\cite{BRS} gave an exact optimization
formula for the optimal bounding constants. Chen, Gan, Liu, Wang,
and Wu~\cite{CGLWW26,CGLWW26II} studied arbitrary ternary $M$-convex
supports and determined when ratios from quadratic Hessian slices
generate the full bounded ratio cone.

In the case $X=\mathcal L_n^+$, Huang, Huh, Soskin
and Wang~\cite{HHSw} determined all optimal bounding constants in
order three. The triangular and pentagonal ratios have optimal
bounding constants $2$ and $4$, respectively.

\begin{theorem}[Huang, Huh, Soskin and Wang, {\cite[Theorem A]{HHSw}}]
For every $P=(p_{ij})\in\mathcal L_n$ and every choice of indices
$i,j,k,\ell,r$, the pentagonal inequality holds:
\[
 p_{ij}p_{ik}p_{jk}p_{\ell\ell}p_{\ell r}p_{rr}
 \le4p_{i\ell}p_{j\ell}p_{k\ell}p_{ir}p_{jr}p_{kr}.
\]
The constant $4$ is optimal when the five indices are distinct.
\end{theorem}

On $\mathcal L_n^+$, let $k=\ell$ with $i,j,k,r$ distinct.
After cancellation, the pentagonal ratio is reduced to the triangular ratio $p_{ij}p_{rr}/(p_{ir}p_{jr})$.  A bounded ratio is called integral if all the entries are integers. An integral
bounded ratio on $X$ is called primitive if it is the primitive integral generator of an extremal
ray of $BR(X)$. It is mentioned in \cite{HHSw} that up to relabeling, there are $4$ primitive bounded ratios for order six.

For the following reduction, assume that $X$ is nonempty and $DXD=X$ for every positive
diagonal matrix $D=\diag(c_1,\ldots,c_n)$. This condition holds for
$X=\mathcal L_n^+$, since $P\mapsto DPD$ preserves inertia and
entrywise positivity. We extend $\alpha$ symmetrically by setting
$\alpha_{ji}=\alpha_{ij}$ for $i<j$. Under this action, the monomial
associated with an exponent vector transforms as
\[
(DPD)^\alpha
=\prod_{i\le j}(c_ic_jp_{ij})^{\alpha_{ij}}
=P^\alpha\prod_{i=1}^n c_i^{\sigma_i(\alpha)},
\qquad
\sigma_i(\alpha):=2\alpha_{ii}+\sum_{j\ne i}\alpha_{ij}.
\]
For $c_j=1$ with $j\ne i$, we have
$(DPD)^\alpha=P^\alpha c_i^{\sigma_i(\alpha)}$.
If $\sigma_i(\alpha)>0$, the monomial is unbounded as $c_i\to\infty$.
If $\sigma_i(\alpha)<0$, it is unbounded as $c_i\to0^+$.
Since $DPD\in X$ in both cases, boundedness forces
\begin{equation}\label{scalingaction}
2\alpha_{ii}=-\sum_{j\ne i}\alpha_{ij}
\qquad(1\le i\le n).
\end{equation}
Conversely, \eqref{scalingaction} makes the monomial invariant under
positive diagonal scaling.
\par
Moreover, every scaling orbit has a unique representative with diagonal entries
equal to $1$. Equivalently, setting
\[
D_P=\diag(p_{11}^{-1/2},\ldots,p_{nn}^{-1/2}),\qquad
\widehat P=D_PPD_P,\qquad
\widehat p_{ij}=\frac{p_{ij}}{\sqrt{p_{ii}p_{jj}}},
\]
leads to $\widehat P\in\underline X:=\{Q\in X:q_{ii}=1\text{ for all }i\}$.
The requirement $c_i^2p_{ii}=1$ uniquely determines each positive $c_i$.
For the set $X$ which is invariant under positive diagonal scaling, we define the reduced bounded-ratio
cone and its optimal bounding constants by
\[
\begin{split}
\underline{\operatorname{BR}}(X)
&:=\left\{\beta\in\R^{\binom n2}:
      \sup_{Q\in\underline X}\prod_{i<j}q_{ij}^{\beta_{ij}}<\infty\right\},\\
\underline f_X(\beta)&:=\sup_{Q\in\underline X}
                                 \prod_{i<j}q_{ij}^{\beta_{ij}}.
\end{split}
\]
Let $\pi$ be the projection onto the off-diagonal exponents. Given
$\beta=(\beta_{ij})_{i<j}$, we extend it uniquely to $\alpha$ by
setting $\alpha_{ij}=\beta_{ij}$ for $i<j$ and using
\eqref{scalingaction} for each diagonal exponent. Then
\[
\prod_{i<j}\widehat p_{ij}^{\beta_{ij}}
=\left(\prod_{i<j}p_{ij}^{\alpha_{ij}}\right)
  \prod_i p_{ii}^{-\frac12\sum_{j\ne i}\alpha_{ij}}
=P^\alpha.
\]
Since the normalization map $P\mapsto\widehat P$ is
onto $\underline X$, we have
\[
\pi:\operatorname{BR}(X)\xrightarrow{\ \sim\ }
      \underline{\operatorname{BR}}(X),\qquad
f_X(\alpha)=\underline f_X\bigl(\pi(\alpha)\bigr).
\]
\par
For Lorentzian matrices, the characterization of bounded ratios can be expressed in terms of the cut cone. For $S\subseteq[n]$, we denote its cut vector by $\delta(S)$ with coordinates
\[
\delta(S)_{ij}=
\begin{cases}
1, & \text{if exactly one of } i,j \text{ belongs to } S,\\
0, & \text{otherwise}.
\end{cases}
\] The cone generated by these
vectors is denoted by $\operatorname{Cut}_n$, i.e.
\[
 \operatorname{Cut}_n=\operatorname{Cone}\{\delta(S):S\subseteq[n]\}
 \subseteq\mathbb R^{\binom n2}.
\]
Huang, Huh, Soskin, and Wang~\cite{HHSw} identified the cone of reduced
bounded-ratios with the polar of the cut cone.
\begin{theorem}[Huang, Huh, Soskin, and Wang, {\cite[Theorem B]{HHSw}}]
The cone of reduced bounded ratios is the polar of the cut cone:
\[
\underline{\operatorname{BR}}(\mathcal L_n^+)
=\left\{\beta\in\mathbb R^{\binom n2}:
 \sum_{i<j}\beta_{ij}\xi_{ij}\le0
 \text{ for every }\xi\in\operatorname{Cut}_n\right\}.
\]
In particular, $\operatorname{BR}(\mathcal L_n^+)$ is a finitely
generated integral polyhedral cone.
\end{theorem}

The facet inequalities of $\operatorname{Cut}_n$ determine
the extremal rays of the cone of reduced bounded ratio. The theory of geometry of cut cones and
their facet classes is developed by Deza and
Laurent~\cite{DL}. Primitive bounded ratios can be listed by identifying the facets of the cut cone. However, the optimal bounding constant for each ratio can not be determined in this way.

A reduced bounded ratio on $\mathcal L_n^+$ is called normalized if the sum of its coordinates is $-1$. For reduced bounded ratios, Huang, Huh, Soskin and Wang proposed the following conjecture.
\begin{conjecture}[Huang, Huh, Soskin and Wang, {\cite[Conjecture 1.10]{HHSw}}]\label{conj:reduced}
The optimal bounding constant for any normalized reduced bounded ratio on $\mathcal L_n^+$ is at most $2$.
\end{conjecture}
Recently, Baldi and Kummer~\cite[Section~3]{BK} gave a counterexample to this conjecture of order $7$, which corresponds to a non-hypermetric clique-web facet of the cut cone. However, the case for order $6$ is still open.

One of the main objectives of  this paper is to verify Conjecture~\ref{conj:reduced} in the order $6$. To prove it, it suffices to consider the following two primitive ratio types represented by
\begin{equation}\label{eq:R1}
 \mathcal R_1(P)=
 \frac{p_{11}p_{12}^2p_{13}^2p_{23}p_{44}p_{45}p_{46}p_{55}p_{56}p_{66}}
 {p_{14}^2p_{15}^2p_{16}^2p_{24}p_{25}p_{26}p_{34}p_{35}p_{36}}
\end{equation}
and
\begin{equation}\label{eq:R2}
 \mathcal R_2(P)=
 \frac{p_{11}^3p_{12}^2p_{22}p_{34}p_{35}p_{36}p_{45}p_{46}p_{56}}
 {p_{13}^2p_{14}^2p_{15}^2p_{16}^2p_{23}p_{24}p_{25}p_{26}}.
\end{equation}
Their optimal bounding constants are left open in
\cite{HHSw}. Recall that for $h\in\mathbb Z^n$ with $\sum_i h_i=1$, the associated
hypermetric exponent vector is defined by $\alpha(h)=(\alpha_{ij}(h))_{1\le i\le j\le n}$, where
\[
 \alpha_{ij}(h)=
 \begin{cases}
 h_i(h_i-1)/2, & i=j,\\
 h_i h_j, & i<j.
 \end{cases}
\]
We denote the corresponding monomial function by
\[
 R_h(P)=\prod_i p_{ii}^{h_i(h_i-1)/2}\prod_{i<j}p_{ij}^{h_i h_j}.
\]
For the first hypermetric type, we denote its weight vector and optimal bounding constant by
$h_A(m)=(m-2,1,1,\underbrace{-1,\ldots,-1}_{m-1\text{ entries}})$
and $C_A(m)=\sup_{P\in\mathcal L_{m+2}^+}R_{h_A(m)}(P)$ respectively. In this way, \eqref{eq:R1} is the first hypermetric type with $m=4$.
In the following theorem, we determine $C_A(m)$ in every order.

\begin{theorem}\label{thm:main}
For every integer $m\ge3$ and $P\in\mathcal L_{m+2}^+$,
\begin{equation}\label{eq:optimal}
 R_{h_A(m)}(P)<4,
 \qquad C_A(m)=4.
\end{equation}
\end{theorem}

\par
For the second hypermetric type, we also obtain an explicit formula in
every order. Similarly, we denote its weight vector by
$h_B(m)=(-(m-2),-1,\underbrace{1,\ldots,1}_{m\text{ entries}})$
and its optimal bounding constant by
$C_B(m)=\sup_{P\in\mathcal L_{m+2}^+}R_{h_B(m)}(P)$. Moreover, \eqref{eq:R2} is the second hypermetric type with $m=4$.

\begin{theorem}\label{thm:intro-second}
For every integer $m\ge3$,
\[
 C_B(m)=2\left(\frac{m-1}{m-2}\right)^{\binom{m-1}{2}}.
\]
\end{theorem}

For a nontrivial integral weight vector $h$ whose entries sum to one, denote its negative mass by $s=\sum_{h_i<0}|h_i|$ and let
\[
 d(h)=\frac{\sum_i h_i^2-1}{2},\qquad
 C(h)=\sup_{P\in\mathcal L_n^+}R_h(P),\qquad
 F(h)=C(h)^{1/d(h)}.
\]
We denote the unit-weight vector $(1^{s+1},(-1)^s)$ by $u_s$.
Using Theorems~\ref{thm:main} and~\ref{thm:intro-second}, we get
$F(h_A(m))\le2$ and $F(h_B(m))\le2$ for every $m\ge3$.
In order six, these formulas give
\[
 F(h_A(4))=\sqrt2,\qquad F(h_B(4))=(27/4)^{1/4}.
\]
This gives an affirmative answer to the normalized bound in Conjecture~\ref{conj:reduced} of order $6$.  These results above encourage us to propose the conjecture that the optimal bounding constant conjectured by Huang, Huh, Soskin, and Wang still holds for hypermetric
type.
\begin{conjecture}\label{conj:hypermetric-intro}
For every integer $n\ge3$ and every $h\in\Z^n$ satisfying
$\sum_i h_i=1$ and $d(h)>0$, we have
\begin{equation}\label{hyp:conjecture-intro}
 R_h(P)\le2^{d(h)}\quad\text{for all }P\in\mathcal L_n^+.
\end{equation}
\end{conjecture}

By splitting the weights into unit weights, we obtain the following equivalent
formulation. Its proof also yields a comparison that will be used for
the upper bound below.

\begin{proposition}
\label{prop:hyp-equivalence-intro}
The inequality \eqref{hyp:conjecture-intro} holds for every nontrivial integral weight vector if and only if
\begin{equation*}
 C(u
 _s)=2^s\qquad\text{for every integer }s\ge1.
\end{equation*}
If this equality holds, then the following two inequalities arise for every nontrivial vector $h$, which is
\begin{equation*}
 C(h)\le2^s,\qquad F(h)\le2^{s/d(h)}\le2.
\end{equation*}
The last inequality is strict for every $h$ with the condition that $|h_i|\ge2$ for some $1\leq i\leq n$.
\end{proposition}

While Conjecture~\ref{conj:hypermetric-intro} remains open, we obtain the following bound for \(C(u_s)\) by combining a Gaussian integral representation with greedy pairing and Gram matrix estimates. In fact, we can get a lower bound than $4\sqrt{3}$ (about $5.72562$). However, its proof involves extensive tedious details. Thus, we keep the following bound in this paper.

\begin{theorem}\label{uw:thm:main}
For every integer $s\ge1$, we have
\begin{equation}\label{uw:eq:explicit-main}
 2^s\le C(u_s)<(4\sqrt3)^s.
\end{equation}
\end{theorem}

We also consider bounded ratios beyond the hypermetric family.
For the clique-web $CW_n^r$, the corresponding pure-clique web
ratio is denoted by
\begin{equation}\label{cw:ratio}
R_{n,r}(P)=
\frac{
 \displaystyle\prod_{b\in B}p_{bb}^{r+1}
 \prod_{ij\in W_p^r}p_{ij}
 \prod_{\substack{b<c\\b,c\in B}}p_{bc}
}{
 \displaystyle\prod_{\substack{i\in A\\b\in B}}p_{ib}
},
\end{equation}
where $A,B$ and $W_p^r$ are defined in Section~\ref{sec:cw7}.
Denote
its optimal bounding constant by $C_{n,r}:=\sup_{P\in\mathcal L_n^+} R_{n,r}(P)$. We give the exact optimal bounding constant for pure clique-web ratio of order $7$ in the following theorem. However, it still remains open whether normalized reduced bounded ratios admit an
absolute upper bound independent of the matrix order~\cite[footnote~3]{HHSw}.

\begin{samepage}
\begin{theorem}\label{thm:cw7}
The optimal bounding constant for the pure clique-web ratio
$R_{7,1}(P)$ is
\[
C_{7,1}=\Theta^5,
\qquad \Theta=\frac{5+\sqrt5}{4}.
\]
The corresponding normalized optimal bounding constant is
\[
F_{7,1}=\Theta^{5/4}.
\]
\end{theorem}
\end{samepage}

In this case, the sharpness is proved by a construction of a regular pentagram. We extend the construction of seven points to obtain a lower bound for $C_{n,r}$ in arbitrary order $n$ for every $r\ge1$.
\begin{theorem}\label{thm:lower-cwnr}
For integers $q\ge2$ and $r\ge1$ that satisfy
$p=q+2r+1$, $n=p+q=2q+2r+1$,
\begin{equation}\label{eq:cwnr}
 C_{n,r}\ge\max\left\{
 2^{q(r+1)-4}\Theta^5,\,L_{p,r}^{\rm poly}
 \right\},
\end{equation}
where
\[L_{p,r}^{\rm poly}:=
\left[
\frac{p}
{2^{\frac{p-1}{2}}\prod\limits_{d=1}^r(1-\cos(2\pi d/p))}
\right]^p.\]

\end{theorem}

The rest of this paper is organized as follows.
In Section~\ref{sec:r1-proof}, we use disk reduction and estimates at stationary points to prove Theorem~\ref{thm:main} in arbitrary order. In Section~\ref{sec:r2-proof}, we prove
Theorem \ref{thm:intro-second} for every order. In Section~\ref{sec:hypermetric-conjecture}, we reduce the normalized
hypermetric conjecture to unit weights and prove the unconditional bound
in Theorem~\ref{uw:thm:main}. In Section~\ref{sec:cw7},
we prove Theorem \ref{thm:cw7} and establish an insertion theorem, then we obtain lower bounds for clique-web ratios.

\section{The first hypermetric type in arbitrary order}\label{sec:r1-proof}
To prove Theorem~\ref{thm:main}, we use diagonal scaling and a Schur
complement to reduce the problem to determining the supremum of
the function $R_N(c,x)$ defined in \eqref{fa:eq:disk} over
configurations consisting of $m-1$ points in the open unit disk
and two points on the unit circle. We bound the limit superior of
$R_N(c,x)$ at every boundary point of its domain by $4$ and use
first and second variations to rule out any interior maximum
with value at least $4$.
Let $N=m-1$ be the number of negative weights. The order of matrix is
$N+3=m+2$ and
\[
 h_A(N+1)=(N-1,1,1,\underbrace{-1,\ldots,-1}_{N\text{ entries}}).
\]
In particular, $R_{h_A(4)}(P)=\mathcal R_1(P)$ is the sixth-order ratio
in \eqref{eq:R1}.

\subsection{The disk reduction}\label{fa:sec:reduction-boundary}
We consider $\B=\{x\in\R^2:|x|<1\}$ and set
\[
 s=\sqrt{1-c^2},\quad h=c^2,\quad z=s^2,\quad
 v=(c,s),\quad w=(c,-s),\quad x_i=(a_i,b_i),
\]
\[
 q_i=|x_i|^2,\quad \delta_i=1-q_i,\quad
 A_i=1-v\cdot x_i,\quad B_i=1-w\cdot x_i,\quad
 P_i=A_iB_i,\quad K_{ij}=1-x_i\cdot x_j.
\]
For $0<c<1$ and $x=(x_1,\ldots,x_N)\in\B^N$, define
\begin{equation}\label{fa:eq:disk}
 R_N(c,x)=2s^2\prod_i\frac{\delta_i}{P_i}\prod_{i<j}K_{ij}.
\end{equation}

\begin{proposition}\label{fa:prop:reduction}
For $N\ge2$ and $P\in\mathcal L_{N+3}^+$, there exists a configuration $(c,x)\in(0,1)\times\B^N$ satisfying
\begin{equation}\label{eq:RhaN}R_{h_A(N+1)}(P)\le R_N(c,x).\end{equation}
\end{proposition}
\begin{proof}
Let $n=N+3$ and $Q=\Lambda P\Lambda=(q_{ij})$, where
$\Lambda=\operatorname{diag}(\lambda_1,\ldots,\lambda_n)$ with
\[
 \lambda_1=\sqrt{\frac{p_{23}}{p_{12}p_{13}}},\qquad
 \lambda_2=\sqrt{\frac{p_{13}}{p_{12}p_{23}}},\qquad
 \lambda_3=\sqrt{\frac{p_{12}}{p_{13}p_{23}}},\qquad
 \lambda_i=1\quad(i\ge4).
\]
The entry $q_{11}$ is denoted by $\alpha_0$. In the leading $3\times3$ principal block of $Q$,
the Schur complement of $\alpha_0>0$ is negative semidefinite. Since both diagonal entries are positive, we have
$0<\alpha_0<2$.

The entries $q_{22},q_{33}$ have exponent zero in the ratio. Replacing
them by zero preserves the ratio and the number of positive
eigenvalues. The resulting matrix has the form
\[
 \widehat P=\begin{pmatrix}A&B\\ B^{\mathsf T}&D\end{pmatrix},
 \qquad
 A=\begin{pmatrix}\alpha_0&1&1\\1&0&1\\1&1&0\end{pmatrix},
 \qquad B\in\R^{3\times N}.
\]
It is easily seen that $A$ has one positive and two negative
eigenvalues. By the inertia formula for the Schur complement, we have
\[
S=D-H\preceq\mathbf{0},
\]
where $H:=B^{\mathsf T}A^{-1}B$. Now we use the Lorentz inner product on $\mathbb R\times\mathbb R^d$, which is written as
$\langle(t,y),(u,z)\rangle_L=tu-y\cdot z$. A nonzero vector $(t,y)$
is called timelike if $t^2>|y|^2$ and lightlike if $t^2=|y|^2$.
A timelike vector is called unit timelike if $t^2-|y|^2=1$.
A timelike or lightlike vector is said to be future-directed if $t>0$
\cite[Sections~1.1--1.2]{Lopez14}.
Let $c=\sqrt{1-\alpha_0/2}$ and $s=\sqrt{\alpha_0/2}$.
For $v=(c,s)$ and $w=(c,-s)$, we have $1-v\cdot w=\alpha_0$.
Thus, $A$ is the Lorentz Gram matrix of the three vectors
\[
 \ell_1=(\sqrt{\alpha_0},\mathbf{0}),\qquad
 \ell_2=(1,v)/\sqrt{\alpha_0},\qquad
 \ell_3=(1,w)/\sqrt{\alpha_0}
 \quad\text{in }\mathbb R\times\mathbb R^2 .
\]
For $1\le i\le N$, let $b_i=(b_{1i},b_{2i},b_{3i})^{\mathsf T}$
be the $i$th column of $B$, where $b_{ri}$ is the entry of $B$ in row $r$
and column $i$. Let $(c_{1i},c_{2i},c_{3i})^{\mathsf T}=A^{-1}b_i$ and define
\[
n_i=c_{1i}\ell_1+c_{2i}\ell_2+c_{3i}\ell_3.
\]
Since $A_{rs}=\langle\ell_r,\ell_s\rangle_L$, we have
\[
\langle\ell_r,n_i\rangle_L
=\sum_{s=1}^3 A_{rs}c_{si}
=b_{ri}
\qquad (r=1,2,3)
\]
and
\[
  \langle n_i,n_j\rangle_L=b_i^{\mathsf T}A^{-1}b_j=H_{ij}.
\]
The vector $n_i$ can be expressed as $(\tau_i,y_i)$, where $\tau_i$ is its time coordinate
and $y_i\in\mathbb R^2$ is its spatial component. Since
\[
  \langle n_i,n_i\rangle_L=\tau_i^2-|y_i|^2=H_{ii}\ge D_{ii}>0,
\]
the vector $n_i$ is timelike. Moreover, $\ell_1=(\sqrt{\alpha_0},\mathbf{0})$
implies $\sqrt{\alpha_0}\,\tau_i=\langle\ell_1,n_i\rangle_L=b_{1i}>0$.
Thus $n_i$ is future-directed and $\tau_i>|y_i|$.

The entries of $D$ contribute the factor $\prod_{i\le j} D_{ij}$ to the
numerator of the ratio. To compare this product with $\prod_{i\le j}H_{ij}$,
we consider $C(t)=H+tS$ for $0\le t\le1$. There exist Euclidean
vectors $u_i$ with $-S_{ij}=u_i\cdot u_j$ by $-S\succeq\mathbf{0}$. With
$\xi_i(t)=(y_i,\sqrt{t}\,u_i)/\tau_i$, we have
\[
 C_{ij}(t)=\tau_i\tau_j(1-\xi_i(t)\cdot\xi_j(t)),\qquad
 C_{ii}(t)=(1-t)H_{ii}+tD_{ii}>0 .
\]
Hence, $|\xi_i(t)|<1$ and every entry of $C(t)$ is positive. For convenience, we fix $t\in[0,1]$ and abbreviate $\xi_i(t)$ to $\xi_i$. For a Euclidean
vector $v$ and an integer $k\ge1$, denote
\[
v^{\otimes k}=\underbrace{v\otimes\cdots\otimes v}_{k\text{ factors}},
\qquad v^{\otimes 0}=1,
\]
where \[
u\otimes v
:= (u_1v_1,\ldots,u_1v_q,\;\ldots,\;u_pv_1,\ldots,u_pv_q)
\in\mathbb R^{pq}
\qquad (u\in\mathbb R^p,\ v\in\mathbb R^q).
\]The Euclidean inner product on the tensor product is defined on pure
tensors by
\[
\bigl\langle u_1\otimes\cdots\otimes u_k,\,
             v_1\otimes\cdots\otimes v_k\bigr\rangle
=\prod_{r=1}^k (u_r\cdot v_r).
\]
In particular, $\langle \xi_i^{\otimes k},\xi_j^{\otimes k}\rangle
=(\xi_i\cdot\xi_j)^k$. Since $\|\xi_i\|<1$ for every $i$, we have
$|\xi_i\cdot\xi_j|<1$ and
\[
G_{ij}(t)
=\frac{1}{\tau_i\tau_j(1-\xi_i\cdot\xi_j)}
=\sum_{k=0}^{\infty}
  \left\langle
    \frac{\xi_i^{\otimes k}}{\tau_i},
    \frac{\xi_j^{\otimes k}}{\tau_j}
  \right\rangle .
\]
For each integer $k\ge0$, let $M^{(k)}$ be the $N\times N$ matrix
whose $(i,j)$ entry is
\[
M_{ij}^{(k)}
=\frac{(\xi_i\cdot\xi_j)^k}{\tau_i\tau_j}
=\left\langle
  \frac{\xi_i^{\otimes k}}{\tau_i},
  \frac{\xi_j^{\otimes k}}{\tau_j}
 \right\rangle .
\]
It follows that $M^{(k)}$ is the Gram matrix of the vectors
$\xi_i^{\otimes k}/\tau_i$ for $1\le i\le N$. Thus $M^{(k)}$ is positive semidefinite.
Since $|\xi_i\cdot\xi_j|<1$, we conclude that the matrix
\[
G_{ij}(t)
=\frac{1}{\tau_i\tau_j(1-\xi_i\cdot\xi_j)}
=\lim_{K\to\infty}\sum_{k=0}^{K}M_{ij}^{(k)}.
\]
is positive semidefinite.

Since $C_{ij}'(t)=S_{ij}$ and all entries of $C(t)$ are positive, we get
\[
\frac{d}{dt}\log\prod_{i\le j}C_{ij}(t)
=\sum_{i\le j}\frac{S_{ij}}{C_{ij}(t)}
=\frac12\operatorname{tr}(G(t)S)
 +\frac12\sum_i\frac{S_{ii}}{C_{ii}(t)}.
\]
Let $U$ be the
matrix with columns $u_i$ satisfying $-S=U^{\mathsf T}U$. Then,
\[
\operatorname{tr}(G(t)S)
=-\operatorname{tr}\bigl(UG(t)U^{\mathsf T}\bigr)\le0,
\]
since $UG(t)U^{\mathsf T}$ is positive semidefinite. This implies that $\frac{d}{dt}\log\prod_{i\le j}C_{ij}(t)\leq 0 $ for
$0<t<1$. By comparing the products at $C(0)=H$ and $C(1)=D$, we get
\[
\prod_{i\le j}D_{ij}\le\prod_{i\le j}H_{ij}.
\]
With $D$ replaced by $H$ in $\widehat P$, the resulting matrix is the Lorentz Gram matrix of
$\ell_1,\ell_2,\ell_3,n_1,\ldots,n_N$. Note that dividing each vector by its
positive time coordinate preserves the ratio. Expressing the entries of resulting matrix by the normalized vectors $(1,\mathbf{0}),(1,v),(1,w),(1,x_1),\ldots,(1,x_N)$ with
$x_i=y_i/\tau_i\in\B$ and substituting these entries into the ratio, we obtain
\[
 R_{h_A(N+1)}(P)
 \le 2s^2\prod_i\frac{1-|x_i|^2}{(1-v\cdot x_i)(1-w\cdot x_i)}
             \prod_{i<j}(1-x_i\cdot x_j)=R_N(c,x).
\]

Conversely, for $0<r<1$, we assign the vectors
$z_1=\mathbf{0}$, $z_2=rv$, $z_3=rw$ and $z_{3+i}=x_i$ for $1\le i\le N$ and choose \(P_r=(1-z_i\cdot z_j)_{i,j=1}^{N+3}\). Its entries are positive
since \(|z_i|<1\) for every \(i\). For any \(u\in\mathbb R^{N+3}\),
\[
u^\top P_r u
=\sum_{i,j=1}^{N+3}u_i u_j(1-z_i\cdot z_j)
=\left(\sum_{i=1}^{N+3}u_i\right)^2
 -\left\|\sum_{i=1}^{N+3}u_i z_i\right\|^2.
\]
If \(u\in\mathbf 1^\perp\), then \(\sum_{i=1}^{N+3}u_i=0\) and
\[
u^\top P_r u
=-\left\|\sum_{i=1}^{N+3}u_i z_i\right\|^2\le 0.
\]
Thus $P_r\in\mathcal L_{N+3}^+$. By continuity, the ratio $R_{h_A(N+1)}(P_r)$ tends to $R_N(c,x)$ as $r\rightarrow 1$.
\end{proof}

\subsection{Boundary limits and variations}\label{fa:sec:stationary}

At the beginning of this subsection, we establish bounds for the following three products to control the boundary limits in the proof of the main theorem.
\begin{lemma}\label{fa:lem:scalar}
For every finite tuple $\sigma=(\sigma_1,\ldots,\sigma_r)\in[-1,1]^r$,
\begin{equation}\label{fa:eq:scalar-product-bound}
 \mathsf P_r(\sigma):=\prod_{i<j}(1-\sigma_i\sigma_j)\le2,
\end{equation}
with strict inequality if every $\sigma_i\in(-1,1)$.
For $x=(x_1,\ldots,x_r)$ with $x_i\in\overline{\B}$ and
$1\le i\le r$,
\begin{equation}\label{fa:eq:disk-product-bound}
 E(x):=\prod_i(1-|x_i|^2)\prod_{i<j}(1-x_i\cdot x_j)\le1.
\end{equation}
For every unit vector $u$ such that $1-u\cdot x_i>0$ for all $i$,
\begin{equation}\label{fa:eq:pole-product-bound}
 Q_u(x):=\frac{E(x)}{\prod_i(1-u\cdot x_i)}\le2.
\end{equation}
\end{lemma}
\begin{proof}
Let $\lambda=1-\log 2$. For $-1\le v<1$, we have
\[
 -v-\log(1-v)
 =v^2\int_0^1\frac{t}{1-tv}\,dt
 \ge v^2\int_0^1\frac{t}{1+t}\,dt
 =\lambda v^2.
\]
Let $u_i=\sigma_i^2$,
$S=\sum_i u_i$ and $T=\sum_{i<j}u_i u_j$. If $\mathsf P_r(\sigma)=0$, the bound is trivial. Now
assume that $\mathsf P_r(\sigma)>0$ and take logarithms
\[
 \log\mathsf P_r(\sigma)
 \le \frac S2-\lambda T-\frac12\left(\sum_i\sigma_i\right)^2
 \le \frac S2-\lambda T.
\]

Since $S/2-\lambda T$ is affine in each $u_i$ separately, $\frac S2-\lambda T$ on $[0,1]^r$ attains its bound at the vertices of $[0,1]^r$.
At a vertex with $j$ ones, $\frac S2-\lambda T$ has value
$h_j=j/2-\lambda\binom j2\le h_2=\log 2$. Thus $\mathsf P_r(\sigma)\le2$. Equality holds when the only nonzero
coordinates are $1$ and $-1$ with each occurring once.
At every vertex with exactly $j$ coordinates equal to $1$, we have
\[
 T-S+1=\frac{(j-1)(j-2)}{2}\ge 0
\] and\begin{equation}\label{fa:eq:log6}
 \log\mathsf P_r(\sigma)\le S/2-\lambda\max\{S-1,0\}.
\end{equation}

If $|x_i|=1$ for some $i$, then $E(x)=0$.
In this case, $Q_u(x)=0$ whenever its denominator is positive. When $|x_i|<1$ for every $i$, we use
$\langle x_i^{\otimes\ell},x_j^{\otimes\ell}\rangle=(x_i\cdot x_j)^\ell$ to obtain that
\begin{equation}\label{fa:eq:tensor-product}
 \log E(x)
 =-\frac12\sum_{\ell\ge1}\frac1\ell
 \left(\sum_i |x_i|^{2\ell}
       +\left\|\sum_i x_i^{\otimes\ell}\right\|^2\right)
 \le0.
\end{equation}
Hence, $E(x)\le1$. For a unit vector $u$, let $\sigma_i=u\cdot x_i$.
Then, we have $|\sigma_i|\le|x_i|$ and
\[
 \left|\sum_i\sigma_i^\ell\right|
 =\left|\left\langle u^{\otimes\ell},
                \sum_i x_i^{\otimes\ell}\right\rangle\right|
 \le\left\|\sum_i x_i^{\otimes\ell}\right\|.
\]
It follows from \eqref{fa:eq:tensor-product} that $E(x)\le E(\sigma_1u,\ldots,\sigma_ru)$. Hence, we conclude that
\[
 Q_u(x)\le\prod_i(1+\sigma_i)\prod_{i<j}(1-\sigma_i\sigma_j)
 =\mathsf P_{r+1}(-1,\sigma_1,\ldots,\sigma_r)\le2.
\]
\end{proof}

Using the estimates in Lemma~\ref{fa:lem:scalar}, we show that
$\limsup R_N(c,x)\le4$ as $(c,x)$ approaches any boundary point of
$(0,1)\times\B^N$.

\begin{proposition}\label{fa:prop:boundary}
Let $(c_\nu,x^{(\nu)})_{\nu\ge1}$ be a sequence of configurations in
$(0,1)\times\B^N$ whose distance to the boundary of this domain
tends to zero,
\[
  \limsup_{\nu\to\infty} R_N(c_\nu,x^{(\nu)})\le4.
\]
\end{proposition}
\begin{proof}
By compactness, it suffices to consider a sequence converging to a boundary
point $(c_*,x^*)$ of the closed domain. The limits of
poles $v,w$ are denoted by $v_*,w_*$. Let $I$ consist of the indices whose limits equal
either pole and $J$ be the remaining indices. Let $r=|I|$. With
$d=1-v\cdot w=2s^2$ and $\eta_i=\delta_i/P_i$, one has
\begin{equation}\label{fa:eq:pole-bound}
 P_i=s^2\delta_i+(a_i-c)^2,\qquad d\eta_i\le2 .
\end{equation}
We separate the factors with both indices in $I$ and obtain
\[
 R_N(c,x)=R_r(c,x_I)\,E(x_J)
       \prod_{j\in J}\frac{\prod_{i\in I}K_{ij}}{P_j},
 \qquad R_0=d .
\]
For each $i\in I$,
the limit of $K_{ij}$ is $1-x_i^*\cdot x_j^*$. For any two points $y_1,y_2$ in the open disk, we apply the pentagonal inequality
\cite[Theorem~A]{HHSw} to the Lorentz Gram matrix of
$(1,\mathbf{0}),(1,tv),(1,tw),(1,y_1),(1,y_2)$ for $0<t<1$ and let $t\rightarrow1$ to obtain
$R_2(c,(y_1,y_2))\le4$, which is used in the following discussion.

\smallskip
\noindent{\bf Case 1. $0<c_*<1$.}
The limiting poles $v_*$ and $w_*$ are distinct. Since the sequence
approaches the boundary, at least one
$x_i^*$ lies on the unit circle. Moreover, $d\to2(1-c_*^2)>0$. Hence,
all $\eta_i$ are bounded by \eqref{fa:eq:pole-bound}.
If $x_i^*$ lies on the circle away from both poles, then
$\delta_i\to0$ and $P_i$ has a positive limit, leading to $\eta_i\to0$.
If two points $x_i,x_j$ converge to the same pole, then $K_{ij}\to0$.
In either case, $R_N\to0$.

It remains to consider the configurations in which every limit on the
circle is a pole and at most one point converges to each pole.
If $I=\{i\}$, let $u$ be the pole distinct from $x_i^*$. For each
$j\in J$, the factor $K_{ij}$ tends to $1-x_i^*\cdot x_j^*$. Thus, we have
\[
 \frac{K_{ij}}{P_j}\longrightarrow\frac{1}{1-u\cdot x_j^*}.
\]
Since $R_1=d\eta_i\le2$,
\eqref{fa:eq:pole-product-bound} implies
$\limsup R_N(c,x)\le2Q_u(x_J^*)\le4$.
If $I=\{i_1,i_2\}$, we have $K_{i_1j}K_{i_2j}/P_j\to1$ for every $j\in J$. Hence,
$\limsup R_N\le4E(x_J^*)\le4$.

\smallskip
\noindent{\bf Case 2. $c_*=0$.}
The limiting poles are $(0,1)$ and $(0,-1)$.
If there exists an $x_i^*$ lying on the circle, the argument for distinct poles
in Case~1 is still available. Suppose that all $x_i^*$ lie in the open disk.
In this case, one can see $P_i\to1-(b_i^*)^2>0$. Orthogonal projection onto the
vertical axis preserves each $b_i^*$ and does not decrease $E$. By
\eqref{fa:eq:scalar-product-bound},
\[
 \lim R_N
 =\frac{2E(x^*)}{\prod\limits_i(1-(b_i^*)^2)}
 \le 2\prod_{i<j}(1-b_i^*b_j^*)\le4 .
\]

\smallskip
\noindent{\bf Case 3. $c_*=1$.}
Both poles converge to $e=(1,0)$, and $d\to0$. If $I$ is empty, then
every $P_j$ has a positive limit and $R_N\to0$.
We have $P_j\to(1-e\cdot x_j^*)^2$ for $j\in J$ and
$K_{ij}\to1-e\cdot x_j^*$ for each $i\in I$. Thus, $\limsup R_N\le2Q_e(x_J^*)\le4$ holds for $|I|=1$ while $\limsup R_N\le4E(x_J^*)\le4$ holds for $|I|=2$. For $|I|\ge3$, we relabel the points in $I$ in nondecreasing
order of $\epsilon_i=1-a_i$, with indices $1,\ldots,|I|$.
Since $\delta_i\le1-a_i^2$, by \eqref{fa:eq:pole-bound} we get
\[
 \eta_i^{-1}
 \ge s^2+\frac{(a_i-c)^2}{1-a_i^2}
 =\frac{(1-ca_i)^2}{1-a_i^2}
 \ge\frac{\epsilon_i}{2}.
\]
The fraction $(1-ca_i)^2/(1-a_i^2)$ is at least $1$ for $a_i\le0$ and at least
$(1-a_i)/(1+a_i)$ for $a_i\ge0$. Moreover, it follows from $|b_i|\le\sqrt{2\epsilon_i}$ that for $i<j$,
\[
 K_{ij}\le(\sqrt{\epsilon_i}+\sqrt{\epsilon_j})^2\le4\epsilon_j.
\]
Using the bound $R_2\le4$ for the first two points, we obtain
\begin{equation}\label{eq:deletion}
 R_{|I|}(c,x_I)
 \le 4\prod_{j=3}^{|I|}
       \bigl(2\cdot4^{j-1}\epsilon_j^{j-2}\bigr)
 \le 2^{|I|^2-2}\epsilon_{|I|}^{\frac{(|I|-1)(|I|-2)}{2}}.
\end{equation}
Every point in $I$ converges to $e$, hence $\epsilon_{|I|}\to0$ and $R_{|I|}(c,x_I)\to0$.
Since for every $j\in J$, $P_j$ has a positive limit and the remaining
factors in $R_N$ are bounded. Thus $R_N\to0$.
\end{proof}

If \(\sup R_N(c,x)>4\), then the supremum is attained at an interior point
by Proposition~\ref{fa:prop:boundary}. Thus, we examine the necessary
conditions for an interior maximizer of \(F(c,x):=\log R_N(c,x)\) in the rest of this subsection. Throughout the argument, all derivatives are taken with respect
to the \(2N+1\) variables \(c,a_1,b_1,\ldots,a_N,b_N\), where
\(x_i=(a_i,b_i)\). An interior point is called stationary if
\(\nabla F(c,x)=\mathbf{0}\). If \(D^2F(c,x)\preceq \mathbf{0}\) holds, the stationary point is called
a full second-order stationary point.

Let \(k=N-1\), \(a=(a_1,\ldots,a_N)^{\mathsf T}\), and
\(\mathbf 1=(1,\ldots,1)^{\mathsf T}\in\mathbb R^N\).
To express the first-order conditions, let
\[
U=(K_{ij}^{-1})_{i,j=1}^N,\qquad
T=U+\operatorname{diag}(\delta_1^{-1},\ldots,\delta_N^{-1}),\qquad
M=vv^{\mathsf T}+ww^{\mathsf T}-\sum_{i=1}^N x_ix_i^{\mathsf T}.
\]
The diagonal entries of \(M\) are denoted by
\[
M_{aa}=2c^2-\sum_{i=1}^N a_i^2,
\qquad
M_{bb}=2s^2-\sum_{i=1}^N b_i^2.
\]

Since \(K_{ij}=1-x_i\cdot x_j\) and \(|x_i|<1\), one can expand
\(K_{ij}^{-1}\) as a geometric series. For every \(\varpi=(\varpi_1,\ldots,\varpi_N)^{\mathsf T}\in\mathbb R^N\),
we have
\[
\varpi^{\mathsf T}U\varpi
=(\mathbf 1^{\mathsf T}\varpi)^2
 +\sum_{\ell=1}^{\infty}
  \left\|\sum_{i=1}^N \varpi_i x_i^{\otimes\ell}\right\|^2
\ge (\mathbf 1^{\mathsf T}\varpi)^2.
\]
It follows that \(U\succeq\mathbf 1\mathbf 1^{\mathsf T}\).
As each \(\delta_i\) is positive, we obtain
\[
T\succeq \mathbf 1\mathbf 1^{\mathsf T}
+\operatorname{diag}(\delta_1^{-1},\ldots,\delta_N^{-1})\succ \mathbf{0}.
\]

\begin{proposition}\label{fa:lem:stationary}
At every interior stationary point,
\begin{align}
 \sum_i x_i &= v+w=(2c,0), \label{fa:eq:centroid}\\
 T(c\one-a) &= kc\one, \label{fa:eq:horizontal-system}\\
 \mathbf{0} &\prec M\preceq\frac{k-1}{k}I, \label{fa:eq:moment-bounds}
\end{align}
where $N>2$ and $k=N-1$. In particular,
\begin{equation}\label{fa:eq:total-radius}
 \sum_i q_i<2.
\end{equation}
If $h\ge1/2$, then
\begin{equation}\label{fa:eq:horizontal-coordinate}
 a_i<c \qquad (1\le i\le N).
\end{equation}
The identities \eqref{fa:eq:centroid} and \eqref{fa:eq:horizontal-system}
also hold for $N=2$.
\end{proposition}
\begin{proof}
Let $\widetilde F(v,w,x)$ denote $\log R_N(c,x)$ with the pole factor
written as $1-v\cdot w$.
For $y=\tau e$ where $|e|=1$ and $|\tau|<1$, we use the decomposition $u=\alpha e+u_\perp$
with $u_\perp\perp e$ and define
\[
 \phi_y(u)=\frac{(\alpha-\tau)e+\sqrt{1-\tau^2}\,u_\perp}
                   {1-\tau\alpha}.
\]
A direct expansion gives
\[
 1-\phi_y(u)\cdot\phi_y(u')
 =\frac{(1-|y|^2)(1-u\cdot u')}
        {(1-y\cdot u)(1-y\cdot u')}.
\]
Applying this identity to each factor in \eqref{fa:eq:disk}, we obtain
\begin{equation}\label{fa:eq:boost-law}
 \widetilde F(\phi_y(v),\phi_y(w),\phi_y(x))-\widetilde F(v,w,x)=k\log H_N(y),
\end{equation}
where $\phi_y(x)=(\phi_y(x_1),\ldots,\phi_y(x_N))$ and
\[
 H_N(y)=\frac{(1-|y|^2)^{\frac{k-1}{2}}(1-y\cdot v)(1-y\cdot w)}
                  {\prod\limits_i(1-y\cdot x_i)}.
\]
Since $\phi_{\mathbf{0}}(v)+\phi_{\mathbf{0}}(w)=v+w=(2c,0)$ and $c>0$, continuity implies
that $\phi_y(v)+\phi_y(w)\ne\textbf{0}$ for all $y$ sufficiently close to $\textbf{0}$. For all sufficiently small $|\tau|$, choose a
rotation $O_\tau$ about the origin such that
\[
 O_\tau\phi_{\tau e}(v)+O_\tau\phi_{\tau e}(w)
 =\bigl(|\phi_{\tau e}(v)+\phi_{\tau e}(w)|,\,0\bigr).
\]
We apply the same rotation $O_\tau$ to each $\phi_{\tau e}(x_i)$. Thus $O_\tau$ places the two poles symmetrically about the horizontal axis
and preserves all inner products. The resulting curve passes through
the interior stationary point at $\tau=0$. By \eqref{fa:eq:boost-law}, we have
\[
 0=k\left.\frac{d}{d\tau}\log H_N(\tau e)\right|_{\tau=0}
  =k\,e\cdot\left(\sum_{i=1}^N x_i-v-w\right).
\]
Since $e$ is arbitrary and $k>0$, we obtain \eqref{fa:eq:centroid}.

Let $X$ have rows $x_i^{\mathsf T}$. We consider
$p_i^+=(1-v\cdot x_i)^{-1}$ and $p_i^-=(1-w\cdot x_i)^{-1}$.
Differentiation with respect to $x_i$ yields the $i$th row of
\begin{equation}\label{fa:eq:TX-identity}
 TX=p^+v^{\mathsf T}+p^-w^{\mathsf T}.
\end{equation}
By taking the inner product of the $i$th row with $x_i$ and using
$(x_i\cdot x_j)/K_{ij}=K_{ij}^{-1}-1$, we obtain
\begin{equation}\label{fa:eq:T-one}
 T\mathbf1=k\mathbf1+p^++p^- .
\end{equation}

Since $v,w$ are linearly independent, each $x_i$ has unique affine
coordinates relative to $\textbf{0},v,w$. Denote them by $t_i,l_i,r_i$, where
\[
 x_i=l_i v+r_i w,\qquad t_i=1-l_i-r_i=1-a_i/c.
\]
Let $C$ have columns $t,l,r$. Comparing coefficients of $v,w$ in
\eqref{fa:eq:TX-identity} and using \eqref{fa:eq:T-one}, we obtain
\[
 TC=(k\mathbf1,p^+,p^-),\qquad
 C^{\mathsf T}\mathbf1=(k-1,1,1)^{\mathsf T}.
\]
The second identity follows from \eqref{fa:eq:centroid}. The first column of $TC$ yields \eqref{fa:eq:horizontal-system}.

Recall that $v=(c,s)$, $w=(c,-s)$, and $x_i=(a_i,b_i)$. Define
\[
 Z=\begin{pmatrix}
  0&0\\
  c&s\\
  c&-s\\
  a_1&b_1\\
  \vdots&\vdots\\
  a_N&b_N
 \end{pmatrix},
 \qquad
 \eta=(k,1,1,\underbrace{-1,\ldots,-1}_{N})^{\mathsf T}.
\]
The rows of $Z$ and the entries of $\eta$ are indexed in the order
$0,+,-,1,\ldots,N$. Let $H=(-C\mid I_N)$ and
\[
 \Omega=H^{\mathsf T}TH
 =\begin{pmatrix}
    C^{\mathsf T}TC & -C^{\mathsf T}T\\
    -TC & T
   \end{pmatrix}.
\]
Since $T\succ\mathbf{0}$, we have $\Omega\succeq\mathbf{0}$. The identities
$t_i+l_i+r_i=1$ and $x_i=l_i v+r_i w$ imply
$H\mathbf1_{N+3}=\textbf{0}$ and $HZ=\textbf{0}$, respectively.
Hence, we have that $\Omega\mathbf1_{N+3}=\textbf{0}$ and $\Omega Z=\textbf{0}$.

For distinct indices $a,b$, we claim that
\[
 \bigl(1-(ZZ^{\mathsf T})_{ab}\bigr)\Omega_{ab}=\eta_a\eta_b,
\]
where $(ZZ^{\mathsf T})_{ab}$ is the inner product of rows $a$ and $b$
of $Z$. If at least one of $a,b$ belongs to $\{1,\ldots,N\}$, the
claim follows from the entries of $T$ and $TC=(k\mathbf1,p^+,p^-)$.
The first column of $C^{\mathsf T}TC$ is
$kC^{\mathsf T}\mathbf1=k(k-1,1,1)^{\mathsf T}$, which yields
$\Omega_{0+}=\Omega_{0-}=k$. By symmetry, it remains to compute
the entry $\Omega_{-+}=r^{\mathsf T}Tl=r^{\mathsf T}p^+$.

Let $d=1-v\cdot w$. Multiplying $1-v\cdot x_i=t_i+d r_i$ by
$p_i^+=(1-v\cdot x_i)^{-1}$ and summing over $i$, we obtain
\[
 N=t^{\mathsf T}p^++d\,r^{\mathsf T}p^+.
\]
Since $t^{\mathsf T}p^+=(Tt)^{\mathsf T}l=k\mathbf1^{\mathsf T}l=k$
and $N-k=1$, we have
\[
 \Omega_{-+}=r^{\mathsf T}p^+
 =\frac{N-k}{d}=\frac{1}{1-v\cdot w}.
\]
This proves the claim for all distinct indices.

Let $D_1$ and $D_2$ be the diagonal matrices formed from the first
and second columns of $Z$, respectively, i.e.,
\[
 D_1=\operatorname{diag}(0,c,c,a_1,\ldots,a_N),\qquad
 D_2=\operatorname{diag}(0,s,-s,b_1,\ldots,b_N).
\]
For any indices $a,b$, we have
\[
 \left(\Omega-\sum_{j=1}^2D_j\Omega D_j\right)_{ab}
 =\bigl(1-(ZZ^{\mathsf T})_{ab}\bigr)\Omega_{ab}.
\]
For $a\ne b$, this entry equals $\eta_a\eta_b$. For $a=b=0$, it equals $\Omega_{00}=k(k-1)$.
For the indices $+$ and $-$, the diagonal entries of
$\Omega-D_1\Omega D_1-D_2\Omega D_2$ are
$(1-|v|^2)\Omega_{++}$ and $(1-|w|^2)\Omega_{--}$, respectively.
Both of them are equal to zero, since $|v|=|w|=1$.
For $a=b=i$ with $1\le i\le N$, the corresponding entry equals
\[
 (1-|x_i|^2)T_{ii}=\delta_i\,\frac{2}{\delta_i}=2.
\]
Thus, every diagonal entry equals $\eta_a^2-\eta_a$ and
\begin{equation}\label{fa:eq:stress-displacement}
 \Omega-\sum_{j=1}^2 D_j\Omega D_j
 =\eta\eta^{\mathsf T}-\operatorname{diag}(\eta).
\end{equation}

Let $\Omega_{\widehat{0}}$ and $D_{j,\widehat{0}}$ denote the principal
submatrices obtained by deleting row $0$ and column $0$ from $\Omega$
and $D_j$, respectively. Let $Z_{\widehat{0}}$ denote $Z$ with row $0$
deleted, and let $\eta_{\widehat{0}}$ denote $\eta$ with its entry at
index $0$ deleted. Since row $0$ of $Z$ is zero and $\eta_0=k$, the
off-diagonal formula gives $\Omega_{0a}=k\eta_a$ for every $a\ne0$.
Together with $\Omega_{00}=k(k-1)$, this yields
\[
 \Omega=
 \begin{pmatrix}
  k(k-1) & k\eta_{\widehat{0}}^{\mathsf T}\\
  k\eta_{\widehat{0}} & \Omega_{\widehat{0}}
 \end{pmatrix}.
\]
Since $\Omega\succeq\mathbf{0}$ and $k>1$, the Schur complement of $k(k-1)$
satisfies
\[
 \Omega':=\Omega_{\widehat{0}}
 -\gamma\eta_{\widehat{0}}\eta_{\widehat{0}}^{\mathsf T}\succeq\mathbf{0},
 \qquad \gamma=\frac{k}{k-1}.
 \]
By \eqref{fa:eq:centroid}, we have
\[
 \eta_{\widehat{0}}^{\mathsf T}Z_{\widehat{0}}
 =\left(v+w-\sum_{i=1}^N x_i\right)^{\mathsf T}=\mathbf{0}.
\]
Since $z_0=\mathbf{0}$, the rows of $\Omega Z=\mathbf{0}$ indexed by $a\ne0$
give $\Omega_{\widehat{0}}Z_{\widehat{0}}=\mathbf{0}$. Hence,
\[
 \Omega'Z_{\widehat{0}}
 =\Omega_{\widehat{0}}Z_{\widehat{0}}
 -\gamma\eta_{\widehat{0}}
   \bigl(\eta_{\widehat{0}}^{\mathsf T}Z_{\widehat{0}}\bigr)
 =\mathbf{0}.
\] Since each $D_j$ is diagonal, we have
\begin{equation}\label{fa:eq:reduced-stress}
 \Omega'-\sum_{j=1}^2 D_{j,\widehat{0}}\Omega'D_{j,\widehat{0}}
 =-\frac{\eta_{\widehat{0}}\eta_{\widehat{0}}^{\mathsf T}}{k-1}
  -\operatorname{diag}(\eta_{\widehat{0}})
  +\gamma\sum_{j=1}^2
   (D_{j,\widehat{0}}\eta_{\widehat{0}})
   (D_{j,\widehat{0}}\eta_{\widehat{0}})^{\mathsf T}.
\end{equation}
Combining with
$\eta_{\widehat{0}}^{\mathsf T}Z_{\widehat{0}}=\mathbf{0}$ and
$\sum_{j=1}^2(Me_j)(Me_j)^{\mathsf T}=M^2$, we obtain
\[
 M-\gamma M^2
 =\sum_{j=1}^2
 (D_{j,\widehat{0}}Z_{\widehat{0}})^{\mathsf T}
 \Omega'(D_{j,\widehat{0}}Z_{\widehat{0}})\succeq\mathbf{0}.
\]
Thus, every eigenvalue $\lambda$ of $M$ satisfies
$\lambda(1-\gamma\lambda)\ge0$. Since $\gamma>0$, it follows that
$0\le\lambda\le\gamma^{-1}$ and
$\mathbf{0}\preceq M\preceq\gamma^{-1}I_2$. To prove that $M$ is positive definite, we need to exclude a zero eigenvalue. Suppose that $Me=\mathbf{0}$ for some nonzero vector $e\in\mathbb R^2$. Let $g_a=e\cdot z_a$ for each index $a$. Since $g=Ze$ and $HZ=\mathbf{0}$, we have $Hg=\mathbf{0}$. By
\eqref{fa:eq:centroid},
$\eta^{\mathsf T}g=e\cdot(v+w-\sum_{i=1}^N x_i)=0$.
Thus, by \eqref{fa:eq:stress-displacement} we get
\begin{equation}\label{fa:eq:quad}
 \sum_{j=1}^2(HD_jg)^{\mathsf T}T(HD_jg)
 =g^{\mathsf T}\operatorname{diag}(\eta)g
 =e^{\mathsf T}Me=0.
\end{equation}
It follows from positive definiteness of $T$ that $HD_jg=\mathbf{0}$ for $j=1,2$. Thus, we have
$g_i x_i=l_i g_+v+r_i g_-w$ for every $i$. It follows that $l_i(g_i-g_+)=r_i(g_i-g_-)=t_i g_i=0$.

If $g_+\ne g_-$, then at least one of $g_+$ and $g_-$ is nonzero.
Without loss of generality, assume that
$g_+\ne0$. Since $\sum_{i=1}^N l_i=1$, there exists an index $i$ with
$l_i\ne0$. The identity $l_i(g_i-g_+)=0$ implies $g_i=g_+$.
Thus $g_i\ne0$ and $g_i\ne g_-$. We have $t_i=r_i=0$ from $t_i g_i=0$ and
$r_i(g_i-g_-)=0$. It follows that $l_i=1$ and $x_i=l_i v+r_i w=v$, which contradicts
$|x_i|<1$.

Otherwise, $g_+=g_-\ne0$, where the nonzero value follows from that fact that $v,w$ span the plane.
If $t_i\ne0$, then $l_i=r_i=0$, hence $x_i=\mathbf{0}$ and
$t_i=1$. If $t_i=0$, then $a_i=c$. By \eqref{fa:eq:centroid}, there are exactly two
rows with $a_i=c$. At either of them $(Tt)_i=N-2$ in view of $T_{ij}=1$
for each $x_j=\mathbf{0}$. This contradicts $Tt=k\mathbf1$. Hence,
$M\succ\mathbf{0}$ and $\sum_i q_i=2-\operatorname{tr}M<2$.

Now we suppose that $h\ge1/2$. From the $i$th row of \eqref{fa:eq:T-one}, we have
\[
 \sum_{j\ne i}\frac1{K_{ij}}
 = k+\frac{2(1-ca_i)}{P_i}-\frac2{\delta_i}
 = k+\frac{2(c-a_i)(a_i-cq_i)}{\delta_iP_i}.
\]
By \eqref{fa:eq:centroid}, we have
\[
\sum_{j\ne i}K_{ij}
=k-x_i\cdot\bigl((2c,0)^{\mathsf T}-x_i\bigr)
=k-2ca_i+q_i.
\]
Since $K_{ij}>0$, the Cauchy--Schwarz inequality yields
\begin{equation}\label{fa:eq:stationary-cauchy}
k+\frac{2(c-a_i)(a_i-cq_i)}{\delta_iP_i}
=\sum_{j\ne i}\frac1{K_{ij}}
\ge\frac{k^2}{k-2ca_i+q_i}.
\end{equation}
If $a_i\ge c$, then $a_i-cq_i\ge c(1-q_i)>0$. This implies that the
left-hand side of the inequality above is at most $k$. It follows that
\[
q_i\ge2ca_i\ge2c^2=2h\ge1,
\]
which contradicts $q_i<1$. Thus, $a_i<c$ for every $i$.

\end{proof}

\begin{lemma}\label{fa:lem:variations}
Let $N\ge3$ and $k=N-1$. At a full second-order stationary point,
either $x_i=\mathbf{0}$ or its squared distance
from the origin satisfies
\begin{equation}\label{fa:eq:norm-floor}
q_i=|x_i|^2\ge \rho_k
:=\frac{3k+1-\sqrt{9k^2+2k-7}}{2k}.
\end{equation}
for each $i=1,\ldots,N$.
If all $x_i$ are nonzero, then
\begin{equation}\label{fa:eq:signed-energy}
 Y\ge(k-1)\rho_k+(1-\rho_k)hY^2
\end{equation}
where $Y=M_{aa}/h$.
\end{lemma}
\begin{proof}
At a full second-order stationary point $(c,x)$, the first partial
derivatives of $\log R_N(c,x)$ equals to zero. For each $j=1,\ldots,N$,
the equations for the two coordinates of $x_j=(a_j,b_j)$ are
\begin{align*}
 0
 &=\frac{\partial}{\partial a_j}\log R_N(c,x)
 =-\frac{2a_j}{\delta_j}
  -\sum_{\ell\ne j}\frac{a_\ell}{K_{j\ell}}
  +\frac{c}{1-v\cdot x_j}+\frac{c}{1-w\cdot x_j},\\
 0
 &=\frac{\partial}{\partial b_j}\log R_N(c,x)
 =-\frac{2b_j}{\delta_j}
  -\sum_{\ell\ne j}\frac{b_\ell}{K_{j\ell}}
  +\frac{s}{1-v\cdot x_j}-\frac{s}{1-w\cdot x_j}.
\end{align*}
Since $P_j=(1-c^2)\delta_j+(a_j-c)^2$, the equation for $c$ is
\[
 0=\frac{\partial}{\partial c}\log R_N(c,x)
 =-\frac{2c}{1-c^2}
   +2\sum_{j=1}^N\frac{a_j-cq_j}{P_j}.
\]

Recall that
$q_i=|x_i|^2$ and $\delta_i=1-q_i$. We use the indices
$\alpha\in\{+,-,1,\ldots,N\}$, with
\[
 z_+=v,\qquad z_-=w,\qquad z_j=x_j,\qquad
 \eta_+=\eta_-=1,\qquad \eta_j=-1
 \quad(1\le j\le N).
\]
Let $f_\alpha=(1-x_i\cdot z_\alpha)^{-1}$ and
$f=(f_+,f_-,f_1,\ldots,f_N)^{\mathsf T}$. The variation equations for $x_i$
lead to the vector identity
\[
 \sum_{\alpha\ne i}\eta_\alpha f_\alpha z_\alpha
 =\frac{2x_i}{\delta_i}.
\]
The omitted term is $\eta_i f_i z_i=-x_i/\delta_i$. Hence,
\[
 \sum_\alpha\eta_\alpha f_\alpha z_\alpha
 =\frac{x_i}{\delta_i}.
\]
Taking the inner product with $x_i$ and using
$f_\alpha(x_i\cdot z_\alpha)=f_\alpha-1$, we obtain
\[
 m:=\sum_\alpha\eta_\alpha f_\alpha
 =\sum_\alpha\eta_\alpha+\frac{q_i}{\delta_i}
 =1-k+\frac{q_i}{\delta_i}
 =\delta_i^{-1}-k.
\]

Let $V$ be the matrix with rows $f_\alpha z_\alpha^{\mathsf T}$ and columns $D_{1,\widehat{0}}f$ and $D_{2,\widehat{0}}f$. We have
\[
 Vx_i=f-\mathbf1,\qquad
 V^{\mathsf T}\eta_{\widehat{0}}=\frac{x_i}{\delta_i}.
\]
Since $\Omega'\mathbf1=\mathbf{0}$ and
$\Omega\mathbf1=\mathbf{0}$, we have
\[
 f^{\mathsf T}\Omega'f
 =x_i^{\mathsf T}V^{\mathsf T}\Omega'Vx_i.
\]
Multiplying \eqref{fa:eq:reduced-stress} on the left by
$f^{\mathsf T}$ and on the right by $f$, we obtain
\begin{equation}\label{fa:eq:resolvent-identity}
 \sum_\alpha\eta_\alpha f_\alpha^2
 =-\frac{m^2}{k-1}
  +\frac{kq_i}{(k-1)\delta_i^2}
  +\mathcal E_i,\qquad
 \mathcal E_i
 =\operatorname{tr}\!\left(
   (I_2-x_ix_i^{\mathsf T})V^{\mathsf T}\Omega'V\right)\ge0.
\end{equation}

Let $x^{(i)}(\tau)$ be the tuple obtained from $x$ by replacing
$x_i$ with $(1+\tau)x_i$. Along the curve $x^{(i)}(\tau)$, we have
\[
 \left.\frac{\mathrm d}{\mathrm d\tau}
 \log R_N(c,x^{(i)}(\tau))\right|_{\tau=0}
 =x_i\cdot\nabla_{x_i}\log R_N(c,x)=0.
\]
For the second derivative at $\tau=0$, we obtain
\begin{equation}\label{fa:eq:radial-resolvent}
 H_i
 :=\left.\frac{\mathrm d^2}{\mathrm d\tau^2}
       \log R_N(c,x^{(i)}(\tau))\right|_{\tau=0}=-\frac{q_i(kq_i+k-2)}{(k-1)\delta_i^2}+\mathcal E_i.
\end{equation}
To extend the sum to all $\alpha$, we used
$\eta_i(f_i-1)^2=-q_i^2/\delta_i^2$.

We apply
$\phi_{\frac{k\tau}{k^2-1}x_i}$ to $v$, $w$ and every
$x^{(i)}(\tau)$. For convenience, all the transformed points and poles are rotated by
the same angle to return the poles to symmetric form, as in
\eqref{fa:eq:boost-law}. The resulting configuration is denoted by $(\widetilde c(\tau),\widetilde x(\tau))$. By \eqref{fa:eq:boost-law}, we have
\[
 0
 \ge \left.\frac{\mathrm d^2}{\mathrm d\tau^2}
       \log R_N(\widetilde c(\tau),\widetilde x(\tau))
       \right|_{\tau=0}
 =H_i+\frac{2k^2q_i}{k^2-1}
   -\frac{k^3}{(k^2-1)^2}
    x_i^{\mathsf T}\bigl((k-1)I_2+M\bigr)x_i
 \ge H_i+\frac{k^2q_i}{k^2-1},
\]
where the last inequality follows from
$k((k-1)I_2+M)\preceq(k^2-1)I_2$ and $|x_i|^2=q_i$.

Substituting the expression for $H_i$ from
\eqref{fa:eq:radial-resolvent} into the inequality above, we get
\[
 0\ge \frac{q_i\,p_k(q_i)}{(k^2-1)\delta_i^2}+\mathcal E_i,
 \qquad
 p_k(u)=k^2u^2-k(3k+1)u+k+2.
\]
Since $q_i>0$ and $\mathcal E_i\ge0$, we have $p_k(q_i)\le0$.
The polynomial $p_k(x)$ is strictly decreasing on $x\in[0,1]$. The zero of $p_k(x)$ is exactly $\rho_k$. Thus $q_i\ge\rho_k$, which proves
\eqref{fa:eq:norm-floor}.

It remains to prove \eqref{fa:eq:signed-energy}. Let $t_i=(c-a_i)/c$ and $\mathbf t=(t_1,\ldots,t_N)^{\mathsf T}$.
The first coordinate of \eqref{fa:eq:centroid} gives $\sum_i t_i=k-1$,
while \eqref{fa:eq:horizontal-system} gives $T\mathbf t=k\one$. Moreover, we obtain
\[
\sum_i t_i a_i
=\sum_i a_i-\frac{1}{c}\sum_i a_i^2=cY,
\qquad
\sum_i t_i^2
=\sum_i t_i\left(1-\frac{a_i}{c}\right)=k-1-Y
\]
from $\sum_i a_i=2c,h=c^2$ and
$hY=M_{aa}=2c^2-\sum_i a_i^2$.
Expanding $U_{ij}=(1-x_i\cdot x_j)^{-1}$ gives
\[
\begin{aligned}
\mathbf t^{\mathsf T}U\mathbf t
&=\left(\sum_i t_i\right)^2
 +\left|\sum_i t_i x_i\right|^2
 +\sum_{\ell\ge2}\left\|\sum_i t_i x_i^{\otimes\ell}\right\|^2\\
&\ge (k-1)^2+\left(\sum_i t_i a_i\right)^2
=(k-1)^2+hY^2.
\end{aligned}
\]
Since every $x_i$ is nonzero, we have
$\delta_i=1-q_i\le 1-\rho_k$
by \eqref{fa:eq:norm-floor}. Using $T\mathbf t=k\mathbf1$, we conclude that
\[
k(k-1)=\mathbf t^{\mathsf T}T\mathbf t
=\mathbf t^{\mathsf T}U\mathbf t+\sum_i\frac{t_i^2}{\delta_i}
\ge (k-1)^2+hY^2+\frac{k-1-Y}{1-\rho_k}.
\]
Subtracting $(k-1)^2$ and multiplying by $1-\rho_k$ gives
\[
Y\ge (k-1)\rho_k+(1-\rho_k)hY^2,
\]
as claimed in \eqref{fa:eq:signed-energy}.
\end{proof}

Denote by $x_{\ne\mathbf{0}}=(x_{i_1},\ldots,x_{i_m})$ the tuple obtained from
$x=(x_1,\ldots,x_N)$ by deleting every $x_i=\mathbf{0}$. By substituting $x_i=\mathbf{0}$ into \eqref{fa:eq:disk}, we obtain
$\delta_i=P_i=K_{ij}=1$ for every $j\ne i$. Thus, $R_N(c,x)=R_m(c,x_{\ne\mathbf{0}})$. When the zero points are held fixed, we obtain the gradient
and Hessian of $\log R_m(c,x_{\ne\mathbf{0}})$ by restricting those of $\log R_N(c,x)$
to the remaining variables, including $c$. Thus, we can delete the zero
points at a full second-order stationary point and use $k=m-1$ for the
remaining configuration.

To estimate the logarithmic factors in $R_N(c,x)$, we recall that $h=c^2$ and $z=1-h$.
Set $B(h)=\tfrac12-\log(1-h)-2h$ and $b_0=B(1/2)=\log2-\tfrac12$.
Recall from the proof of Lemma~\ref{fa:lem:variations} that
$t_i=(c-a_i)/c$ is the $i$th component of $\mathbf t$. One can obtain
$\log(\delta_i/P_i)=-\log(z+ht_i^2/\delta_i)$ from $P_i=z\delta_i+(c-a_i)^2$. In the following lemma, we bound
$h(1-\delta_i)+\log(\delta_i/P_i)$ in the range that $3/10\le h\le 1/2$ and
$\tfrac12(1-\delta_i)+\log(\delta_i/P_i)$ in $1/2\le h\le 6/7$
for each $i$.

\begin{lemma}\label{fa:lem:envelopes}
Let $0<\delta\le1$. For $3/10\le h\le1/2$ and $t_i\in\R$, we have
\begin{equation}\label{fa:env:lower-ineq}
 h(1-\delta)-\log\left(z+\frac{ht_i^2}{\delta}\right)
 \le (h-\log z)(1-t_i)+(-h-\log z)t_i(t_i-1),
\end{equation}
with equality only when $t_i=\delta=1$.
For $1/2\le h\le6/7$ and $t_i\ge0$, we have
\begin{equation}\label{fa:env:upper-ineq}
 \frac{1-\delta}{2}-\log\left(z+\frac{ht_i^2}{\delta}\right)
 \le (1/2-\log z)(1-t_i)+B(h)t_i(t_i-1),
\end{equation}
with strict inequality when $t_i>0$ and $t_i\ne1$. Moreover,
\begin{align}
 B(h)&>0 &&(1/2\le h\le6/7),\label{fa:env:B-positive}\\
 \frac{B(h)-b_0}{B(h)}&\le2h-1 &&(1/2\le h\le3/4).\label{fa:env:ratio-bound}
\end{align}
\end{lemma}
\begin{proof}
We introduce a parameter $\lambda$ to express the left-hand side of
\eqref{fa:env:lower-ineq} and \eqref{fa:env:upper-ineq} in the same form \[
\lambda(1-\delta)-\log\left(z+\frac{ht_i^2}{\delta}\right).
\]In detail, set $\lambda=h$ in \eqref{fa:env:lower-ineq} and $\lambda=1/2$ in \eqref{fa:env:upper-ineq}. With $h$, $\lambda$, and $t_i$ fixed, only the left-hand side depends
on $\delta$. We eliminate $\delta$ over
$0<\delta\le1$ by taking its supremum
\[
G_\lambda(t_i)
=\sup_{0<\delta\le1}
\left\{\lambda(1-\delta)
-\log\left(z+\frac{ht_i^2}{\delta}\right)\right\}.
\]
Let $A_\lambda=\lambda-\log z$ and $B_\lambda=A_\lambda-2h$.
We express the right-hand sides of \eqref{fa:env:lower-ineq} and
\eqref{fa:env:upper-ineq} in the common form
\[
Q_\lambda(t_i)=A_\lambda(1-t_i)+B_\lambda t_i(t_i-1).
\]
Since $Q_\lambda(t_i)$ is independent of $\delta$,
it suffices to prove $J_\lambda(t):=G_\lambda(t)-Q_\lambda(t)\le 0$ in each case.

At $t=0$, the supremum of $G_\lambda(0)=A_\lambda$ is approached only
as $\delta\to0^+$. For $0<t\le1$, the choice $\delta=t$ gives
\[
 \lambda(1-t)-\log(z+ht)\le G_\lambda(t)\le A_\lambda.
\]
Hence, $G_\lambda(t)$ is continuous at $t=0$.

For fixed $t>0$, the derivative with respect to $\delta$ is
\[
 \frac{\partial}{\partial\delta}
 \left[\lambda(1-\delta)-\log\left(z+\frac{ht^2}{\delta}\right)\right]
 =-\lambda+\frac{ht^2}{\delta(z\delta+ht^2)}.
\]
This derivative decreases strictly on $0<\delta\le 1$ and is nonnegative
at $\delta=1$ when
\[
 t\ge t_0:=\sqrt{\frac{\lambda z}{h(1-\lambda)}}.
\]
Thus, the unique maximizer is
$\delta=1$ for $t\ge t_0$. For $0<t<t_0$, the unique maximizer
$\delta_\lambda(t)$ lies in $(0,1)$ and satisfies
\[
 t^2=\frac{\lambda z\,\delta_\lambda(t)^2}
           {h(1-\lambda\delta_\lambda(t))}.
\]

Let $p=\sqrt{\lambda h/z}$ and $u=\sqrt{1-\lambda\delta_\lambda(t)}$. Since the partial derivative with respect
to $\delta$ equals zero at $\delta_\lambda(t)$, differentiation with
respect to $t$ yields
\begin{equation}\label{fa:env:free}
 G_\lambda'(t)
 =-\frac{2ht}{z\delta_\lambda(t)+ht^2}
 =-\frac{2\lambda\delta_\lambda(t)}{t}
 =-2pu
 =p^2t-p\sqrt{4+p^2t^2}.
\end{equation}
The function $t\mapsto\sqrt{4+p^2t^2}$ is strictly convex and
$Q_\lambda'$ is affine. This implies that $J_\lambda'=G_\lambda'-Q_\lambda'$
is strictly concave on $(0,t_0)$.

For $t\ge t_0$, substitute the maximizing value $\delta=1$ into
the definition of $G_\lambda(t)$ and get $G_\lambda(t)=-\log(z+ht^2)$.
As $t\rightarrow t_0$, we have $\delta_\lambda(t)\to1$ and the
derivatives of the two expressions for $G_\lambda$ agree at $t_0$.
Consequently,
\begin{equation}\label{fa:env:cap}
 \frac{J_\lambda'(t)}{2}
 =(1-t)\left(B_\lambda-\frac{h(ht-z)}{z+ht^2}\right).
\end{equation}

To determine the sign of $J_\lambda'(t)$, it suffices to show that $B_\lambda>h(1-v)/(2v)$. Let
\[
 D_\lambda(v)=B_\lambda-\frac{h(1-v)}{2v}.
\]
Substituting $z=v^2$ and $h=1-v^2$ into $B_\lambda=\lambda-\log z-2h$
and differentiating $D_\lambda(v)$, we obtain
\[
 2v^2D_\lambda'(v)=
 \begin{cases}
 (v-1)(2v^2+3v-1),&\lambda=h=1-v^2,\\
 (2v-1)(3v-1)(v+1),&\lambda=1/2.
 \end{cases}
\]
For $\lambda=h$, the derivative is negative on $[1/\sqrt2,1)$ and
$D_\lambda(1)=0$. Hence $D_\lambda(v)>0$ throughout $h\in[3/10,1/2]$.
For $\lambda=1/2$, the minimum of $D_\lambda(v)$ on $[1/\sqrt7,1/\sqrt2]$ occurs at
$v=1/2$ and equals $2\log2-11/8$, which implies $B(h)=B_{1/2}>0$ in $h\in[1/2,6/7]$. It follows that $J_\lambda'(t)>0$ for $t_0\le t<1$ and
$J_\lambda'(t)<0$ for $t>1$. Since $G_\lambda(1)=Q_\lambda(1)=0$,
we have $J_\lambda(t)<0$ for $t\ge t_0$ with $t\ne1$ and
\begin{equation}\label{fa:env:endpoints}
 J_\lambda(0)=J_\lambda(1)=J_\lambda'(1)=0,\qquad
 J_\lambda(t_0)\le0,\qquad J_\lambda'(t_0)\ge0.
\end{equation}

It remains to consider $0<t<t_0$. Suppose that there exists $t\in(0,t_0)$ such that $J_\lambda(t)\ge0$. By \eqref{fa:env:endpoints}, there exist $a\in(0,t)$ and
$b\in(t,t_0)$ such that
\[
 J_\lambda'(a)\ge0,\qquad J_\lambda'(b)\le0.
\]
Since $a<b<t_0$ and $J_\lambda'(t_0)\ge0$, strict concavity of
$J_\lambda'$ implies $J_\lambda'(b)>0$, a contradiction.
Hence, $J_\lambda(t)<0$ for $0<t<t_0$.

At $t=0$, the
supremum is not attained for any $\delta>0$. At $t=1$, it is attained
only at $\delta=1$. In $h\in[3/10,1/2]$, $\lambda=h$ and for $t>0$,
\[
 G_\lambda(-t)=G_\lambda(t),\qquad
 Q_\lambda(-t)-Q_\lambda(t)=-4t\log z>0.
\]
Thus, equality in \eqref{fa:env:lower-ineq} holds exactly when $t_i=\delta=1$.

To prove \eqref{fa:env:ratio-bound}, we define
\[
 g(h)=(2h-1)B(h)-(B(h)-b_0)=b_0-2(1-h)B(h).
\]
By $B(3/4)=2b_0$ and
\[
 g''(h)=\frac{2(4h-3)}{1-h}\le0,
\]
we have $g(h)\ge0$ on $[1/2,3/4]$. Thus,
$B(h)-b_0\le(2h-1)B(h)$. Since $B(h)>0$, we get
\[
 \frac{B(h)-b_0}{B(h)}\le 2h-1.
\]
\end{proof}

Using these estimates, we bound $R_N(c,x)$ for small $h$ throughout the open disk.

\begin{proposition}\label{fa:prop:small-angle}
For every $N\ge2$, $(c,x)\in(0,1)\times\B^N$ and $0<h\le1-\exp(1)/4$, it holds that
$R_N(c,x)<4$.
\end{proposition}
\begin{proof}
Let $z=1-h$, $k=N-1$ and
\[
 u_i=\frac{a_i-c}{1-ca_i},\qquad
 \zeta_i=\frac{\sqrt z\,b_i}{1-ca_i},\qquad d_i=1-\zeta_i^2.
\]
Since $d_i-u_i^2=z\delta_i/(1-ca_i)^2>0$, we have
$|u_iu_j|<\sqrt{d_id_j}\le1-\zeta_i\zeta_j$.
Substituting
$a_i=(c+u_i)/(1+cu_i)$ and $b_i=\sqrt z\,\zeta_i/(1+cu_i)$
in \eqref{fa:eq:disk}, we obtain
\begin{equation}\label{fa:eq:outer-transformed-ratio}
 R_N=2z^{\frac{k(k-1)}{2}}\mathsf P_N(\zeta)
 \frac{\prod\limits_i\left(1-\frac{u_i^2}{d_i}\right)
       \prod\limits_{i<j}\left(1-\frac{u_iu_j}{1-\zeta_i\zeta_j}\right)}
      {\prod\limits_i(1+cu_i)^k}.
\end{equation}
Let $s_r=\sum_i u_i^r$ and $Z=\sum_i\zeta_i^2<N$.

A direct computation gives the $r$th term of \[
\log\!\left(
 \frac{\prod\limits_i\left(1-\frac{u_i^2}{d_i}\right)
       \prod\limits_{i<j}\left(1-\frac{u_iu_j}{1-\zeta_i\zeta_j}\right)}
      {\prod\limits_i(1+cu_i)^k}
\right)=
 \sum_{r=1}^{\infty}\frac{1}{r}
 \left[
   -\sum_i\frac{u_i^{2r}}{d_i^r}
   -\sum_{i<j}\frac{u_i^r u_j^r}{(1-\zeta_i\zeta_j)^r}
   +k(-c)^r s_r
 \right],
\]
which can be expressed as
\begin{equation}\label{fa:eq:log1}
 -\frac1{2r}\left[\sum_{i,j}
   \frac{u_i^ru_j^r}{(1-\zeta_i\zeta_j)^r}
      +\sum_i\frac{u_i^{2r}}{d_i^r}\right]+\frac{k(-c)^r}{r}s_r.
\end{equation}
Since
\begin{align}
 \sum_{i,j}\frac{u_i^ru_j^r}{(1-\zeta_i\zeta_j)^r}
 &=s_r^2+\sum_{\ell\ge1}\binom{r+\ell-1}{\ell}
         \Bigl(\sum_i u_i^r\zeta_i^\ell\Bigr)^2\ge s_r^2,
       \label{fa:eq:log2}\\
 \sum_i\frac{u_i^{2r}}{d_i^r}
 &\ge\sum_i\frac{u_i^{2r}}{d_i}\ge\frac{s_r^2}{N-Z},
       \label{fa:eq:log3}
\end{align}
we bound\eqref{fa:eq:log1}
by $k^2h^r(N-Z)/[2r(N+1-Z)]$. After summing over $r\ge1$, we obtain from
\eqref{fa:eq:outer-transformed-ratio} that
\begin{equation}\label{fa:eq:outer-capacity-bound}
 \log R_N\le\log2+\log\mathsf P_N(\zeta)
 +(-\log z)\frac{(N-1)(2-Z)}{2(N+1-Z)} .
\end{equation}
If $Z\ge2$, then the last term is nonpositive and
$\mathsf P_N(\zeta)<2$ by Lemma~\ref{fa:lem:scalar}.
For $Z<2$, by \eqref{fa:eq:log6} we get
\begin{equation}\label{fa:eq:log4}
 \log\mathsf P_N(\zeta)
 \le \frac Z2-(1-\log 2)\max\{Z-1,0\}.
\end{equation}
Thus, the sum of the last two terms in \eqref{fa:eq:outer-capacity-bound} is less than
\[
 \frac Z2-(1-\log2)(Z-1)+(\log2-\tfrac12)(2-Z)=\log2,
\]
which gives the strict bound in both cases.
\end{proof}

Under the stationarity conditions, the same upper bound
on $R_N(c,x)$ also holds at stationary points for $h=1/2$.

\begin{proposition}\label{fa:prop:lower-strip}
At every full second-order stationary point $(c,x)$ with $N\ge3$,
$x_i\ne\mathbf{0}$ for all $i$ and $3/10\le h\le1/2$, we have
\[\log\frac{R_N(c,x)}{4}<-\frac{1}{64}.\]
\end{proposition}
\begin{proof}
Let $u=1-2h\in[0,2/5]$, $Q=\sum_iq_i$, $r_{ij}=x_i\cdot x_j$ and
$M=M_{bb}>0$. The following three equations hold by \eqref{fa:eq:centroid}:
\[\sum_i(1-t_i)=2, \qquad\sum_i t_i(t_i-1)=-Y,\qquad
2\sum_{i<j}r_{ij}=4h-Q.\] Summing \eqref{fa:env:lower-ineq} over the points and using the identities above, we obtain
\begin{equation}\label{fa:eq:log5}
 \sum_i\log\frac{\delta_i}{P_i}\le2(h-\log z)+(h+\log z)Y-hQ.
\end{equation}
For $|r|<1$ and $0\le\tau\le1$, we have $0<1-r\tau\le1+\tau$ and
\[
 -r-\log(1-r)
 =r^2\int_0^1\frac{\tau}{1-r\tau}\,d\tau
 \ge r^2\int_0^1\frac{\tau}{1+\tau}\,d\tau
 =(1-\log 2)r^2\ge\frac{3}{10}r^2.
\]
Applying this bound to $r=r_{ij}$ and using
$2\sum_{i<j}r_{ij}=4h-Q$, one can see
\begin{equation}\label{fa:eq:log7}
 \sum_{i<j}\log(1-r_{ij})
 \le -2h+\frac Q2-\frac{3}{10}\sum_{i<j}r_{ij}^2.
\end{equation}
Substituting \eqref{fa:eq:log5} and \eqref{fa:eq:log7} into \eqref{fa:eq:disk} gives
\[
 \log\frac{R_N(c,x)}4
 \le -\log(2z)+\left(\frac12-h\right)Q
      +(h+\log z)Y-\frac{3}{10}\sum_{i<j}r_{ij}^2.
\]
Substituting $Q=2-hY-M$, $\frac12-h=u/2$, and $2z=1+u$
into this upper bound, we arrive at
\[
 \log\frac{R_N(c,x)}4
 \le u-\log(1+u)-\frac{uM}{2}
     -\frac{3}{10}\sum_{i<j}r_{ij}^2-C(h)Y,
 \qquad C(h)=-h-\log(1-h)+\frac{hu}{2}.
\]

Let $\alpha\ge\beta$ be the eigenvalues of $\sum_i x_i x_i^{\mathsf T}$.
Their sum is $Q<2$, and $\alpha\ge\sum_i b_i^2=1+u-M$. We claim
\begin{equation}\label{fa:eq:pair-loss}
 \sum_{i<j} r_{ij}^2\ge\left(\max\{(u-M),0\}\right)^2.
\end{equation}
To prove it, it suffices to consider $u>M$. In this case $1<\alpha\le Q<2$ and
$\sum_iq_i^2\le1+(Q-1)^2$, expanding the trace of $\bigl(\sum_i x_i x_i^{\mathsf T}\bigr)^2$ leads to
\[
 2\sum_{i<j}r_{ij}^2=\alpha^2+\beta^2-\sum_iq_i^2
 \ge2(\alpha-1)(1-\beta)\ge2(\alpha-1)^2\ge2(u-M)^2 .
\]
For $M\le u$, we have
\[
 \frac{uM}{2}+\frac3{10}(u-M)^2
 =\frac{7u^2}{24}+\frac3{10}\left(M-\frac{u}{6}\right)^2.
\]
It is easily seen that the remaining term $f(u)=u-\log(1+u)-7u^2/24$ increases on $[0,2/5]$. Hence,
\[
 \log\frac{R_N}{4}\le f\left(\frac25\right)-C(h)Y<\frac{1}{50}-C(h)Y .
\]
By \eqref{fa:eq:signed-energy}, $Y\ge(k-1)\rho_k$. For $k\ge3$, since $p_k(\rho_k)=0$ we get
\begin{equation}\label{fa:eq:log8}
 (k-1)\rho_k>\frac{(k-1)(k+2)}{k(3k+1)}\ge\frac13.
\end{equation}
For $k=2$, $p_2(5/16)=1/64>0$ implies $\rho_2>5/16$.
Thus $Y>5/16$ in every case. On the other hand, from the first three terms of the series for
$-\log(1-h)$, the lower bound of $C(h)$ is given by \[C(h)\ge \frac{h(1-h)}{2}+\frac{h^3}{3}\ge\frac{57}{500}.\]
Consequently, \[\log\frac{R_N}{4}<\frac{1}{50}-\frac{57}{500}\frac{5}{16}=-\frac{1}{64}.\]
\end{proof}

\subsection{The proof in arbitrary order}\label{fa:sec:higher-orders}

\begin{proposition}\label{fa:prop:upper-exclusion}
At every full second-order stationary point of $\log R_N(c,x)$ with
$N\ge3$ and $x_i\ne\mathbf{0}$ for all $i$, $h$ satisfies the following bounds
\begin{align}
 h&<6/7       &&(N=3),\label{fa:eq:upper-three}\\
 h&<3/4       &&(N=4),\label{fa:eq:upper-four}\\
 h&<288/385   &&(N\ge5).\label{fa:eq:upper-higher}
\end{align}
\end{proposition}
\begin{proof}
By Proposition \ref{fa:prop:small-angle} and Proposition \ref{fa:prop:lower-strip}, it suffices to consider the case that $h>1/2$. Let $k=N-1$, $t_i=(c-a_i)/c$
and $Y=M_{aa}/h$. With $k=2$ and $Y=M_{aa}/h$, we have
\[
 \sum_i t_i=1,\qquad T\mathbf t=2\one,\qquad
 \sum_i t_i^2=1-Y,\qquad \sum_i t_i a_i=cY
\]
by \eqref{fa:eq:centroid}, \eqref{fa:eq:horizontal-system} and the
definition of $Y$. In particular, $0<Y\le2/3$. Since $U_{ij}=(1-x_i\cdot x_j)^{-1}$,
we deduce from the Cauchy--Schwarz inequality that
\[
\mathbf t^{\mathsf T}U\mathbf t
=\sum_{i,j=1}^3\frac{t_it_j}{1-x_i\cdot x_j}
\ge \frac{(\sum\limits_{i,j=1}^3 t_it_j)^2}
         {\sum\limits_{i,j=1}^3 t_it_j(1-x_i\cdot x_j)}
=\frac{1}{1-\lvert\sum\limits_{i=1}^3 t_ix_i\rvert^2}.
\]
Using $\delta_i\le1-\rho_2$ in \eqref{fa:eq:norm-floor}, we obtain from $2=\mathbf t^{\mathsf T}T\mathbf t
=\mathbf t^{\mathsf T}U\mathbf t+\sum_i t_i^2/\delta_i$ that
\begin{equation}\label{fa:eq:three-full-energy}
 2\ge\frac{1}{1-hY^2}+\frac{1-Y}{1-\rho_2}.
\end{equation}
Suppose that $h\ge 6/7$. Since $1-hY^2>0$, we have
\[
 \frac{1}{1-hY^2}-\frac{91+169hY^2}{100}
 =\frac{(3-13hY^2)^2}{100(1-hY^2)}\ge0.
\]Since $\rho_2>16/51$ and $Y<1$, substituting the preceding bound
into \eqref{fa:eq:three-full-energy} with $h\ge6/7$ gives
\[
 1014Y^2-1020Y+257<0.
\]
The quadratic has positive leading coefficient and negative
discriminant, a contradiction. Hence $h<6/7$.

For $k=3$, we assume $h\ge3/4$. To prove that $a_i>0$ for every $i$,
suppose that $a_i\le0$ for some $i$ and set $\theta=-a_i/c$. Combining \eqref{fa:eq:stationary-cauchy} and
$\delta_iP_i\le(1+h\theta)(1+\theta)$ leads to
\[
 3(q_i+2h\theta)(1+h\theta)\ge2h(\theta+q_i)(3+2h\theta+q_i).
\]
By $h\theta^2\le q_i$, we have
$$(4h-3)q_i+h(4h-1)\theta q_i+2hq_i^2>0.$$
The above two inequalities contradict each other. By \eqref{fa:eq:horizontal-coordinate}, we have
$0<a_i<c$ for every $i$.

Let $\pi_i=(c-a_i)/(2c)$ and
$\boldsymbol{\pi}=(\pi_1,\ldots,\pi_4)^{\mathsf T}$. Set $\mu_4=1-2\sum_i \pi_i^2$.
Using \eqref{fa:eq:centroid} and \eqref{fa:eq:horizontal-system},
we obtain
\[
 0<\pi_i<1/2,\qquad \sum_i \pi_i=1,\qquad
 T\boldsymbol{\pi}=\tfrac32\one,\qquad \sum_i \pi_i a_i=c\mu_4.
\]
Moreover, we have $\mu_4>0$ and $\boldsymbol{\pi}^{\mathsf T}T\boldsymbol{\pi}=3/2$.
To obtain a lower bound for $\boldsymbol{\pi}^{\mathsf T}T\boldsymbol{\pi}$,
we set $D_\delta=\operatorname{diag}(\delta_1^{-1},\ldots,\delta_N^{-1})$.
Using $T=U+D_\delta$, one can see
\[
\boldsymbol{\pi}^{\mathsf T}T\boldsymbol{\pi}
=\boldsymbol{\pi}^{\mathsf T}U\boldsymbol{\pi}
+\sum_{i=1}^4\frac{\pi_i^2}{\delta_i}.
\]
Expanding $1/(1-x_i\cdot x_j)$ as a geometric series gives
\[
 \boldsymbol{\pi}^{\mathsf T}U\boldsymbol{\pi}=\sum_{\ell\ge0}\|\mathcal X_{\ell}\|^2,\]where\[\mathcal X_0=1,\quad \mathcal X_{\ell}=\sum_i \pi_i x_i^{\otimes\ell}\quad(\ell\ge1).
\]
By \eqref{fa:eq:norm-floor}, we have $q_i\ge\rho_3>7/40$. Since $x_i=(a_i,b_i)$, the sum of squares defining
$\|\mathcal X_1\|^2$ includes $(\sum_i\pi_i a_i)^2$.
Similarly, choosing $a_i$ from each of the three factors in
$x_i^{\otimes3}$ gives the term $(\sum_i\pi_i a_i^3)^2$
in $\|\mathcal X_3\|^2$. We keep only these coordinates in the respective squared norms and obtain
\[
 \|\mathcal X_1\|^2\ge h\mu_4^2,\qquad
 \|\mathcal X_3\|^2\ge\Bigl(\sum_i \pi_i a_i^3\Bigr)^2
             \ge\Bigl(\sum_i \pi_i a_i\Bigr)^6=h^3\mu_4^6
\]
by Jensen's inequality on $[0,\infty)$. Let $\lambda_1,\lambda_2$ be the eigenvalues of
$\mathcal X_2=\sum_i\pi_i x_ix_i^{\mathsf T}$. Since
$\lambda_1+\lambda_2=\operatorname{tr}\mathcal X_2=\sum_i\pi_i q_i>7/40$,
we obtain
\[
\|\mathcal X_2\|^2=\lambda_1^2+\lambda_2^2
\ge \frac{(\lambda_1+\lambda_2)^2}{2}
> \frac{49}{3200}.
\]
Using $\boldsymbol{\pi}^{\mathsf T}D_{\delta}\boldsymbol{\pi}>(40/33)\sum_i \pi_i^2$ and $h\ge3/4$ gives
\begin{equation}\label{fa:eq:outer-upper-scalar}
 \frac32>1+\frac{49}{3200}+\frac{20}{33}(1-\mu_4)
                +\frac34\mu_4^2+\frac{27}{64}\mu_4^6.
\end{equation}
By convexity of $x\mapsto x^6$, we have
\[
 \mu_4^6\ge
 \left(\frac25\right)^6
 +6\left(\frac25\right)^5\left(\mu_4-\frac25\right)
 =\frac{192\mu_4-64}{3125}.
\]
Substituting this lower bound into \eqref{fa:eq:outer-upper-scalar}
and subtracting $3/2$ gives a quadratic in $\mu_4$ that must be
negative. Its leading coefficient is positive and its discriminant
is negative, a contradiction. Hence, we get $h<3/4$, as desired.

Now we consider the case $k\ge4$. Let $r_{ij}=x_i\cdot x_j$ and $\rho=\rho_k$. For real matrices $A$ and $B$ of the same size, let
\[
 \langle A,B\rangle_F
 :=\operatorname{tr}(A^{\mathsf T}B)
 =\sum_{m,n}A_{mn}B_{mn}
\]
denote their Frobenius inner product. Since
$\langle B_i,B_j\rangle_F=r_{ij}^2-q_iq_j/2$ for the matrix $B_i:=x_ix_i^{\mathsf T}-q_iI_2/2$ and
$(1,x_i)\cdot(1,x_j)=1+r_{ij}$,
\[
 \sum_{i,j}t_it_j(r_{ij}^2-q_iq_j/2)(1+r_{ij})
 =\left\|\sum_i t_i B_i\otimes(1,x_i)\right\|^2\ge0.
\]
Since $1+r_{ij}\ge0$, $t_i>0$ and $q_i\ge\rho$, we get
\[
 \sum_{i,j}t_i t_j(r_{ij}^2+r_{ij}^3)
 \ge \frac12\sum_{i,j}t_i t_j q_i q_j(1+r_{ij})
 \ge \frac{\rho^2}{2}\sum_{i,j}t_i t_j(1+r_{ij}).
\]
From
$\sum_i t_i=k-1$ and $\sum_i t_i a_i=cY$, it follows that
\[
 k(k-1)=\mathbf t^{\mathsf T}T\mathbf t
 \ge(1+\rho^2/2)\big[(k-1)^2+hY^2\big]
       +\frac{k-1-Y}{1-\rho}.
\]
The discriminant of this quadratic inequality
in $Y$ yields \[
 4h\left(1+\frac{\rho^2}{2}\right)(k-1)\rho(1-\rho)
 \left(1+\frac{(k-1)\rho(1-\rho)}{2}\right)\le 1.
\]
Since $p_k(1/8)<0$, we have $\rho<1/8$ and $(k-1)\rho(1-\rho)>7/24$ by \eqref{fa:eq:log8}. It follows that
$h<1/[4(7/24+(7/24)^2/2)]=288/385$.
\end{proof}
By Proposition~\ref{fa:prop:boundary}, if the supremum of $R_N(c,x)$
exceeds $4$, then it is attained at an interior point satisfying the full
second-order conditions. Now we combine the preceding bounds on $h$
and $R_N(c,x)$ to illustrate that $R_N(c,x)<4$ at every such point.
\begin{theorem}\label{fa:thm:interior}
For every integer $N\ge0$ and every full second-order stationary point
of $\log R_N(c,x)$, $R_N(c,x)<4$.
\end{theorem}
\begin{proof}
If at most two points remain after deleting the zero points, then we append zeros as needed to obtain $R_N=R_2$. The pentagonal inequality in
\cite[Lemma~2.3, proof of Theorem~A]{HHSw} leads to $R_2<4$, thus it remains to consider $N\ge3$.

By Propositions~\ref{fa:prop:small-angle} and~\ref{fa:prop:lower-strip}, we turn to considering $h>1/2$. By
\eqref{fa:eq:upper-three}--\eqref{fa:eq:upper-higher}, we have $h<6/7$
and may apply \eqref{fa:env:upper-ineq} to each $t_i=(c-a_i)/c>0$.
Recall that $Y=M_{aa}/h$ and $r_{ij}=x_i\cdot x_j$. We have
\[\sum_i(1-t_i)=2,\qquad\sum_i t_i(t_i-1)=-Y,\qquad
\sum_{i<j}r_{ij}=2h-\tfrac12\sum_i q_i.\]
With the expression $\log(1-r_{ij})=-r_{ij}-\phi(r_{ij})$ where
$\phi(r)=-r-\log(1-r)$, we sum the individual bounds in
\eqref{fa:eq:disk} and obtain
\begin{equation}\label{fa:eq:upper-common-ratio}
 \log\frac{R_N(c,x)}4
 <B(h)(1-Y)-b_0-\sum_{i<j}\phi(r_{ij}).
\end{equation}
Since $\sum_i(1-t_i)=2$, at least one $t_i$ differs from $1$.
This implies the strict inequality in \eqref{fa:env:upper-ineq}.

Firstly, we consider $N\ge4$. By \eqref{fa:eq:upper-four} and
\eqref{fa:eq:upper-higher}, we have $1/2<h<3/4$. Now we proceed to show that
$Y>2h-1$. For $k=N-1\ge3$, we have $p_k(5/(16k-19))>0$. Since
$p_k(\rho_k)=0$, we obtain
\[
 (k-1)\rho_k>\frac12-\frac3{16}(1-\rho_k).
\]
Suppose that $Y\le2h-1$.
By \eqref{fa:eq:signed-energy} we obtain
\[
 (k-1)\rho_k
 \le Y-(1-\rho_k)hY^2
 \le Y-\frac12(1-\rho_k)(1+Y)Y^2
 \le \frac12-\frac3{16}(1-\rho_k),
\]
where the last inequality follows by evaluating the increasing
function $u-\frac12(1-\rho_k)(1+u)u^2$ at $u=1/2$.
This contradiction gives $Y>2h-1$. Using
\eqref{fa:env:B-positive}, \eqref{fa:env:ratio-bound} and
$\phi(r_{ij})\ge0$ in \eqref{fa:eq:upper-common-ratio}, we conclude
that
\[
 \log\frac{R_N(c,x)}4<B(h)(2h-1-Y)<0.
\]

It remains to consider $N=3$ and $1/2<h<6/7$. In this case we
estimate the three terms $\phi(r_{12}),\phi(r_{13})$ and $\phi(r_{23})$
together. Substituting
$\sum_i q_i=2-hY-M_{bb}$ into $\sum_{i<j}r_{ij}=2h-\frac12\sum_i q_i$
and using $M_{bb}>0$, we obtain
\[
 r_{12}+r_{13}+r_{23}
 =2h-1+\frac{hY}{2}+\frac{M_{bb}}2
 >2h-1+\frac{hY}{2}>0.
\]
Applying Jensen's inequality to $\phi$ at $r_{12},r_{13},r_{23}$
and the fact that $\phi$ is increasing on $[0,1)$, we arrive at
\[
 \sum_{i<j}\phi(r_{ij})
 \ge 3\phi\!\left(\frac{r_{12}+r_{13}+r_{23}}3\right)
 \ge 3\phi\!\left(\frac{4h-2+hY}{6}\right).
\]
By \eqref{fa:eq:upper-common-ratio}, it suffices to show that
\[
 \mathcal A(h,Y):=B(h)(1-Y)-b_0
                  -3\phi\!\left(\frac{4h-2+hY}{6}\right)<0.
\]

Since $B(h)>0$ and $\phi$ is increasing on $[0,1)$,
$\mathcal A(h,Y)$ decreases as $Y$ increases. On $h\in[1/2,3/4]$,
we have $Y>1/3$ by \eqref{fa:eq:signed-energy}. Now we aim to show that $Y>3h/2-19/24$ on $h\in[3/4,6/7]$. Using $\rho_2>16/51$
and $2hY^2<1$ in \eqref{fa:eq:three-full-energy}, we obtain
$\mathcal P_h(Y)>0$ where
\[
 \mathcal P_h(u)
 =u-\frac{16}{51}-hu^2\left(\frac{19}{51}+u\right).
\]
$\mathcal P_h'(u)>0$ on
$[0,1/2]$. Thus, it suffices to show that
$\mathcal P_h(3h/2-19/24)<0$, since $0<3h/2-19/24<1/2$. Substituting $u=3h/2-19/24$ gives $h=\frac23(u+19/24)$ and
$1/3\le u\le83/168$. On this interval, we define
\[
 V(u)=-\mathcal P_{\frac23(u+19/24)}(u)
 =\frac{16}{51}-u+
   \frac23\left(u+\frac{19}{24}\right)u^2
   \left(u+\frac{19}{51}\right).
\]
It is easily seen that $V''(u)>2$. Since
$V'(u_0)^2<4V(u_0)$ at $u_0=7/15$, we obtain
\[
 V(u)\ge V(u_0)+V'(u_0)(u-u_0)+(u-u_0)^2>0.
\]
Thus, $\mathcal P_h(3h/2-19/24)<0<\mathcal P_h(Y)$. It follows that
$Y>3h/2-19/24$.

Since $\mathcal A(h,Y)$ decreases in $Y$, it suffices to prove
\[
 \mathcal A(h,1/3)<0 \quad (1/2\le h\le3/4),\qquad
 \mathcal A\!\left(h,\frac{3h}{2}-\frac{19}{24}\right)<0
 \quad (3/4\le h\le6/7).
\]
We prove both inequalities by showing convexity in $h$. On $[1/2,3/4]$,
\[
 \frac{d^2}{dh^2}\mathcal A(h,1/3)
 =\frac{2}{3(1-h)^2}
  -\frac{3(13/6)^2}{(4-13h/6)^2}>0.
\]
On $[3/4,6/7]$, using
$(4h-3)^3\le(3/7)(4h-3)^2$ we obtain
\[
 (1-h)^2
 \left(4-2h-\frac h2\left(\frac{3h}{2}-\frac{19}{24}\right)\right)^2
 \frac{d^2}{dh^2}\mathcal A\!\left(h,\frac{3h}{2}-\frac{19}{24}\right)
 >\frac{(5-6h)^2}{3}\ge0.
\]
Both of them are convex and agree at $h=3/4$. Thus, we only need to check three values of endpoints.
By $B(1/2)=b_0>0$ we get $\mathcal A(1/2,1/3)<0$.
At the other two endpoints, using
$\phi(u)\ge u^2/2+u^3/3+u^4/4$ for $0\le u<1$ we obtain
\[
 \mathcal A(3/4,1/3)<0,\qquad
 \mathcal A(6/7,83/168)<0.
\]
Convexity gives the required inequalities on both intervals.
Using the lower bounds for $Y$, we conclude that
$\mathcal A(h,Y)<0$, which implies that $R_3(c,x)<4$.
\end{proof}

Combining the results above, we are in a position to prove Theorem~\ref{thm:main}.

\begin{proof}[Proof of Theorem~\ref{thm:main}]
If there exists a configuration such that $R_N(c,x)>4$ in $(0,1)\times\B^N$, we can
choose an interior global maximizer by Proposition~\ref{fa:prop:boundary}.
At this point we have $\nabla\log R_N(c,x)=\mathbf{0}$ and
$D^2\log R_N(c,x)\preceq\mathbf{0}$, contradicting Theorem~\ref{fa:thm:interior}.
Having ruled out values greater than four, we can also exclude equality, since attaining four in the interior would again give a global
maximizer. Applying \eqref{eq:RhaN} gives $R_{h_A(N+1)}(P)<4$
for every $P\in\mathcal L_{N+3}^+$.

To prove sharpness, we choose orthogonal unit vectors $v,w\in\mathbb R^2$.
For $0<t<1$, let $x_1=tv$, $x_2=tw$, and $x_i=\mathbf{0}$ for $3\le i\le N$.
Define $P_t=(p_{ij})_{i,j=1}^{N+3}$ by $p_{ij}=1-z_i\cdot z_j$ where
\[
 z_1=\mathbf{0},\qquad z_2=\frac{2t}{1+t^2}v,\qquad
 z_3=\frac{2t}{1+t^2}w,\qquad
 z_{3+i}=x_i\quad(1\le i\le N).
\]
It can be checked that $P_t\in\mathcal L_{N+3}^+$. Substituting these entries into the definition of the ratio yields
\[
 R_{h_A(N+1)}(P_t)
 =\frac{p_{44}p_{55}}{p_{24}p_{35}}
 =(1+t^2)^2
 \xrightarrow{t\rightarrow1}4.
\]
Hence $C_A(N+1)\ge4$. Together with the upper bound, it follows that
$C_A(N+1)=4$.
\end{proof}

\begin{remark}\label{r1disk:remark:bernstein}
In the original proof for $N=3$, we cleared the positive denominators
of $4-\mathcal R_1(P)$ and covered the parameter domain by finitely many regions parametrized by unit cubes. On each cube $[0,1]^{d_{\mathrm B}}$, we
used coordinates $\mathbf X=(X_1,\ldots,X_{d_{\mathrm B}})$ and expanded the resulting polynomial in the tensor-product Bernstein basis with multidegree $\mathbf n=(n_1,\ldots,n_{d_{\mathrm B}})$ and multi-index $\boldsymbol\alpha=(\alpha_1,\ldots,\alpha_{d_{\mathrm B}})$
\[
 \mathcal B_{\boldsymbol\alpha,\mathbf n}(\mathbf X)=\prod_{j=1}^{d_{\mathrm B}}
 \binom{n_j}{\alpha_j}X_j^{\alpha_j}(1-X_j)^{n_j-\alpha_j},
 \qquad 0\le\alpha_j\le n_j.
\]
Obtaining nonnegative coefficients on a cube suffices to prove
nonnegativity by property of the Bernstein basis in \cite{Farouki}. On the remaining regions,
we used a change of variables and an exact rational square
decomposition.
\end{remark}

\section{The second hypermetric type in arbitrary order}\label{sec:r2-proof}
In this section, we prove Theorem~\ref{thm:intro-second} for the
second hypermetric type $h_B(m)$. As in Section \ref{sec:r1-proof}, we use diagonal scaling to express its ratio
in terms of one point in a unit ball and $m$ points on the unit sphere. After estimating the boundary limits, we consider an interior
maximizer with $w\ne\mathbf{0}$. We show that one of the $m$
points on the unit sphere is equidistant from the other $m-1$
points. This property allows us to establish the upper bound
for $\Phi_m(w;y)$ by induction on $m$.
\subsection{The spherical reduction}
For the spherical argument, we use
the Euclidean inner product $u\cdot v=\sum_{j=1}^n u_jv_j$
and norm $| u|^2=u\cdot u$. Denote the domain of configurations consist of one point in the open unit ball
and $m$ distinct points on the unit sphere by
\[
 \mathscr D_{m,n}:=\{(w;y_1,\ldots,y_m):
 w,y_i\in\R^n,\ |w|<1,\ |y_i|=1,\ y_i\ne y_j\ (i\ne j)\}.
\]
For $n\ge 2$, denote the open unit ball in
$\mathbb{R}^n$ by $B_n$ and denote the unit sphere
in $\mathbb{R}^n$ by $S^{n-1}$, respectively. Since each finite tuple of unit vectors can be approximated by a tuple
of pairwise distinct unit vectors, the closure of $\mathscr{D}_{m,n}$
is the compact set
\[
\overline{\mathscr{D}_{m,n}}
=
\overline{B^n}\times (S^{n-1})^m.
\]
A point of this closure lies on the boundary precisely when $|w|=1$
or $y_i=y_j$ for some $i\ne j$. For convenience, let $y=(y_1,\ldots,y_m)$. For a sequence
of configurations, we denote the $\nu$-th configuration by $y^{(\nu)}=(y_1^{(\nu)},\ldots,y_m^{(\nu)})$. Moreover, we denote a varying configuration by $y(\tau)=(y_1(\tau),\ldots,y_m(\tau))$,
with every unchanged entry regarded as a constant function of $\tau$.

\begin{lemma}\label{lem:uniform-sphere}
For $m\ge3$, the optimal bounding constant has the spherical representation
\begin{equation}\label{eq:uniform-sphere}
 C_B(m)=\sup_{(w;y)\in\mathscr D_{m,m+1}}\Phi_m(w;y),\qquad
 \Phi_m(w;y):=\delta\frac{\prod\limits_{i<j}D_{ij}}{\prod\limits_i a_i},
\end{equation}
where
\begin{equation}\label{eq:notation}
\delta=1-|w|^2,\quad a_i=1-w\cdot y_i,\quad D_{ij}=1-y_i\cdot y_j
\end{equation}
for any configuration $(w;y_1,\ldots,y_m)\in\mathscr D_{m,m+1}$.
\end{lemma}
\begin{proof}
Let $P=(p_{ij})\in\mathcal L_{m+2}^+$ and denote its ratio by
$\Psi_m(P):=R_{h_B(m)}(P)$. The diagonal entries indexed by $3,\ldots,m+2$ have
exponent zero in the ratio. Thus, we replace these entries by zero
and apply diagonal scaling with factors
\[
 \lambda_1=p_{11}^{-1/2},\qquad \lambda_2=1,\qquad
 \lambda_j=\frac{\sqrt{p_{11}}}{p_{1j}}\quad(3\le j\le m+2).
\]
The resulting matrix $\widehat P=(\widehat p_{ij})$ satisfies
\[
 \widehat p_{11}=\widehat p_{1,i+2}=1\quad(1\le i\le m),
 \qquad \widehat p_{12}=\frac{p_{12}}{\sqrt{p_{11}}}=:t>0.
\]

Since $\widehat{p}_{11}=1$ and $\widehat{P}$ has at most one positive
eigenvalue, the Schur complement of $\widehat{p}_{11}$ in $\widehat{P}$
is negative semidefinite, which means
\[
G=\bigl(\widehat{p}_{1r}\widehat{p}_{1s}
-\widehat{p}_{rs}\bigr)_{r,s=2}^{m+2}
\]
is positive semidefinite. Hence, $G$ is the Euclidean Gram matrix of
vectors $tw,y_1,\ldots,y_m$ in $\mathbb{R}^{m+1}$,
where $t=\widehat{p}_{12}>0$.
By comparing entries, we have
\[
 \widehat p_{22}=t^2(1-|w|^2)=t^2\delta,\qquad
 \widehat p_{2,i+2}=t(1-w\cdot y_i)=ta_i,\qquad
 \widehat p_{i+2,j+2}=1-y_i\cdot y_j=D_{ij}\quad(i\ne j).
\]
For each $i$, the identity $\widehat p_{i+2,i+2}=1-|y_i|^2=0$
implies $|y_i|=1$. We have $|w|<1$ by $\widehat p_{22}>0$. Since $D_{ij}>0$ for
$i\ne j$, the unit vectors $y_1,\ldots,y_m$ are distinct.
Thus $(w;y)\in\mathscr D_{m,m+1}$. Substituting the entries of
$\widehat P$ into the ratio, we obtain
\[
 \Psi_m(P)
 =\frac{t^{m-2}(t^2\delta)\prod_{i<j}D_{ij}}
        {\prod_{i=1}^m(ta_i)}
 =\delta\,\frac{\prod_{i<j}D_{ij}}{\prod_{i=1}^m a_i}
 =\Phi_m(w;y).
\]

Conversely, let $(w;y)\in\mathscr D_{m,m+1}$ and $Q$ be the
Lorentz Gram matrix of $(1,\mathbf{0}),(1,w),(1,y_1),\ldots,(1,y_m)$. Denote the identity matrix and the all-ones matrix of
order $m+2$ by $I$ and $J$, respectively. For $\varepsilon>0$, let
\[
 Q(\varepsilon)=(I+\varepsilon J)Q(I+\varepsilon J).
\]
It is easily seen that $Q(\varepsilon)\in\mathcal L_{m+2}^+$. As
$\varepsilon\rightarrow0$, we have $Q(\varepsilon)\to Q$ and
\[
 R_{h_B(m)}(Q(\varepsilon))\longrightarrow\Phi_m(w;y),
\]
which proves the equality of the two suprema.
\end{proof}

\subsection{Boundary limits and the existence of a maximum}
To prove the upper bound, we show that any value greater than
\[K_m:=2\left(\frac{m-1}{m-2}\right)^{\binom{m-1}{2}}\]ensures the existence of an interior maximum. Firstly, we establish three estimates which will be used in the rest of this section. For $N$ unit vectors, the first estimate
\begin{equation}\label{eq:uniform-product}
 \prod\limits_{i<j}D_{ij}\le \frac{K_{N+1}}2
\end{equation}
follows from the AM--GM inequality.

To prove the second estimate, we set $e=w/|w|$ and choose the following point on the unit sphere
\[
 \widetilde y_i=\frac{e\cdot y_i-|w|}{a_i}e+
 \frac{\sqrt\delta}{a_i}\bigl(y_i-(e\cdot y_i)e\bigr).
\]
We denote $e\cdot y_i$ by $\omega_i$ and $y_i-\omega_i e$ by $\widehat y_i$. Then, $\widehat y_i\perp e$ and $|\widehat y_i|^2=1-\omega_i^2$ follows immediately. Direct calculation gives
\[
 |\widetilde y_i|^2=\frac{(\omega_i-|w|)^2+\delta(1-\omega_i^2)}{(1-|w|\omega_i)^2}=1,
\]
\[
 a_ia_j(1-\widetilde y_i\cdot \widetilde y_j)
 =\delta D_{ij}.
\]
This implies the second estimate
\begin{equation}\label{eq:uniform-pair}
 \frac{\delta D_{ij}}{a_ia_j}=1-\widetilde y_i\cdot \widetilde y_j\le2.
\end{equation}
For the third estimate, we assume that $|w|\ge1/2$. Combining \[a_i\ge |w|(1-\omega_i)\] and \[D_{ij}=|y_i-y_j|^2/2\le|y_i-e|^2+|y_j-e|^2
=2(1-\omega_i)+2(1-\omega_j)\] leads to \begin{equation}\label{eq:uniform-Dij}D_{ij}\le4(a_i+a_j).\end{equation}

Using \eqref{eq:uniform-product}--\eqref{eq:uniform-Dij}, we show that if $\Phi_m$ exceeds $K_m$ at some
configuration, then it attains its supremum on $\mathscr{D}_{m,n}$.
\begin{lemma}\label{lem:uniform-boundary}
If there exists a configuration $(w;y)\in\mathscr D_{m,n}$ such that $\Phi_m(w;y)>K_m$, then $\Phi_m$ attains its global maximum at a configuration
with $0<|w|<1$ and distinct points on the unit sphere.
\end{lemma}
\begin{proof}
We consider a sequence $(w^{(\nu)};y^{(\nu)})$ in $\mathscr{D}_{m,n}$
converging to a point
$(w_*;y_*)=(w_*;y_{1,*},\ldots,y_{m,*})$ in
$\overline{\mathscr{D}_{m,n}}\setminus\mathscr{D}_{m,n}$ and
pass to a subsequence along which $\Phi_m(w^{(\nu)};y^{(\nu)})$
tends to the limit superior of the original sequence of values.
Since there are only finitely many permutations of the indices,
we pass to a further subsequence and relabel the points so that $a_1\le\cdots\le a_m$ throughout.

For the case $|w_*|<1$ and two of $y_{i,*}$ coincide,  one can see that each denominator factor $a_i$ has a positive limit. If $y_{i,*}=y_{j,*}$ for some $i\ne j$, then
$D_{ij}=|y_i-y_j|^2/2\to0$. The other numerator factors are bounded,
hence $\Phi_m(w;y)\to0$.

In the remaining two cases, $|w_*|=1$, and $a_i\to0$ precisely when
$y_{i,*}=w_*$. By \eqref{eq:uniform-Dij} and the ordering
of the $a_i$, we have
\begin{equation}\label{eq:uniform-8aj}
 D_{ij}\le4(a_i+a_j)\le8a_j\qquad(i<j).
\end{equation}
In both cases, we use the factorization
\begin{equation}\label{eq:fa1}
 \Phi_m(w;y)
 =\frac{\delta D_{12}}{a_1a_2}
   \left(\prod_{j=3}^m\frac{D_{1j}}{a_j}\right)
   \left(\prod_{2\le i<j\le m}D_{ij}\right).
\end{equation}
By \eqref{eq:uniform-pair}, the first factor is at most $2$.

Now we consider the second case that $|w_*|=1$ and at most two of the limits of $y_{i,*}$
equal $w_*$. If none equals $w_*$, then every $a_i$ has a positive limit and
$\delta=1-|w|^2\to0$, leading to $\Phi_m(w;y)\to0$.
Otherwise, the ordering implies $y_{1,*}=w_*$ and
$y_{j,*}\ne w_*$ for every $j\ge3$. Thus, both
$D_{1j}$ and $a_j$ tend to $1-w_*\cdot y_{j,*}>0$ for $j\ge3$ and
\[
 \prod_{j=3}^m\frac{D_{1j}}{a_j}\longrightarrow1.
\]
By applying \eqref{eq:uniform-product} to $y_2,\ldots,y_m$, we obtain that the last
product in \eqref{eq:fa1} is at most $K_m/2$ and
$\limsup\Phi_m(w;y)\le K_m$.

It remains to discuss the third case that $|w_*|=1$ and at least three of the limits of $y_{i,*}$
equal $w_*$. The order implies $a_3\to0$. By \eqref{eq:uniform-8aj}, we have
$D_{23}\le8a_3\to0$ and $D_{1j}/a_j\le8$ for every $j\ge3$.
Consequently,
\[
 0\le\Phi_m(w;y)
 \le 2\cdot8^{m-2}\prod_{2\le i<j\le m}D_{ij}\longrightarrow0,
\]
since every $D_{ij}\le2$.

Now we exclude $w=\mathbf{0}$ at a maximum above $K_m$. By \eqref{eq:uniform-product},
\[
 \Phi_m(\mathbf{0};y)=\prod_{i<j}D_{ij}\le\frac{K_{m+1}}2.
\]
To verify that $K_{m+1}/2<K_m$, we calculate
\[
 \frac{K_{m+1}}{K_m}
 =\left(1+\frac{1}{m-1}\right)^{m-1}
  \left(1-\frac{1}{(m-1)^2}\right)^{\binom{m-1}{2}}.
\]
For $m=3$, this ratio equals $27/16<2$. For $m\ge4$, we apply
$\log(1+t)<t$ to obtain
\[
 \log\frac{K_{m+1}}{K_m}
 <1-\frac{m-2}{2(m-1)}
 =\frac{m}{2(m-1)}<\log 2.
\]

Suppose there exists a configuration $(w;y)$ such that $\Phi_m(w;y)>K_m$. By compactness of
$\overline{\mathscr D_{m,n}}$, a maximizing sequence has a convergent
subsequence. Since $\Phi_m(\mathbf{0};y)<K_m$, this maximizer satisfies
$0<|w|<1$.
\end{proof}

\subsection{Variations of the Ratio}
According to Lemma~\ref{lem:uniform-boundary}, we only need to consider an interior maximizer. The first variations give linear
relations among $w,y_1,\ldots,y_m$, whereas the second variations
give further constraints through a positive semidefinite matrix. These conditions determine the dimension of the span of
the points on the unit sphere.

Now we introduce the notation for the variation identities. For a configuration $(w;y_1,\ldots,y_m)$ with
$0<c=\|w\|<1,n>m\ge3$, we denote the matrices with columns $y_1,\ldots,y_m$
and $w,y_1,\ldots,y_m$ by
\[
Y:=(y_1\ \cdots\ y_m)\in\R^{n\times m},
\qquad
Z:=(w\ y_1\ \cdots\ y_m)\in\R^{n\times(m+1)},
\]
respectively. Let
\begin{equation}\label{eq:uniform-x}
x_i=\frac{\delta}{2a_i},\qquad
b_i=1-x_i,\qquad
s=\sum_{i=1}^{m}x_i,\qquad
\kappa=\sum_{i=1}^{m}b_i.
\end{equation}
The column vectors
$(x_1,\ldots,x_m)^{\mathsf T}$ and
$(b_1,\ldots,b_m)^{\mathsf T}$ are denoted by $x$ and $b$,
respectively, and the all-ones column vector in
$\R^m$ is denoted by $\ind$.

We construct a symmetric matrix $\mathcal K$ indexed by $0,1,\ldots,m$
with entries
\[
\mathcal K_{00}=\frac1\delta,\qquad
\mathcal K_{0i}=\mathcal K_{i0}=-\frac{x_i}{\delta}
\quad(1\le i\le m),
\]
\[
\mathcal K_{ij}=\frac1{2D_{ij}}
\quad(1\le i\ne j\le m),\qquad
\mathcal K_{ii}
=\frac{m-2}{2}+\frac{x_i}{\delta}
-\frac12\sum_{j\ne i}\frac1{D_{ij}}
\quad(1\le i\le m)
\]
and denote its principal submatrix indexed by
$1,\ldots,m$ by $\mathcal K_{[m]}$. For convenience, the matrix
$\mathcal K_{[m]}-xx^{\mathsf T}/\delta$ is denoted by $T$, whose entries are
\begin{align}
T_{ij}
&=\frac1{2D_{ij}}-\frac{x_ix_j}{\delta}
\quad(i\ne j),\notag\\
T_{ii}
&=\frac{m-2}{2}+\frac{x_i}{\delta}
-\frac12\sum_{j\ne i}\frac1{D_{ij}}
-\frac{x_i^2}{\delta}.
\label{eq:uniform-Tentries}
\end{align}

At an interior global maximizer of $\Phi_m(w;y)$, we use variations of the
Gram matrix $Z^{\mathsf T}Z$ to derive the stationarity equations and prove
that $\mathcal K$ and $T$ are positive semidefinite.
\begin{lemma}
\label{lem:uniform-variations}
Let $(w;y_1,\ldots,y_m)$ be an interior global maximizer
of $\Phi_m(w;y)$ on $\mathscr D_{m,n}$ with $0<\|w\|<1$. Then,
\begin{equation}\label{eq:uniform-first}
\sum_{i=1}^{m}\frac{y_i}{a_i}=\frac{2w}{\delta},
\end{equation}
\begin{equation}\label{eq:uniform-reciprocal-a}
\sum_{i=1}^{m}\frac1{a_i}=m-2+\frac2\delta,
\end{equation}
and
\begin{equation}\label{eq:uniform-sum}
\sum_{i=1}^{m}y_i=w.
\end{equation}
For each $i=1,\ldots,m$, we also have
\begin{equation}\label{eq:uniform-pointstationarity}
-\sum_{j\ne i}\frac{y_j}{D_{ij}}+\frac w{a_i}
=
\left(
m-2+\frac1{a_i}-\sum_{j\ne i}\frac1{D_{ij}}
\right)y_i.
\end{equation}
Moreover, $0<x_i,b_i<1$, $\rank Y\le m-1$, $\kappa=m-1-\frac{(m-2)\delta}{2}$, $\sum_{i=1}^{m}a_i=m-1+\delta$ and
\begin{equation}\label{eq:uniform-s}
s=1+\frac{(m-2)\delta}{2},
\end{equation}
\begin{equation}\label{eq:uniform-moments}
Yb=\mathbf{0},
\end{equation}
\begin{equation}\label{eq:uniform-reciprocal-x}
\sum_{i=1}^{m}\frac1{x_i}
=2+\frac{2(m-1)}{\delta}.
\end{equation}
The matrices $\mathcal K$ and $T$ satisfy $\mathcal K\succeq\mathbf{0}$, $\mathcal K Z^{\mathsf T}=\mathbf{0}$, and $T\succeq\mathbf{0}$, $TY^{\mathsf T}=\mathbf{0}$ and $T\ind=\frac{m-2}{2}b$.
\end{lemma}
\begin{proof}
Let $G=Z^{\mathsf T}Z$ be the $(m+1)\times(m+1)$ matrix with indices $0,1,\ldots,m$ corresponding
to $w,y_1,\ldots,y_m$ respectively. For every symmetric $(m+1)\times(m+1)$ matrix $A$ satisfying
\[
 \max_{0\le r,s\le m}|A_{rs}-G_{rs}|<\varepsilon
\]
where $\varepsilon$ is a sufficiently small positive value, we define
\[
 \Lambda(A)=\operatorname{diag}(1,A_{11}^{-1/2},\ldots,A_{mm}^{-1/2}),
 \qquad \widehat A=\Lambda(A)A\Lambda(A).
\]
The above normalization ensures that $\widehat A_{ii}=1$ for $1\le i\le m$
and $\widehat A_{00}=A_{00}$. The logarithm of the ratio in \eqref{eq:uniform-sphere} can be expanded as
\[
 f(A)=\log(1-\widehat A_{00})
      +\sum_{1\le i<j\le m}\log(1-\widehat A_{ij})
      -\sum_{i=1}^m\log(1-\widehat A_{0i}).
\]
If $A\succeq\mathbf{0}$ is sufficiently close to $G$, then $\widehat A$ is the Gram matrix
of $m+1$ vectors in $\R^n$ in view of $n\ge m+1$. Its last $m$ vectors
are distinct unit vectors and its first vector has norm less than one.
Hence, $f(A)\le f(G)$ by maximality.

Fix a symmetric matrix $E$ and let $A(\tau)=G+\tau E$ and
$J=\operatorname{diag}(0,E_{11},\ldots,E_{mm})$. Then,
\[
 \Lambda(G)=I,\qquad
 \left.\frac{\mathrm d}{\mathrm d\tau}\Lambda(A(\tau))\right|_{\tau=0}
 =-\frac12J,
\]
and
\[
 \left.\frac{\mathrm d}{\mathrm d\tau}
 \bigl[\Lambda(A(\tau))A(\tau)\Lambda(A(\tau))\bigr]\right|_{\tau=0}
 =E-\frac12(JG+GJ).
\]
Thus, we have
\[
 \left.\frac{\mathrm d}{\mathrm d\tau}f(G+\tau E)\right|_{\tau=0}
=-\frac{E_{00}}{\delta}
   +\sum_i\frac{E_{0i}}{a_i}
   -\sum_{i<j}\frac{E_{ij}}{D_{ij}}
   +\frac12\sum_i
    \left(\sum_{j\ne i}\frac{G_{ij}}{D_{ij}}
                -\frac{G_{0i}}{a_i}\right)E_{ii}
 =-\tr(\mathcal K E).
\]

Let $E=hh^{\mathsf T}$ where $h\in\R^{m+1}$. Since
$G+\tau hh^{\mathsf T}\succeq\mathbf{0}$ for $\tau\ge0$, we get that
\[
 \left.\frac{\mathrm d}{\mathrm d\tau}
 f(G+\tau hh^{\mathsf T})\right|_{\tau=0^+}
 =-h^{\mathsf T}\mathcal K h\le0.
\]
Thus $\mathcal K\succeq\mathbf{0}$. For $E=G$, the path $(1+\tau)G$ is
positive semidefinite for sufficiently small $\tau$. Hence,
\[
 \left.\frac{\mathrm d}{\mathrm d\tau}f((1+\tau)G)\right|_{\tau=0}
 =-\tr(\mathcal K G)=0.
\]
Since $\tr(\mathcal K G)=\|Z\mathcal K^{1/2}\|_F^2$, we have
$Z\mathcal K^{1/2}=\mathbf{0}$ and $\mathcal K Z^{\mathsf T}=\mathbf{0}$.

In $\mathcal K Z^{\mathsf T}=\mathbf{0}$, the row corresponding to $w$ reads
\[
 \mathbf{0}=\mathcal K_{00}w^{\mathsf T}
   +\sum_{i=1}^m\mathcal K_{0i}y_i^{\mathsf T}
   =\frac1\delta\left(w-\sum_{i=1}^m x_i y_i\right)^{\mathsf T}.
\]
Thus, $Yx=w$, proving \eqref{eq:uniform-first} by the substitution $x_i=\delta/(2a_i)$. Taking the inner product of
\eqref{eq:uniform-first} with $w$ and using $w\cdot y_i=1-a_i$ yields \eqref{eq:uniform-reciprocal-a}.
For $1\le i\le m$, row $i$ of $\mathcal K Z^{\mathsf T}=\mathbf{0}$ yields
\eqref{eq:uniform-pointstationarity}. Summing \eqref{eq:uniform-pointstationarity} over $i$, we obtain
\[
 (m-2)\sum_{i=1}^m y_i
 =w\sum_{i=1}^m\frac1{a_i}-\sum_{i=1}^m\frac{y_i}{a_i}
 =(m-2)w,
\]
where the last equality follows from \eqref{eq:uniform-first}
and \eqref{eq:uniform-reciprocal-a}. It follows that $Y\ind=w$ and $Yb=Y(\ind-x)=\mathbf{0}$.
Moreover, $a_i\ge1-c>\delta/2$ leads to $0<x_i,b_i<1$, hence $b\ne\mathbf{0}$ and $\rank Y\le m-1$. Using \eqref{eq:uniform-reciprocal-a}, we have
\[
 s=\frac{\delta}{2}\sum_i\frac1{a_i}
  =\frac{\delta}{2}\left(m-2+\frac2\delta\right)
  =1+\frac{(m-2)\delta}{2},\qquad
 \kappa=m-s=m-1-\frac{(m-2)\delta}{2}.
\]
Since $a_i=1-w\cdot y_i$, $\sum_i y_i=w$ and $|w|^2=1-\delta$,
\[
 \sum_i a_i=m-w\cdot\sum_i y_i=m-|w|^2=m-1+\delta.
\]
Substituting this value into $\sum_i 1/x_i=(2/\delta)\sum_i a_i$,
we have
\[
 \sum_i\frac1{x_i}
 =\frac2\delta(m-1+\delta)
 =2+\frac{2(m-1)}{\delta}.
\]

Finally, $T$ is the Schur complement of $\mathcal K_{00}=1/\delta$
in $\mathcal K$. Thus $T\succeq\mathbf{0}$. Rows $1,\ldots,m$ of
$\mathcal K Z^{\mathsf T}=\mathbf{0}$ read
$\mathcal K_{[m]}Y^{\mathsf T}=xw^{\mathsf T}/\delta$.
The equation $TY^{\mathsf T}=\mathbf{0}$ follows by substituting $w=Yx$.
Summing the entries in row $i$ of \eqref{eq:uniform-Tentries} and
using $s=1+(m-2)\delta/2$, we obtain
$(T\ind)_i=(m-2)/2+x_i(1-s)/\delta=(m-2)b_i/2$.
\end{proof}

From Lemma~\ref{lem:uniform-variations}, one can see that $\rank Y\le m-1$. To prove that the rank of $Y$ is exactly $m-1$, we compare upper and lower bounds on the trace of the
square of a weighted sum of the matrices $y_i y_i^{\mathsf T}$.

\begin{lemma}\label{lem:uniform-rank}
Every interior global maximizer of $\Phi_m(w;y)$ on $\mathscr D_{m,n}$
with $0<c<1$ satisfies $\rank Y=m-1$, where $Y$ is the
$n\times m$ matrix with columns $y_i$.
\end{lemma}
\begin{proof}
Suppose that $\rank Y\le m-2$. Let
\[
 M=\sum_{i=1}^m x_i y_i y_i^{\mathsf T},\qquad
 B=M-ww^{\mathsf T},\qquad G=Y^{\mathsf T}Y.
\]
Since $w\cdot y_i=1-a_i$, $x_i a_i=\delta/2$ and $Yx=Y\ind=w$,
\begin{equation}\label{eq:uniform-axial}
 Mw=\sum_{i=1}^m x_i(1-a_i)y_i
   =w-\frac{\delta}{2}\sum_{i=1}^m y_i
   =(1-\delta/2)w.
\end{equation}
Using $s=1+(m-2)\delta/2$ and $c^2=1-\delta$, we obtain
\[
 \tr B=s-c^2=\frac{m\delta}{2},\qquad
 \tr(B^2)=\tr(M^2)-2w^{\mathsf T}Mw+c^4=\tr(M^2)-c^2.
\]
Applying the Cauchy--Schwarz inequality to the eigenvalues of $B$ yields
\begin{equation}\label{eq:uniform-trace-lower}
 \tr(B^2)\ge\frac{(\tr B)^2}{m-2}
           =\frac{m^2\delta^2}{4(m-2)}.
\end{equation}

For every $u\in\mathbb R^m$, the symmetric matrix
$\sum_{i=1}^m u_i y_i y_i^{\mathsf T}$ has trace $\sum_{i=1}^m u_i$
because $|y_i|=1$. Applying the Cauchy--Schwarz inequality to its
$m-2$ eigenvalues and using $G_{ij}=y_i\cdot y_j$, we obtain
\[
 \sum_{i,j=1}^m u_i u_j G_{ij}^2
 =\tr\!\left[\left(\sum_{i=1}^m u_i y_i y_i^{\mathsf T}\right)^2\right]
 \ge \frac{1}{m-2}\left(\sum_{i=1}^m u_i\right)^2.
\]
Thus, the matrix with entries $G_{ij}^2-1/(m-2)$ is positive
semidefinite. Its product with $T\succeq\mathbf{0}$ has nonnegative trace. It follows that
\[
 \sum_{i,j=1}^m T_{ij}\left(G_{ij}^2-\frac{1}{m-2}\right)\ge0.
\]
Using $T\ind=(m-2)b/2$ and $\ind^{\mathsf T}b=\kappa$, we conclude that
\[
 \sum_{i,j=1}^m T_{ij}G_{ij}^2
 \ge \frac{\ind^{\mathsf T}T\ind}{m-2}
 =\frac{\kappa}{2}.
\]

Substituting the entries of $T$ from \eqref{eq:uniform-Tentries}
into this sum and using $\sum_{i,j}x_i x_j G_{ij}^2=\tr(M^2)$,
we obtain
\[
 \sum_{i,j=1}^m T_{ij}G_{ij}^2
 =\frac{m(m-2)}{2}+\frac{s-\tr(M^2)}{\delta}
   +\sum_{i<j}\frac{G_{ij}^2-1}{D_{ij}}=\frac{s-\tr(M^2)}{\delta}-\frac{c^2}{2},
\]
where the last equality follows from $D_{ij}=1-G_{ij}$ and
$2\sum_{i<j}G_{ij}=\bigl|\sum_i y_i\bigr|^2-m=c^2-m$. Thus, we have $\tr(M^2)\le s-\delta(c^2+\kappa)/2$. Substituting this bound into
$\tr(B^2)=\tr(M^2)-c^2$ and using $\kappa=m-s$, we obtain
\begin{equation}\label{eq:uniform-trace-upper}
 \tr(B^2)\le s-\frac{\delta}{2}(c^2+\kappa)-c^2
           =\frac{m\delta^2}{4},
\end{equation}
a contradiction. Together with $\rank Y\le m-1$ from
Lemma~\ref{lem:uniform-variations}, this proves $\rank Y=m-1$.
\end{proof}

At an interior global maximizer with $0<c<1$, $T$ is positive semidefinite of rank one and
$T\mathbf1=(m-2)b/2$. These conditions give $T=(m-2)bb^{\mathsf T}/(2\kappa)$.
Comparing off-diagonal entries yields
\begin{equation}\label{eq:uniform-L}
D_{ij}=\frac{\kappa\delta}{L(x_i,x_j)},\qquad
L(\chi,\chi'):=(m-2)\delta(1-\chi-\chi')+2(m-1)\chi\chi',
\end{equation}
where $L(\chi,\chi')>0$ when $0<\chi,\chi'<1$. Since $Yb=\mathbf{0}$ and
$Y\mathbf1=w$ we get
\begin{equation}\label{eq:uniform-rows}
\sum_{j\ne i}\frac{1-x_j}{L(x_i,x_j)}=\frac1\delta,
\qquad
\sum_{j\ne i}\frac1{L(x_i,x_j)}
=\frac{m-1+\delta/(2x_i)}{\kappa\delta}.
\end{equation}
We denote $(m-2)\delta/[2(m-1)]$ by $x_*$ and call it the
exceptional value. If $x_i=x_*$ and $y_i\cdot y_j=-1/(m-2)$ for every $j\ne i$, then the corresponding $y_i$
is called an equidistant pole. To reduce the
$m$-point configuration to an $(m-1)$-point configuration, we demonstrate the following two lemmas at first.
\begin{lemma}\label{lem:uniform-two}
At an interior global maximizer on $\mathscr D_{m,n}$ with $0<c<1$, $x_i$ take exactly two distinct values
if none of them equals the exceptional value.
\end{lemma}
\begin{proof}
Suppose that no $x_i$ equals $x_*$. Denote the functions \[C_j=L(x_j,x_j),\qquad F(t)=\sum_j\frac{ C_j}{L(t,x_j)},\qquad f(t)=F(t)-\frac1t-m+2\]
and verify that $f(x_i)=f(1)=0$. For $t=x_i$, it follows from the definition of $L$ that
\[
 (t-x_*)\bigl(C_j-L(t,x_j)\bigr)
 =(x_j-t)\bigl(L(t,x_j)-(m-2)\delta(1-x_*)\bigr).
\]
After division by $L(t,x_j)$ and summation, \eqref{eq:uniform-rows} yields
\[
 (t-x_*)(F(t)-m)=s-mt-(m-2)\delta(1-x_*)
 \left(\frac{(1-t)(m-1+\frac{\delta}{2t})}{\kappa\delta}-\frac1\delta\right)
 =(t-x_*)(1/t-2).
\]
Thus, $f(x_i)=0$. At $t=1$, we have $L(1,x_j)=2\kappa x_j$ and
\[2\kappa F(1)=(m-2)\delta\sum_j\frac{1}{x_j}-2m(m-2)\delta+2(m-1)s=2\kappa(m-1)\]
by \eqref{eq:uniform-s} and \eqref{eq:uniform-reciprocal-x}. Thus $f(1)=0$.

Let $A_j=(m-2)\delta(1-x_j)>0$ and $B_j=2(m-1)(x_j-x_*)\ne0$.
Since $L(t,x_j)=A_j+B_jt$ is positive on $[0,1]$, we have
\begin{equation}\label{eq:Dft}
 \frac{t^3}{2}f''(t)
 =\sum_j C_j B_j^2\left(\frac{t}{A_j+B_jt}\right)^3-1 .
\end{equation}
Each fraction $t/(A_j+B_jt)$ has positive derivative.
Thus, $t^3 f''(t)/2$ is strictly increasing and $f''$ has at
most one zero on $(0,1]$. It is easily seen that $f$ has at
most three distinct zeros in $(0,1]$. Since one of them is $1$, there are at
most two possible values for the $x_i\in(0,1)$. If all $x_i=x$, then
$Yb=(1-x)Y\ind=(1-x)w\ne\mathbf{0}$, contrary to \eqref{eq:uniform-moments}. This completes the proof.
\end{proof}

\begin{lemma}\label{lem:uniform-pole}
Every interior global maximizer on $\mathscr D_{m,n}$ with $0<c<1$
has an equidistant pole, which means there is an index $r$ such that
\[
 D_{rj}=\frac{m-1}{m-2},\qquad y_r\cdot y_j=-\frac{1}{m-2}\quad(j\ne r).
\]
For $m=3$, there is no such global maximizer.
\end{lemma}
\begin{proof}
If $x_i=x_*$, then we deduce from \eqref{eq:uniform-L} that $D_{ij}=(m-1)/(m-2)$
for every $j\ne i$. Suppose that no such index exists. By
Lemma~\ref{lem:uniform-two}, $x_i$ have two values which we denote by $x_A,x_B$ here.
Let $A,B$ be the corresponding index sets of sizes $p,q$ and
$e=w/|w|$. Since $x_i=\delta/[2(1-|w|\,e\cdot y_i)]$, the terms
$e\cdot y_i$ have distinct values $u$ on $A$ and $v$ on $B$. Moreover, we consider the sums $U_A=\sum_{i\in A}y_i$ and $U_B=\sum_{j\in B}y_j$. By
\eqref{eq:uniform-sum} and \eqref{eq:uniform-moments}, we have
\[
 U_A+U_B=w,\qquad (1-x_A)U_A+(1-x_B)U_B=\mathbf{0}.
\]
Since $x_A\ne x_B$ and $0<x_A,x_B<1$, both $U_A$ and $U_B$ are nonzero multiples of
$e$ and
\begin{equation}\label{eq:uniform-latitude-sum}
 pu+qv=|w|,\qquad p+q=m.
\end{equation}
By \eqref{eq:uniform-L}, the value of $D_{ij}$ depends
only on the groups containing $i$ and $j$. For $i\in A$, since
$U_A=pue$ and $U_B=qve$, we have
\[
 \sum_{j\in A\setminus\{i\}}D_{ij}
 =p-y_i\cdot U_A=p(1-u^2),\qquad
 \sum_{j\in B}D_{ij}
 =q-y_i\cdot U_B=q(1-uv).
\]
The case for $i\in B$ can be given in the same way.
Thus, the pair factors in $\Phi_m(w;y_1,\ldots,y_m)$ are
\[
 D_{ij}=
 \begin{cases}
 \dfrac{p}{p-1}(1-u^2), & i,j\in A,\quad i\ne j,\\[5pt]
 \dfrac{q}{q-1}(1-v^2), & i,j\in B,\quad i\ne j,\\[5pt]
 1-uv, & \text{one index in $A$ and the other in $B$}.
 \end{cases}
\]

Varying $|w|$ with the $y_i$ fixed, we obtain from
$\partial_{|w|}\log\Phi_m(w;y)=0$ that
\begin{equation}\label{eq:uniform-field}
 \frac{pu}{1-|w|u}+\frac{qv}{1-|w|v}=\frac{2|w|}{1-|w|^2}.
\end{equation}
Firstly, we consider the case $p,q\ge2$. Distinctness of the $y_i$ leads to $|u|,|v|<1$. We express $y_i$ as $ue+\sqrt{1-u^2}\,\xi_i$ for $i\in A$ and $y_j$ as $ve+\sqrt{1-v^2}\,\zeta_j$ for
$j\in B$ where
$\xi_i,\zeta_j$ are unit vectors in $e^\perp$.
For sufficiently small $\varepsilon>0$, we vary
each of $u,v,|w|$ independently by less than $\varepsilon$ while
the $y_i$ remain distinct unit vectors and $0<|w|<1$.
Substituting the expressions for $D_{ij}$ into
$\Phi_m(w;y_1,\ldots,y_m)$ and omitting the positive factor
$\bigl(p/(p-1)\bigr)^{\binom p2}\bigl(q/(q-1)\bigr)^{\binom q2}$, we obtain
\[
 \widehat\Phi(u,v,|w|)
 =
 \frac{(1-|w|^2)(1-u^2)^{\binom p2}(1-v^2)^{\binom q2}
       (1-uv)^{pq}}
      {(1-|w|u)^p(1-|w|v)^q}.
\]
The two derivatives at the maximizer satisfy
\begin{equation}\label{eq:uniform-latitudes}
\begin{aligned}
 E_u:=p^{-1}\partial_u\log\widehat\Phi
   &=-\frac{(p-1)u}{1-u^2}-\frac{qv}{1-uv}+\frac{|w|}{1-|w|u}=0,\\
 E_v:=q^{-1}\partial_v\log\widehat\Phi
   &=-\frac{(q-1)v}{1-v^2}-\frac{pu}{1-uv}+\frac{|w|}{1-|w|v}=0.
\end{aligned}
\end{equation}
Let $N_u=(1-u^2)(1-uv)(1-|w|u)E_u$ and
$N_v=(1-v^2)(1-uv)(1-|w|v)E_v$. Substitution of \eqref{eq:uniform-latitude-sum} yields
\begin{equation}\label{eq:uniform-cancel}
 0=vN_u-uN_v=-uv(u-v)|w|\left(1+(m-2)uv\right).
\end{equation}
Thus $uv=-(m-2)^{-1}$. Using $pu+qv=|w|$ and $uv=-(m-2)^{-1}$ in \eqref{eq:uniform-field}, we obtain $(|w|-u)(|w|-v)=0$. If $u=|w|$, then $1-|w|v=(m-1)/(m-2)$ and $x_B=x_*$. If $v=|w|$, $x_A=x_*$ follows by the same argument.

If one group is a singleton, it suffices to relabel the groups so that $q=1$ and
$p=m-1$. The only vector in $B$ is parallel to $e$, hence $v=\pm1$.
Since $v/(1-|w|v)=(v+|w|)/(1-|w|^2)$, equation~\eqref{eq:uniform-field} becomes
\[
 \frac{pu}{1-|w|u}=\frac{|w|-v}{1-|w|^2}=\frac{pu}{1-|w|^2}.
\]
It follows that $u=|w|$ and $v=|w|-pu=-(m-2)|w|$. Hence, $v=-1$ and $|w|=(m-2)^{-1}$.

If $m=3$ and every $x_i$ differs from $x_*$, then $|w|=1$, a contradiction. Thus an interior global maximizer with
$0<|w|<1$ must have some index $r$ with $x_r=x_*$. For each of
the two indices $j\ne r$, it follows from \eqref{eq:uniform-L} that
$1-y_r\cdot y_j=2$. Since the vectors are unit vectors, both of the remaining vectors
equal $-y_r$. This contradicts the assumption that $y_1,y_2,y_3$
are pairwise distinct.

If $m>3$, then
\[
 1-|w|v=1+\frac{1}{m-2}=\frac{m-1}{m-2},
 \qquad
 x_B=\frac{\delta}{2(1-|w|v)}
     =\frac{(m-2)\delta}{2(m-1)}=x_*.
\]
Together with the case $p,q\ge2$ above, it proves that there exists an $x_i$ which equals $x_*$ at every interior global maximizer with
$0<|w|<1$.
\end{proof}

\subsection{The recurrence and the proof of Theorem~\ref{thm:intro-second}}\label{sec:uniform-proof}
To give the lower bound, we construct matrices whose ratios tend to $K_m$. Fix a unit
vector $e$ and a regular unit simplex
$\upsilon_1,\ldots,\upsilon_{m-1}\in e^\perp$ with $\upsilon_i\cdot \upsilon_j=-1/(m-2)$ for $i\ne j$. We denote the Gram matrix of
\[
 (1,\mathbf{0}),\quad(1,ce),\quad(1,e),\quad
 (1,\upsilon_1),\ldots,(1,\upsilon_{m-1}),\qquad 0<c<1,
\]
for the Lorentz inner product $\langle(t_1,u),(t_2,v)\rangle=t_1t_2-u\cdot v$ by
$P(c)$. This matrix is entrywise nonnegative and has at most one
positive eigenvalue. Thus, we have
\begin{equation}\label{eq:uniform-lower}
 \Psi_m(P(c))
=(1+c)\left(\frac{m-1}{m-2}\right)^{\binom{m-1}{2}}
\xrightarrow[c\to 1^-]{} K_m.
\end{equation}
To make all entries strictly positive, let
$P_\varepsilon(c)=(I_{m+2}+\varepsilon J_{m+2})P(c)(I_{m+2}+\varepsilon J_{m+2})$ for
$\varepsilon>0$. The invertibility of $I_{m+2}+\varepsilon J_{m+2}$ ensures that
this congruence preserves inertia. In the expansion of $P_\varepsilon(c)$, all summands
are entrywise nonnegative and each entry of
$\varepsilon^2J_{m+2}P(c)J_{m+2}$ is positive. Thus,
$P_\varepsilon(c)\in\mathcal L_{m+2}^{+}$.
For fixed $c$,
$\Psi_m(P_\varepsilon(c))\longrightarrow\Psi_m(P(c))$ as
$\varepsilon\to0^+$. As $c\to1$ in
\eqref{eq:uniform-lower}, we arrive at $\sup_{P\in\mathcal L_{m+2}^+}\Psi_m(P)\ge K_m$.

Now we turn to proving Theorem~\ref{thm:intro-second}.
\begin{proof}[Proof of Theorem~\ref{thm:intro-second}]
We use induction on $m$ to prove that $\Phi_m(w;y)<K_m$
in every finite dimension $n>m$. According to Lemma~\ref{lem:uniform-boundary}, if $\Phi_m(w;y)>K_m$ for some configuration
$(w;y)\in\mathscr{D}_{m,n}$, then
$\Phi_m$ attains its global maximum at an interior
configuration with $0<|w|<1$. If the supremum equals $K_m$, then any configuration
satisfying $\Phi_m(w;y)=K_m$ is a global maximizer. If $\Phi_m(w;y_1,\ldots,y_m)=K_m$, then $w\ne\mathbf{0}$, since
$\Phi_m(\mathbf{0};y)\le K_{m+1}/2<K_m$ by the proof of
Lemma~\ref{lem:uniform-boundary}.
For $m=3$, such a maximizer is excluded by Lemma~\ref{lem:uniform-pole}.

For $m\ge4$, we assume that $
 \Phi_{m-1}(v;u_1,\ldots,u_{m-1})<K_{m-1}$
for every finite dimension $n>m-1$ and every configuration
$(v;u_1,\ldots,u_{m-1})\in\mathscr D_{m-1,n}$.
By Lemma~\ref{lem:uniform-pole}, the maximizer has an equidistant
pole denoted by $y_1$. For $j>1$, let
\[
 z_j=\frac{(m-2)y_j+y_1}{\sqrt{(m-3)(m-1)}}.
\]
The vectors $z_2,\ldots,z_m$ are pairwise distinct and satisfy
$|z_j|=1$ and $z_j\cdot y_1=0$ for every $j>1$. From
$w_\perp=\sum_{j>1}z_j$ and \eqref{eq:uniform-sum}, we deduce that
\[
 w=-\frac{y_1}{m-2}
   +\frac{\sqrt{(m-3)(m-1)}}{m-2}\,w_\perp.
\]
Thus, for $2\le j\le m$, we have
\begin{align*}
 \delta &= \frac{(m-3)(m-1)}{(m-2)^2}(1-|w_\perp|^2),
 & D_{1j}&=a_1= \frac{m-1}{m-2},\\
 D_{ij} &= \frac{(m-3)(m-1)}{(m-2)^2}(1-z_i\cdot z_j) \quad (1<i<j),
 & a_j &= \frac{(m-3)(m-1)}{(m-2)^2}(1-w_\perp\cdot z_j).
\end{align*}
Substituting the above factors into the definition of
$\Phi_m(w;y)$, we obtain
\[
 \Phi_m(w;y_1,\ldots,y_m)
 =\left(\frac{m-1}{m-2}\right)^{m-2}
  \left(\frac{(m-3)(m-1)}{(m-2)^2}\right)^{\binom{m-2}{2}}
  \Phi_{m-1}(w_\perp;z_2,\ldots,z_m).
\]
Thus, by the inductive hypothesis we obtain
\[
 \frac{\Phi_m(w;y_1,\ldots,y_m)}{K_m}
 =\frac{\Phi_{m-1}(w_\perp;z_2,\ldots,z_m)}{K_{m-1}}<1.
\]
This contradicts the choice of the maximizer. By Lemma~\ref{lem:uniform-sphere}, $\Psi_m(P)<K_m$ for all $P\in\mathcal L_{m+2}^+$.
Together with the lower bound in \eqref{eq:uniform-lower}, this proves $C_B(m)=K_m$.
\end{proof}
\section{The hypermetric conjecture}\label{sec:hypermetric-conjecture}
Baldi and Kummer
\cite[Section~3]{BK} gave a counterexample to Conjecture~\ref{conj:reduced}, but left open its restriction
to hypermetric ratios. In this section, we consider the general normalized optimal bounding constants for hypermetric ratios.

For $h\in\Z^n$ with $\sum_i h_i=1$, let $d(h)$ denote the normalization
exponent and $C(h)$ the optimal bounding constant. We define the normalized
optimal bounding constant $F(h)$ only when $d(h)>0$. The formulas are
\begin{equation}\label{hyp:normalization}
 d(h):=-\sum_{i<j}h_i h_j=\frac{\sum_i h_i^2-1}{2},\qquad
 C(h):=\sup_{P\in\mathcal L_n^+}R_h(P),\qquad
 F(h):=C(h)^{1/d(h)}.
\end{equation}
In Table~\ref{tab:hypermetric-evidence} we list the hypermetric
constants relevant to this comparison. The triangular and pentagonal
values are established in \cite{HHSw}, while the other
two entries follow from Theorems~\ref{thm:main} and~\ref{thm:intro-second}.

\begin{table}[htbp]
\centering\small
\caption{Bounding constants for hypermetric ratios.}
\label{tab:hypermetric-evidence}
\begin{tabular}{@{}lccc@{}}
\toprule
Weight vector $h$ & $d(h)$ & $C(h)$ & $F(h)$\\
\midrule
$(1,1,-1)$ & $1$ & $2$ & $2$\\
$(1,1,1,-1,-1)$ & $2$ & $4$ & $2$\\
$(2,1,1,-1,-1,-1)$ & $4$ & $4$ & $\sqrt2<2$\\
$(-2,-1,1,1,1,1)$ & $4$ & $27/4$ & $(27/4)^{1/4}<2$\\
\bottomrule
\end{tabular}
\end{table}

By Theorems~\ref{thm:main} and~\ref{thm:intro-second}, we conclude that
\[
 F(h_A(m))=4^{\frac{1}{1+\binom{m-1}{2}}}\le 2,\qquad
 F(h_B(m))=
 \left[2\left(\frac{m-1}{m-2}\right)^{\binom{m-1}{2}}\right]^{\frac{1}{1+\binom{m-1}{2}}}
 \le 2.
\]
For the first type, equality holds precisely when $m=3$ while the normalized
optimal bounding constant is strictly less than $2$ for $m\ge4$. These sharp bounds for the two hypermetric types encourage us to propose Conjecture~\ref{conj:hypermetric-intro}.

Now we consider a special type of hypermetric ratios. For a nontrivial integer weight vector $h$, we denote the negative
mass by $s=s(h)$ and the associated unit-weight vector by $u_s$, i.e.
\[
 s(h)=\sum_{h_i<0}|h_i|,\qquad
 u_s=(\underbrace{1,\ldots,1}_{s+1},
       \underbrace{-1,\ldots,-1}_{s}).
\]
Since $\sum_i h_i=1$, the sum of
positive weights is $s+1$ and $d(u_s)=s$.

To reduce Conjecture~\ref{conj:hypermetric-intro} to unit weights, we compare normalized optimal bounding constants before and after splitting of entry.
\begin{proposition}\label{prop:hyp-split}
For
\[
 h=(h_1,\ldots,h_{n-1},\alpha+\beta),\qquad
 g=(h_1,\ldots,h_{n-1},\alpha,\beta),\qquad \alpha\beta>0
\]
where all weights are nonzero integers and $\sum_{i=1}^{n-1}h_i+\alpha+\beta=1$, we have

\begin{equation}\label{hyp:split-comparison}
 d(g)=d(h)-\alpha\beta>0,\qquad
 C(g)\ge C(h),\qquad
 F(g)\ge F(h)^{d(h)/(d(h)-\alpha\beta)}\ge F(h).
\end{equation}
\end{proposition}
\begin{proof}
Let $E\in\mathbb R^{(n+1)\times n}$ be the matrix obtained by repeating
the last row of $I_n$. For every
$P\in\mathcal L_n^+$, the entries of $EPE^{\mathsf T}$ are positive.
Since the quadratic form of $EPE^{\mathsf T}$
is $\xi\mapsto(E^{\mathsf T}\xi)^{\mathsf T}P(E^{\mathsf T}\xi)$, \(EPE^{\mathsf T}\) has no more positive eigenvalues than \(P\).
Let $L=(\log p_{ij})$ and $\ell=(L_{11},\ldots,L_{nn})^{\mathsf T}$.
By the definition of $R_h(P)$ and the symmetry of $L$, we have
\[
 2\log R_h(P)
 =2\sum_{i<j}h_i h_j L_{ij}+\sum_i h_i(h_i-1)L_{ii}
 =h^{\mathsf T}Lh-h^{\mathsf T}\ell.
\]
Applying the same formula to
$EPE^{\mathsf T}$ with weight vector $g$ and using $E^{\mathsf T}g=h$ gives
\[
 2\log R_g(EPE^{\mathsf T})=(E^{\mathsf T}g)^{\mathsf T}L(E^{\mathsf T}g)
   -(E^{\mathsf T}g)^{\mathsf T}\ell
 =h^{\mathsf T}Lh-h^{\mathsf T}\ell
 =2\log R_h(P).
\]
Hence, $R_g(EPE^{\mathsf T})=R_h(P)$ and
\[C(g)=\sup_{Q\in\mathcal L_{n+1}^{+}} R_g(Q)\ge\sup_{P\in\mathcal L_n^{+}} R_g(EPE^{\mathsf T})=\sup_{P\in\mathcal L_n^{+}} R_h(P)=C(h).\]
For any integral weight vector of
sum one and negative mass $s$, we have
\[
 d(h)=s+\sum_i\binom{|h_i|}{2}.
\]
Hence, $d(g)=d(h)-\alpha\beta\ge s>0$ and
\[
 F(g)=C(g)^{\frac{1}{d(g)}}\ge C(h)^{\frac{1}{d(g)}}
 =F(h)^{\frac{d(h)}{d(g)}}\ge F(h),
\]
where the last inequality is strict when
$1<C(h)<\infty$.
\end{proof}

Starting from $n$ nonzero weights of negative mass $s$, we arrive at
$u_s$ up to iterating $2s+1-n$ same-sign splits in Proposition~\ref{prop:hyp-split}.

\begin{corollary}\label{cor:hyp-split-chain}
For any chain of splits
$h^{(0)}\longrightarrow\cdots\longrightarrow h^{(N)}=u_s$,
we have
\begin{equation}\label{hyp:chain-comparison}
 F(h^{(j)})\ge
 F(h^{(i)})^{\frac{d(h^{(i)})}{d(h^{(j)})}}\ge F(h^{(i)}),\quad 0\le i<j\le N.
\end{equation}
If $1<C(h^{(0)})<\infty$, the second inequality in
\eqref{hyp:chain-comparison} is strict for every $i<j$.
\end{corollary}
Now we are in a position to prove the equivalent form of Conjecture~\ref{conj:hypermetric-intro}.

\begin{proof}[Proof of Proposition~\ref{prop:hyp-equivalence-intro}]
Let $E\in\mathbb R^{(2s+1)\times n}$ be the matrix obtained by
including exactly $|h_i|$ copies of the $i$th row of $I_n$
for each $i=1,\ldots,n$. According to Proposition~\ref{prop:hyp-split} and Corollary~\ref{cor:hyp-split-chain}, for each $P\in\mathcal L_n^+$, the matrix
$P_0=EPE^{\mathsf T}\in\mathcal L_{2s+1}^+$ satisfies
\[
 R_h(P)=R_{u_s}(P_0).
\]

To obtain the lower bound, we index the positive weights of $u_s$ by $0,1,\ldots,s$
and the negative weights by $\bar1,\ldots,\bar s$. For $0<t<1$ and the
standard basis $e_1,\ldots,e_s$ of $\mathbb R^s$, let
\[
 z_0(t)=\mathbf{0},\qquad z_i(t)=(1-t^2)e_i,\qquad z_{\bar i}(t)=(1-t)e_i
 \qquad(1\le i\le s).
\]
Since $|z_i(t)|<1$ for every index, the matrix $P(t)=(p_{ij}(t))$ with entries $p_{ij}(t)=1-z_i(t)\cdot z_j(t)$ has
positive entries. This implies that the quadratic form of $P(t)$ is
nonpositive on $\mathbf1^\perp$. Thus, $P(t)\in\mathcal L_{2s+1}^+$.
By orthogonality, the only factors of $R_{u_s}(P(t))$ that differ from
one are $p_{\bar i\bar i}(t)=t(2-t)$ and $p_{i\bar i}(t)=t(1+t-t^2)$. Hence,
\begin{equation}\label{hyp:unit-sharpness}
 R_{u_s}(P(t))=\left(\frac{2-t}{1+t-t^2}\right)^s
 \longrightarrow 2^s\qquad(t\to0^+).
\end{equation}
It follows that $C(u_s)\ge2^s$. Under the assumption of Conjecture~\ref{conj:hypermetric-intro},
$d(u_s)=s$ leads to the same upper bound $C(u_s)\le2^s$. Conversely, if
$C(u_s)=2^s$ for every $s\ge1$, then we have $C(h)\le2^s$ and
\begin{equation}\label{eq:chdh} F(h)\le2^{s/d(h)}\le2\end{equation} by \begin{equation}\label{hyp:replication-bound}
 C(h)\le C(u_s),\qquad
 d(h)=s+\sum_i\binom{|h_i|}{2}\ge s.
\end{equation} The last inequality in \eqref{eq:chdh} is
strict when some $|h_i|\ge2$.
\end{proof}

If Conjecture~\ref{conj:hypermetric-intro} holds, then the upper bound of normalized optimal bounding constant also controls
nonnegative combinations of hypermetric exponents. More specifically, for
$\lambda_\ell\ge0$ and $d_\lambda=\sum_\ell\lambda_\ell d(h^{(\ell)})>0$, one can deduce from Conjecture~\ref{conj:hypermetric-intro} that
\[
 \prod_\ell R_{h^{(\ell)}}(P)^{\lambda_\ell}\le2^{d_\lambda},
 \qquad
 \left(\sup_{P\in\mathcal L_n^+}
 \prod_\ell R_{h^{(\ell)}}(P)^{\lambda_\ell}\right)^{1/d_\lambda}\le2.
\]
This means the scope of the conjectured bound would extend from individual hypermetric
vectors to the cone they generate.

The comparison \eqref{hyp:replication-bound} transfers any
unit-weight estimate to general hypermetric vectors.
Now we express the ratio of $u_s$ as an Euclidean distance
product, which will be used to prove an
upper bound for every integral hypermetric weight vector.

Let $d_{\mathrm E}$ be any finite dimension. We choose pairwise distinct
points $a_1,\ldots,a_s\in\mathbb R^{d_{\mathrm E}}$, arbitrary points
$b_1,\ldots,b_s\in\mathbb R^{d_{\mathrm E}}$ and
$q=(q_1,\ldots,q_s)\in(0,\infty)^s$. Let
$a=(a_1,\ldots,a_s)$ and $b=(b_1,\ldots,b_s)$.
We call $(a,b,q)$ an admissible configuration and define
\begin{equation}\label{uw:eq:euclidean-product}
 \mathcal F_s(a,b,q):=
 \frac{\displaystyle
  \prod_{i<k}|a_i-a_k|^2
  \prod_{j<\ell}\bigl(|b_j-b_\ell|^2+q_j+q_\ell\bigr)
  \prod_j q_j}
 {\displaystyle\prod_{i,j}\bigl(|a_i-b_j|^2+q_j\bigr)}.
\end{equation}

\begin{proposition}\label{uw:prop:bridge}
The optimal bounding constant for the
unit-weight vector $u_s$ is
\begin{equation}\label{uw:eq:sup-bridge}
 C(u_s)=2^s\sup_{d_{\mathrm E},a,b,q}\mathcal F_s(a,b,q).
\end{equation}
\end{proposition}

\begin{proof}
We label the positive indices $0,\ldots,s$ and the negative indices
$\bar1,\ldots,\bar s$. Let $P=(p_{\mu\nu})\in\mathcal L_{2s+1}^+$. Since the diagonal
entries $p_{ii}$ for $0\le i\le s$ have exponent zero in the ratio,
we replace them by zero. Let
\[
 \Lambda=diag\left(
  1,\frac{1}{p_{01}},\ldots,\frac{1}{p_{0s}},
  \frac{1}{p_{0\bar 1}},\ldots,\frac{1}{p_{0\bar s}}
 \right).
\]
By \eqref{scalingaction}, this diagonal scaling preserves the ratio and the resulting matrix $\widehat P$ has at most one positive eigenvalue. Let $Q$ be the principal submatrix obtained from $\widehat P$ by
deleting row $0$ and column $0$. Thus,
\[
 \widehat P=
 \begin{pmatrix}
  0 & \mathbf 1_{2s}^{\mathsf T}\\
  \mathbf 1_{2s} & Q
 \end{pmatrix}.
\]
Let $G$ be the $2s\times 2s$ symmetric matrix with entries \[
 G_{ij}=Q_{i,\bar 1}+Q_{j,\bar 1}-Q_{\bar 1,\bar 1}-Q_{ij},
\]whose rows and columns
are indexed by $1,\ldots,s,\bar 1,\ldots,\bar s$.

The principal submatrix of $\widehat P$ on indices
$0$ and $\bar 1$ is $\begin{pmatrix}0&1\\1&Q_{\bar 1\bar 1}\end{pmatrix}$.
This principal submatrix has one positive eigenvalue. Hence, its Schur complement is
negative semidefinite and $G$ is positive semidefinite. Let $d_{\mathrm E}=\operatorname{rank}G$ and choose vectors
$y_i\in\mathbb R^{d_{\mathrm E}}$ such that
$y_i\cdot y_j=G_{ij}$ for all $i,j\ne0$. It follows that
$|y_i-y_j|^2=G_{ii}+G_{jj}-2G_{ij}=2Q_{ij}-Q_{ii}-Q_{jj}$.
Let $a=(a_i)_{i=1}^s$, $b=(b_j)_{j=1}^s$, and $q=(q_j)_{j=1}^s$, where
\[
 a_i=y_i,\qquad b_j=y_{\bar j},\qquad q_j=Q_{\bar j,\bar j}>0.
\]
Since $Q_{ii}=0$ at each positive index, we have
$|a_i-a_k|^2=2Q_{ik}>0$ for $i\ne k$. Thus, $a_1,\ldots,a_s$ are distinct. Every off-diagonal entry in row $0$ of $\widehat P$ equals one, and
$\widehat p_{00}$ has exponent zero in the ratio. Substituting
$2Q_{ij}=|y_i-y_j|^2+Q_{ii}+Q_{jj}$ into the remaining factors, we obtain
\[
\begin{aligned}
 R_{u_s}(P)
 &=\frac{\displaystyle
      \prod_{i<k}Q_{ik}\,
      \prod_{j<\ell}Q_{\bar j,\bar\ell}\,
      \prod_j q_j}
     {\displaystyle\prod_{i,j}Q_{i,\bar j}}\\
 &=2^{\,s^2-2\binom{s}{2}}\,
   \frac{\displaystyle
      \prod_{i<k}|a_i-a_k|^2\,
      \prod_{j<\ell}\bigl(|b_j-b_\ell|^2+q_j+q_\ell\bigr)\,
      \prod_j q_j}
     {\displaystyle\prod_{i,j}\bigl(|a_i-b_j|^2+q_j\bigr)}\\
 &=2^s\mathcal F_s(a,b,q).
\end{aligned}
\]
Conversely, for any admissible configuration, set $V_\infty=(1,\mathbf{0},1)$ and
\begin{align}
 V_+(a_i)&=\left(\frac{|a_i|^2+1}{2},\,a_i,\,
                    \frac{|a_i|^2-1}{2}\right),\label{uw:eq:null-chart}\\
 V_-(b_j,q_j)&=\left(\frac{|b_j|^2+q_j+1}{2},\,b_j,\,
                    \frac{|b_j|^2+q_j-1}{2}\right).\label{uw:eq:timelike-chart}
\end{align}
Let $X=(t,y,u)$ and $X'=(t',y',u')$ be any two of the vectors
$V_+(a_i)$ and $V_-(b_j,q_j)$. It is easily seen that $t-t'=u-u'$. Thus,
\[
 \langle X-X',X-X'\rangle_L
 =(t-t')^2-|y-y'|^2-(u-u')^2=-|y-y'|^2.
\]
Expanding the left-hand side of the identity above and solving for $\langle X,X'\rangle_L$,
we obtain
\begin{equation}\label{uw:eq:chart-factors}
 2\langle X,X'\rangle_L
 =|y-y'|^2+\langle X,X\rangle_L+\langle X',X'\rangle_L.
\end{equation}
Since $V_\infty=(1,\mathbf 0,1)$, we have
$\langle V_\infty,X\rangle_L=t-u=1$. The diagonal entries of the
Lorentz Gram matrix are
\[
 \langle V_\infty,V_\infty\rangle_L=0,\qquad
 \langle V_+(a_i),V_+(a_i)\rangle_L=0,\qquad
 \langle V_-(b_j,q_j),V_-(b_j,q_j)\rangle_L=q_j.
\]

For $\kappa>0$, let $P_\kappa$ be the Lorentz Gram matrix of the $2s+1$ vectors
\[
 V_\infty+(\kappa,\mathbf 0,0),\qquad
 V_+(a_1)+(\kappa,\mathbf 0,0),\ldots,V_+(a_s)+(\kappa,\mathbf 0,0),\qquad
 V_-(b_1,q_1),\ldots,V_-(b_s,q_s).
\]
Since the time coordinate of each vector exceeds the Euclidean norm
of its spatial coordinates, we have that every entry of $P_\kappa$ is positive.
Express each vector defining $P_\kappa$ as $(t_i,z_i)$, where $t_i$ is
its time coordinate and $z_i$ contains its spatial coordinates.
By the definition of the Lorentz Gram matrix, for every
$c=(c_i)\in\mathbb R^{2s+1}$, we have
\[
 c^{\mathsf T}P_\kappa c
 =\sum_{i,j}c_ic_j(t_it_j-z_i\cdot z_j)
 =\left(\sum_i c_it_i\right)^2-\left|\sum_i c_iz_i\right|^2.
\]
If $P_\kappa$ had at least two positive eigenvalues, two corresponding
orthonormal eigenvectors would span a plane on which
$c^{\mathsf T}P_\kappa c>0$ for every nonzero $c$. On this plane, the
single linear equation $\sum_i c_it_i=0$ has a nonzero solution, a contradiction. Thus, $P_\kappa$ has at most one positive eigenvalue.
Since its diagonal entries are positive, it has exactly one positive eigenvalue. It follows that
$P_\kappa\in\mathcal L_{2s+1}^+$.

As $\kappa\to0^+$, we have
\[
 \lim_{\kappa\to0^+}R_{u_s}(P_\kappa)=2^s\mathcal F_s(a,b,q).
\]
Hence, $C(u_s)\ge 2^s\mathcal F_s(a,b,q)$ for every admissible
configuration. Together with the upper bound already proved, this
establishes \eqref{uw:eq:sup-bridge}.
\end{proof}

By Proposition~\ref{uw:prop:bridge}, it suffices to bound
$\mathcal F_s(a,b,q)$ uniformly over all admissible configurations.
Let $I_+=\{1,\ldots,s\}$,
$I_-=\{\bar1,\ldots,\bar s\}$ and
\[
 (\xi_i,\tau_i)=(a_i,0),\qquad
 (\xi_{\bar i},\tau_{\bar i})=(b_i,q_i)\quad(1\le i\le s),\qquad
 \Delta_{k\ell}=|\xi_k-\xi_\ell|^2+\tau_k+\tau_\ell .
\]
For $u>0$, denote $D_{k\ell}(u)=u\Delta_{k\ell}$ and $\theta_k(u)=e^{-u\tau_k}$.
For each index $k$, denote the Gaussian function
\[
 f_k(z;u)=\left(\frac{2u}{\pi}\right)^{d_{\mathrm E}/4}
 e^{-u|z-\xi_k|^2},
 \qquad z\in\mathbb R^{d_{\mathrm E}}.
\]
The subspace of $L^2(\mathbb R^{d_{\mathrm E}})$
spanned by these functions is denoted by $V(u)$. Let
$\varphi_1(\cdot;u),\ldots,\varphi_r(\cdot;u)$ be an orthonormal basis of $V(u)$.
Hence, each $f_k(\cdot;u)$ can be expanded as
\[
 f_k(z;u)=\sum_{j=1}^r\omega_{kj}(u)\varphi_j(z;u).
\]
We denote the coordinate vector of $f_k(\cdot;u)$ by
$\omega_k(u)=(\omega_{k1}(u),\ldots,\omega_{kr}(u))^{\mathsf T}$. A direct calculation gives
\[
 \omega_k(u)\cdot\omega_\ell(u)
 =\int_{\mathbb R^{d_{\mathrm E}}}f_k(z;u)f_\ell(z;u)\,\mathrm dz
 =e^{-u|\xi_k-\xi_\ell|^2/2}.
\]
Let
\[
 \mathcal X(u)=\sum_{i\in I_+}\omega_i(u)\omega_i(u)^{\mathsf T}
 -\sum_{j\in I_-}\theta_j(u)\omega_j(u)\omega_j(u)^{\mathsf T}.
\]
By applying the identity
\[
 \sum_{j=1}^s\bigl(\log q_j+\log(2q_j)\bigr)
 =2\sum_{j=1}^s\log q_j+s\log2
\] and
\[
 \int_0^\infty(e^{-ux}-e^{-uy})
 \frac{\mathrm du}{u}
 =\log\frac{y}{x},\qquad x,y>0,
\]
we obtain
\begin{equation}\label{uw:eq:area}
 2\log\mathcal F_s(a,b,q)+s\log2
 =\int_0^\infty\tr(\mathcal X(u)-\mathcal X(u)^2)
 \frac{\mathrm du}{u}.
\end{equation}
We construct a greedy matching in the complete bipartite graph
with vertex classes $I_+$ and $I_-$. At step $k$,
we choose an edge $x_k\to y_k$ minimizing $\Delta_{xy}$ over
all remaining edges $x\to y$. If more than one edges attain the minimum, we choose the first
one according to a prescribed ordering of all edges.
We remove the two endpoints and these edges before proceeding
to the next step. After $s$ steps, we obtain $s$ matched pairs
\[
 e_1=(x_1,y_1),\ldots,e_s=(x_s,y_s).
\]
For each $1\le k\le s$, let
\[
 v_{e_k}(u)=v_{x_k}(u)=v_{y_k}(u)=D_{x_ky_k}(u).
\]
By the construction of the matching, we have
\[
 v_{e_1}(u)\le v_{e_2}(u)\le\cdots\le v_{e_s}(u).
\]

We call $x_k\to y_k$ the \emph{internal edge} of $e_k$.
For each $\ell>k$, the edge $x_\ell\to y_k$ is called an \emph{incoming edge}, while the
edge $x_k\to y_\ell$ is called
an \emph{outgoing edge}. The minimality of
$\Delta_{x_ky_k}$ implies
\[
 D_{x_\ell y_k}(u)\ge v_{e_k}(u)
 \quad\text{and}\quad
 D_{x_ky_\ell}(u)\ge v_{e_k}(u),
 \qquad k<\ell\le s.
\]

\begin{example}
For $s=3$, we consider the points $a=(0,3,7)$ and
$b=(0,4,9)$ on the real line, with $q=(1,1,1)$.
The successive minima of $\Delta_{i\bar j}=(a_i-b_j)^2+1$
are $1$, $2$ and $5$, attained at $(1,\bar1)$, $(2,\bar2)$
and $(3,\bar3)$, respectively. Thus, we have $x_k=k$ and $y_k=\bar k$.
For instance, $x_2\to y_1$ is an incoming edge of $e_1$,
while $x_1\to y_2$ is an outgoing edge of $e_1$.
Both edges are removed before $e_2$ is chosen.
The diagrams below illustrate the edges assigned to each
matched pair. The number on each arrow denotes the
corresponding value of $\Delta_{xy}$.

\medskip
\centering
\begin{tikzpicture}[
  >=latex,
  vertex/.style={
    circle,draw,fill=white,
    inner sep=0pt,
    minimum size=17pt,
    line width=.5pt,
    font=\small
  },
  matched/.style={
    vertex,
    line width=.9pt
  },
  internal/.style={
    ->,line width=1.3pt
  },
  incoming/.style={
    ->,line width=.55pt
  },
  outgoing/.style={
    ->,line width=.75pt,
    dash pattern=on 3pt off 2pt
  },
  weight/.style={
    font=\footnotesize,
    inner sep=1.5pt
  },
  stage/.style={
    font=\small,
    inner sep=0pt
  },
  key/.style={
    font=\footnotesize,
    anchor=west,
    inner sep=0pt
  }
]

\node[matched] (x1) at (-1.06,0) {$x_1$};
\node[matched] (y1) at (1.06,0) {$y_1$};

\node[vertex] (a2) at (-.75,1.37) {$x_2$};
\node[vertex] (a3) at (1.42,1.37) {$x_3$};
\node[vertex] (b2) at (.75,-1.37) {$y_2$};
\node[vertex] (b3) at (-1.42,-1.37) {$y_3$};

\draw[internal] (x1) --
  node[weight,above] {$1$} (y1);

\draw[incoming] (a2) --
  node[weight,above right] {$10$} (y1);
\draw[incoming] (a3) --
  node[weight,right=1.5pt] {$50$} (y1);

\draw[outgoing] (x1) --
  node[weight,below left] {$17$} (b2);
\draw[outgoing] (x1) --
  node[weight,left=1.5pt] {$82$} (b3);

\node[stage] at (0,-2.05) {$e_1$ (5 edges)};

\begin{scope}[xshift=5cm]
  \node[matched] (x2) at (-1.06,0) {$x_2$};
  \node[matched] (y2) at (1.06,0) {$y_2$};

  \node[vertex] (c3) at (-.75,1.37) {$x_3$};
  \node[vertex] (d3) at (.75,-1.37) {$y_3$};

  \draw[internal] (x2) --
    node[weight,above] {$2$} (y2);

  \draw[incoming] (c3) --
    node[weight,above right] {$10$} (y2);

  \draw[outgoing] (x2) --
    node[weight,below left] {$37$} (d3);

  \node[stage] at (0,-2.05) {$e_2$ (3 edges)};
\end{scope}

\begin{scope}[xshift=10cm]
  \node[matched] (x3) at (-1.06,0) {$x_3$};
  \node[matched] (y3) at (1.06,0) {$y_3$};

  \draw[internal] (x3) --
    node[weight,above] {$5$} (y3);

  \node[stage] at (0,-2.05) {$e_3$ (1 edge)};
\end{scope}

\draw[line width=.25pt] (2.5,-2.24) -- (2.5,1.78);
\draw[line width=.25pt] (7.5,-2.24) -- (7.5,1.78);

\draw[internal] (-.52,-2.74) -- (.30,-2.74);
\node[key] at (.46,-2.74) {Internal edge};

\draw[incoming] (3.36,-2.74) -- (4.18,-2.74);
\node[key] at (4.34,-2.74) {Incoming edge};

\draw[outgoing] (7.49,-2.74) -- (8.31,-2.74);
\node[key] at (8.47,-2.74) {Outgoing edge};

\end{tikzpicture}
\makeatletter
\def\@captype{figure}
\makeatother
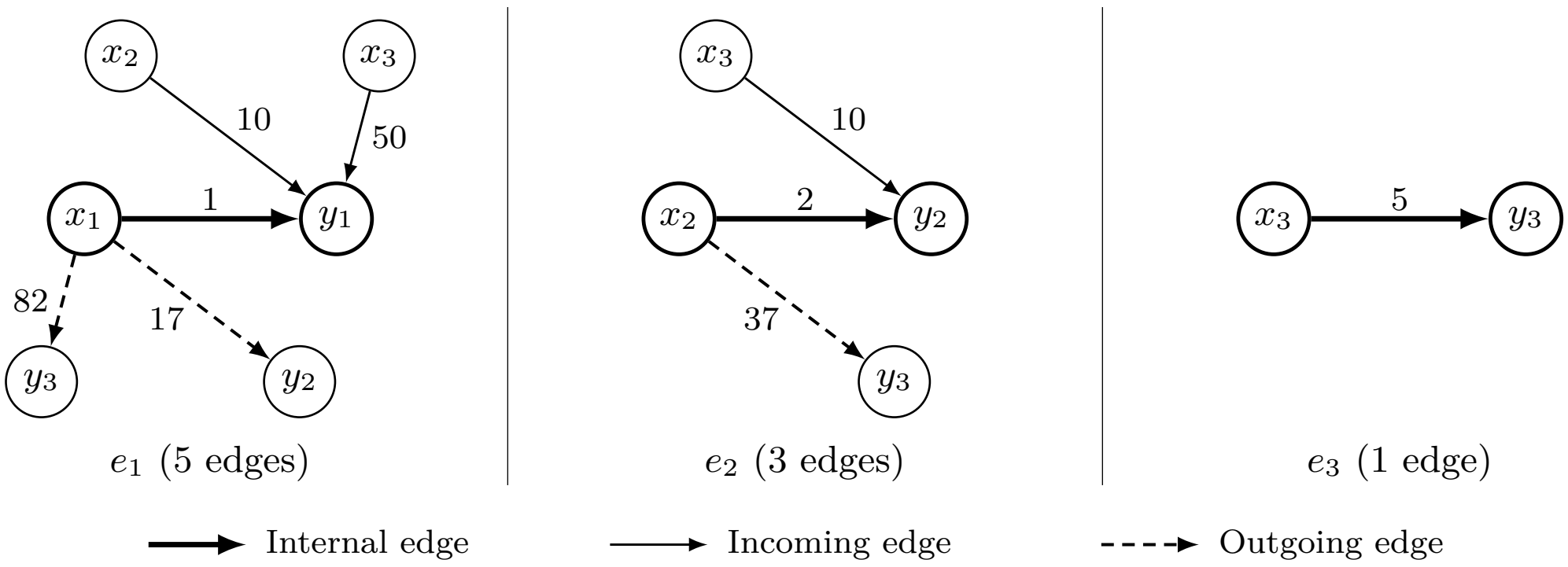
\caption{Assignment of the edges of $K_{3,3}$ to the matched pairs $e_1$, $e_2$ and $e_3$.}
\label{fig:uw-matching}
\medskip
\end{example}
For $0<\alpha<1$, let
\begin{equation}\label{uw:eq:levels}
 V=\frac{\alpha}{2},\qquad \mu=\frac{2}{\alpha}-1,\qquad
 T=Ve^{-\mu},\qquad \gamma=1-V.
\end{equation}
For each fixed $u>0$, we retain the pairs $e$ satisfying
$v_e(u)\ge T$ and let
\[
 \mathcal Y(u)=
 \sum_{\substack{e=(x,y)\\v_e(u)\ge T}}
 \left(\omega_x(u)\omega_x(u)^{\mathsf T}
 -\theta_y(u)\omega_y(u)\omega_y(u)^{\mathsf T}\right).
\]
A retained pair is called
short if $v_e(u)<V$ and long otherwise.
Define
\[
 g(t)=
 \begin{cases}
  0,     & t\le 0,\\
  t-t^2, & 0<t<1,\\
  1-t,   & t\ge 1.
 \end{cases}
\] Now we proceed to estimate the omitted pairs
to the integral in \eqref{uw:eq:area}.

\begin{lemma}\label{uw:lem:omit}
For each admissible configuration, we have
\begin{equation}\label{uw:eq:omit}
 2\log\mathcal F_s(a,b,q)+s\log2
 \le s(4\sqrt T-T)
 +\int_0^\infty\tr g(\mathcal Y(u))\frac{\mathrm du}{u}.
\end{equation}
\end{lemma}

\begin{proof}
For each omitted pair $e=(x,y)$, let
\[
 A_e(u)=\omega_x(u)\omega_x(u)^{\mathsf T}
 -\theta_y(u)\omega_y(u)\omega_y(u)^{\mathsf T}.
\]
Since $A_e(u)$ is the difference of two positive semidefinite
matrices of rank one, it has at most one positive eigenvalue
and at most one negative eigenvalue. Let
\[
 d_+(u)=\max\{\lambda_{\max}(A_e(u)),0\},\qquad
 d_-(u)=\max\{-\lambda_{\min}(A_e(u)),0\}.
\] Since
$\theta_y(u)(\omega_x(u)\cdot\omega_y(u))^2=e^{-v_e(u)}$, we have
\[
 d_+(u)-d_-(u)=1-\theta_y(u),\qquad
 d_+(u)d_-(u)=\theta_y(u)-e^{-v_e(u)}.
\]
As $0<\theta_y(u)\le1$ and
$A_e(u)\preceq\omega_x(u)\omega_x(u)^{\mathsf T}\preceq I$,
we obtain $0\le d_-(u)\le d_+(u)\le1$ and
\[
 d_+(u)^2
 =d_+(u)(1-\theta_y(u))+\theta_y(u)-e^{-v_e(u)}
 \le1-e^{-v_e(u)}\le v_e(u).
\]

Denote $A_e(u)=A_e^+(u)-A_e^-(u)$, where
$A_e^+(u)$ and $A_e^-(u)$ are the positive and negative parts
of $A_e(u)$, respectively.
For any real symmetric matrix $M$ of the same size as $A_e(u)$,
let $\lambda_1\le\cdots\le\lambda_m$ and
$\mu_1\le\cdots\le\mu_m$ be the eigenvalues of $M$ and
$M+A_e^+(u)$, respectively. By rank-one interlacing, we have
\[
 \lambda_1\le\mu_1\le\lambda_2\le\mu_2
 \le\cdots\le\lambda_m\le\mu_m.
\]
Thus, the intervals $[\lambda_k,\mu_k]$ have disjoint
interiors and total length
\[
 \sum_{k=1}^m(\mu_k-\lambda_k)=\tr A_e^+(u)=d_+(u).
\]
Since $d_+(u)\le\sqrt{v_e(u)}<\sqrt T<1/2$ and $g'(t)$ is decreasing
on $(0,1/2)$ and nonpositive outside $(0,1/2)$, we have
\[
 \tr g(M+A_e^+(u))-\tr g(M)
 =\sum_{k=1}^m\int_{\lambda_k}^{\mu_k}
   g'(t)\,\mathrm dt
 \le\int_0^{d_+(u)}g'(t)\,\mathrm dt
 =d_+(u)-d_+(u)^2.
\]
Similarly, we obtain from $g'(t)\ge-1$ that
\[
 \tr g(M+A_e(u))-\tr g(M+A_e^+(u))\le d_-(u).
\]
Combining these two inequalities yields
\[
 \begin{aligned}
  \tr g(M+A_e(u))-\tr g(M)&\le d_+(u)-d_+(u)^2+d_-(u)\\
  &\le 2d_+(u)-d_+(u)^2 \le 2\sqrt{v_e(u)}-v_e(u).
 \end{aligned}
\]
Using
$t-t^2\le g(t)$ for all $t\in\mathbb R$, we obtain
\[
 \begin{aligned}
  \tr(\mathcal X(u)-\mathcal X(u)^2)&\le\tr g(\mathcal X(u))\\
  &\le\tr g(\mathcal Y(u)) +\sum_{e:\,v_e(u)<T}(2\sqrt{v_e(u)}-v_e(u)).
 \end{aligned}
\]
For each pair $e=(x,y)$, we have
\[
 \int_0^{T/\Delta_{xy}}
 (2\sqrt{v_e(u)}-v_e(u))\frac{\mathrm du}{u}
 =\int_0^T(2\sqrt v-v)\frac{\mathrm dv}{v}
 =4\sqrt T-T.
\]
Summing over all $s$ pairs and applying
\eqref{uw:eq:area}, we proves \eqref{uw:eq:omit}.
\end{proof}

Restricting $I_+$ and $I_-$
to the retained indices results in sets denoted by $I_+(u)$ and $I_-(u)$. Using
$i\in I_+(u)$, $j\in I_-(u)$ and $k,\ell\in I_+(u)\cup I_-(u)$.
Let $W(u)$ be the matrix with columns $W_i(u)=\omega_i(u)$ and
$W_j(u)=\sqrt{2\theta_j(u)}\,\omega_j(u)$. Denote
\[
 \begin{aligned}
  K(u)&=W(u)^{\mathsf T}W(u),\qquad Q(u)=(I+W(u)W(u)^{\mathsf T})^{-1},\\
  U(u)&=Q(u)^{1/2}W(u),\qquad \Pi(u)=(\pi_{k\ell}(u))=U(u)^{\mathsf T}U(u)=I-(I+K(u))^{-1}.
 \end{aligned}
\]
Let $p_k(u)=\pi_{kk}(u)$, $H(u)=(\pi_{i\ell}(u))_{i,\ell\in I_+(u)}$ and
$g_0(z)=g(z/(1-z))$ for $0\le z<1$. To estimate
the integral of $\tr g(\mathcal Y(u))$, we derive
an bound for $\tr g(\mathcal Y(u))$ in terms of
the Gram matrix associated with the retained pairs.

\begin{lemma}\label{uw:lem:trace}
For $c=7/20$ and $0\le\lambda_j\le1$, we have
\begin{equation}\label{uw:eq:trace}
 \tr g(\mathcal Y(u))\le\tr g_0(H(u))+
 \sum_j\lambda_j\left(cp_j(u)-\sum_i\pi_{ij}(u)^2\right).
\end{equation}
\end{lemma}
\begin{proof}
Let $A=\sum_i U_i(u)U_i(u)^{\mathsf T}$ and $B=\sum_j U_j(u)U_j(u)^{\mathsf T}$,
where $U_k(u)$ denotes column $k$ of $U(u)$. Since $Q(u)=I-A-B$, we have
$Q(u)^{1/2}(\mathcal Y(u)-I/2)Q(u)^{1/2}=(3A-I)/2$. For
$C=Q(u)^{1/2}(I-A)^{-1/2}$ and $S=A(I-A)^{-1}$, one can see that
\[
 C^{\mathsf T}(\mathcal Y(u)-I/2)C=S-I/2,\qquad
 I-C^{\mathsf T}C=(I-A)^{-1/2}B(I-A)^{-1/2}.
\]
For $\varepsilon\in\{1,-1\}$, let the columns of $E$ be
orthonormal eigenvectors corresponding to all positive
eigenvalues $\delta_1\ge\cdots\ge\delta_r>0$ of
$\varepsilon(S-I/2)$. Let
\[
 D=\diag(\delta_1,\ldots,\delta_r),\qquad
 R=E^{\mathsf T}C^{\mathsf T}CE,\qquad
 F=CER^{-1/2}.
\]
Since $0\prec R\preceq I$, we have
\[
 F^{\mathsf T}F=I,\qquad
 \varepsilon F^{\mathsf T}(\mathcal Y(u)-I/2)F
 =R^{-1/2}DR^{-1/2}.
\]
The matrix $R^{-1/2}DR^{-1/2}$ has the same eigenvalues as
\[
 M=D^{1/2}R^{-1}D^{1/2}\succeq D.
\]
Thus, we have
\[
 \lambda_k\bigl(\varepsilon(\mathcal Y(u)-I/2)\bigr)
 \ge\lambda_k(M)\ge\delta_k,
 \qquad 1\le k\le r.
\]

By applying Jensen's inequality to the
diagonal entries of $M$ and $R^{-1}-I\succeq I-R$, we obtain
\[
 \tr f(M)-\tr f(D)\ge
 \sum_k f'(\delta_k)(M_{kk}-\delta_k)\ge\tr((I-R)Df'(D)).
\]
Since
\[
 I-R=E^{\mathsf T}(I-C^{\mathsf T}C)E
 =E^{\mathsf T}(I-A)^{-1/2}B(I-A)^{-1/2}E,
\]
we have
\[
 \tr((I-R)Df'(D))=\tr(B\mathcal D(A)),
\]
where
\[
 \mathcal D(z)
 =\frac{(3z-1)_+}{2(1-z)^2}
 \min\left\{\frac{(3z-1)_+}{1-z},1\right\},
 \qquad 0\le z<1.
\]
Since $A$ and $H(u)$ have the same nonzero eigenvalues,
we obtain
\begin{equation}\label{eq:tr}
 \tr g(\mathcal Y(u))
 \le\tr g_0(H(u))-\tr(B\mathcal D(A)).
\end{equation}
For $0\le z<1$, we have
\[
 \mathcal D(z)=
 \begin{cases}
 0,
 & 0\le z<\dfrac13,\\[8pt]
 \dfrac{(3z-1)^2}{2(1-z)^3}
 \ge15\left(z-\dfrac13\right)^2\ge z-c,
 & \dfrac13\le z<\dfrac12,\\[8pt]
 \dfrac{3z-1}{2(1-z)^2}\ge1,
 & \dfrac12\le z<1.
 \end{cases}
\]
Thus, we obtain
\[
 \mathcal D(z)\ge(z-c)_+\ge\lambda_j(z-c),
 \qquad 0\le z<1.
\]
Applying this inequality to $A$ yields
\[
 \mathcal D(A)\succeq\lambda_j(A-cI).
\]
Consequently,
\[
 \begin{aligned}
  \tr(B\mathcal D(A))&=\sum_j U_j(u)^{\mathsf T}\mathcal D(A)U_j(u)\\
  &\ge\sum_j\lambda_j \left(U_j(u)^{\mathsf T}AU_j(u)-cp_j(u)\right)\\
  &=\sum_j\lambda_j \left(\sum_i\pi_{ij}(u)^2-cp_j(u)\right).
 \end{aligned}
\]
Combining this estimate with \eqref{eq:tr}, we obtain \eqref{uw:eq:trace}.
\end{proof}

To estimate $\tr g_0(H(u))$, let
\begin{equation}\label{uw:eq:potential}
 L(v)=\min\{2,\alpha(1+\log(v/T))\},\qquad
 \Psi(u)=\sum_i L(v_i(u))p_i(u) .
\end{equation}
By \eqref{uw:eq:levels}, we have $L(V)=2$ and $VL(V)=\alpha$. Let
\[
 w_i(u)=\frac{p_i(u)}{1-p_i(u)},\qquad I_i(u)=\sum_{\ell\in I_+(u),\,\ell\ne i}\pi_{i\ell}(u)^2,
 \qquad J_i(u)=\sum_j\pi_{ij}(u)^2.
\]
By the rank-one inverse formula, we have
\begin{equation}\label{uw:eq:row-distance}
 \begin{aligned}
  w_i(u)&=\omega_i(u)^{\mathsf T}\Big(I+\sum_{k\ne i}W_k(u)W_k(u)^{\mathsf T}\Big)^{-1}\omega_i(u)\\
  &\le1-\frac{2e^{-D_{ij}(u)}}{1+2\theta_j(u)}\le1-\frac23e^{-D_{ij}(u)}
 \end{aligned}
\end{equation}for every negative index $j$.
In particular, $0<w_i(u)<1$. For $0\le w<1$, let
\[
 A(w)=2-2w(1-w),\qquad
 B(w)=\begin{cases}
 \dfrac34\left(1+\dfrac1{1-w}\right),&0\le w\le1/2,\\
 (1+w)^2,&1/2<w<1.
 \end{cases}
\]
We estimate $\tr g_0(H(u))$ by the following lemma.
\begin{lemma}\label{uw:lem:rows}
For each positive index $i$ and negative index $j$, we have
\begin{equation}\label{uw:eq:rows}
 \tr g_0(H(u))-u\frac{\mathrm d\Psi(u)}{\mathrm du}
 \le\sum_{i,j}c_{ij}(u)\pi_{ij}(u)^2
 -\alpha\sum_{i:\,v_i(u)<V}I_i(u),\end{equation} where $\alpha$ satisfies
\[
 (1-w)(1+w)^2\le 2\alpha\qquad(0\le w\le1)
\] and
\[
 c_{ij}(u)=\begin{cases}
 \alpha-L(v_i(u))D_{ij}(u),&T\le v_i(u)<V,\\
 B(w_i(u))-A(w_i(u))D_{ij}(u),&v_i(u)\ge V.
 \end{cases}
\]

\end{lemma}
\begin{proof}
For convenience, denote $p(u)=p_i(u)$ and $w=w_i(u)$ for fixed $i$.
For the $i$th coordinate vector $e_i$, let
\[
 \begin{aligned}
  r_k(u)&=\sqrt u(\xi_k-\xi_i),\qquad \nu(u)=(I+K(u))^{-1}e_i,\\
  z(u)&=W(u)\nu(u),\qquad \Lambda(u)=\sum_k\nu_k(u) r_k(u)W_k(u)^{\mathsf T}.
 \end{aligned}
\]
Since $K(u)\nu(u)=\Pi(u) e_i=e_i-\nu(u)$ and
\[
 \frac{u}{K_{k\ell}(u)}
 \frac{\mathrm dK_{k\ell}(u)}{\mathrm du}
 =r_k(u)\cdot r_\ell(u)-\frac{D_{ik}(u)+D_{i\ell}(u)}2,
\]
differentiating $p(u)=1-e_i^{\mathsf T}(I+K(u))^{-1}e_i$
with respect to $u$ yields
\[
 u\frac{\mathrm dp(u)}{\mathrm du}
 =u\nu(u)^{\mathsf T}\frac{\mathrm dK(u)}{\mathrm du}\nu(u)
 =S(u)+F(u),
\]
where
\[
 S(u)=\sum_kD_{ik}(u)\pi_{ik}(u)^2,\qquad F(u)=\tr(\Lambda(u)^{\mathsf T}\Lambda(u)).
\]
Let $Z(u)=|z(u)|^2-p(u)^2$ and $Z_1(u)=|\Lambda(u)\omega_i(u)|^2$.
Since $|z(u)|^2=p(u)-(\Pi(u)^2)_{ii}$, we have
\[V_0(u):=p(u)-2p(u)^2=I_i(u)+J_i(u)+Z(u).\] Expanding
$K_{k\ell}(u)=(\omega_i(u)\cdot W_k(u))(\omega_i(u)\cdot W_\ell(u))e^{r_k(u)\cdot r_\ell(u)}$ gives
\[
 \begin{aligned}
  \sigma_m(u)&=\frac1{m!}\left|\sum_k\nu_k(u)(\omega_i(u)\cdot W_k(u))r_k(u)^{\otimes m}\right|^2,\\
  |z(u)|^2&=\sum_{m\ge0}\sigma_m(u),\qquad F(u)=\sum_{m\ge1}m \sigma_m(u) .
 \end{aligned}
\]
Since $\sigma_0(u)=p(u)^2$ and $\sigma_1(u)=Z_1(u)$, we have
$Z(u)\ge Z_1(u)$ and $F(u)-Z_1(u)\ge2(Z(u)-Z_1(u))$.

To estimate $Z_1(u)$, we consider
\[
 z(u)=p(u)\omega_i(u)+z_\perp(u),
 \qquad z_\perp(u)\perp\omega_i(u),
 \qquad |z_\perp(u)|^2=Z(u).
\]
Since $\Lambda(u)z(u)=-\sum_{k\ne i}r_k(u)\pi_{ik}(u)^2$
and $|r_k(u)|^2\le D_{ik}(u)$, the Cauchy--Schwarz inequality yields
\[
 Z_1(u)\le(1-w)(S(u)+F(u)).
\]
Combining this estimate with $Z(u)\le F(u)$ and
$2Z(u)\le F(u)+Z_1(u)$, we have
\[
 (1+w^2)Z(u)
 =(1-w)^2Z(u)+2wZ(u)
 \le(1-w)^2F(u)+w(F(u)+Z_1(u))
 \le F(u)+w(1-w)S(u).
\]
Recalling that $A(w)=2-2w(1-w)$, we conclude that
\begin{equation}\label{uw:eq:derivative}
 2u\frac{\mathrm dp(u)}{\mathrm du}
 =2S(u)+2F(u)
 \ge A(w)S(u)+2(1+w^2)Z(u).
\end{equation}

If $v_i(u)<V$, we use the bound
\[
 g_0(t)\le2\alpha t(1-t)\qquad(0\le t<1).
\]
Since $0\preceq H(u)\prec I$, applying this bound
to the eigenvalues of $H(u)$ yields
\[
 g_0(H(u))_{ii}
 \le2\alpha(H(u)-H(u)^2)_{ii}
 =2\alpha(p(u)-p(u)^2-I_i(u)).
\]
Since
\[
 u\frac{\mathrm d}{\mathrm du}L(v_i(u))=\alpha,
 \qquad
 L(v_i(u))F(u)\ge\alpha Z(u),
\]
we obtain
\[
g_0(H(u))_{ii}
 -u\frac{\mathrm d}{\mathrm du}(L(v_i(u))p(u))
\le\alpha V_0(u)-2\alpha I_i(u)
 -L(v_i(u))(S(u)+F(u))
\le\alpha(J_i(u)-I_i(u))-L(v_i(u))S(u).
\]

If $v_i(u)\ge V$, we have $L(v_i(u))=2$.
For $0\le\lambda<1$ and $0\le t\le1$, we have
\[
 g_0(\lambda)
 \le(1+t^2+2t^3)\lambda-2t(1+t)^2\lambda^2.
\]
Applying this inequality to the eigenvalues of $H(u)$,
we obtain
\[
 g_0(H(u))_{ii}
 \le(1+t^2+2t^3)p(u)
 -2t(1+t)^2\bigl(p(u)^2+I_i(u)\bigr).
\]
Choosing $t=\max\{w,1/2\}$ and using $2t(1+t)^2\ge B(w)$,
we get
\[
 g_0(H(u))_{ii}
 \le B(w)(V_0(u)-I_i(u))
 =B(w)(J_i(u)+Z(u)).
\]
Moreover,
\begin{equation}\label{uw:eq:AB}
 B(w)\le2(1+w^2)-\tfrac12(1-w)^2,\qquad
 2A(w)-B(w)\ge\tfrac52(1-w)^2,
\end{equation}
where for $w\le1/2$ we use $1/(1-w)\le1+w+2w^2$.
Combining \eqref{uw:eq:derivative} and \eqref{uw:eq:AB},
we obtain
\[
 \begin{aligned}
g_0(H(u))_{ii}-2u\frac{\mathrm dp(u)}{\mathrm du}&\le B(w)(J_i(u)+Z(u))
 -A(w)S(u)-2(1+w^2)Z(u)\\
 &\le B(w)J_i(u)-A(w)S(u).
 \end{aligned}
\]
Summing over $i$ and using
$S(u)\ge\sum_jD_{ij}(u)\pi_{ij}(u)^2$ in each row
yields \eqref{uw:eq:rows}.
\end{proof}

Taking $w=1/3$ yields
$V\ge8/27$ and $\gamma=1-V\le19/27$.
Combining \eqref{uw:eq:trace} and \eqref{uw:eq:rows}, we obtain
\begin{equation}\label{uw:eq:combined}
 \begin{aligned}
 &\tr g(\mathcal Y(u))-u\frac{\mathrm d\Psi(u)}{\mathrm du}\\
 &\quad\le c\sum_j\lambda_j(u)p_j(u)
 +\sum_{i,j}(c_{ij}(u)-\lambda_j(u))\pi_{ij}(u)^2
 -\alpha\sum_{i:\,v_i(u)<V}I_i(u).
 \end{aligned}
\end{equation}

To estimate the coefficients in \eqref{uw:eq:combined}, let
\[
 C_D=(3e^D/2-1)^{-1},\qquad
 m(D)=\frac{15}{8}\min\{1,(2-D)_+\}
 \qquad(D\ge0).
\]
For a long pair containing $i$, let $w=w_i(u)$.
If $D\ge2$, then $B(w)-A(w)D\le0$.
For $0\le D<2$, using $e^D\le(2+D)/(2-D)$, we have
\[
 6C_D\frac{2+4D}{2-D}
 \ge10+C_D>\ge\frac{6\gamma^2}{V}.
\]
Together with \eqref{uw:eq:AB}, this yields
\begin{equation}\label{uw:eq:common}
 \frac{B(w)-A(w)D}{2-D}
 \le1+w^2-\frac{\gamma^2(1-w)^2}{4VC_D}.
\end{equation}
For $D=D_{ij}(u)$, by \eqref{uw:eq:row-distance} and
$(1-w)B'(w)\le3/2$, we obtain
\[
 B(w)\le B(1-2e^{-D}/3)
 \le\frac{15}{8}+\frac32D.
\]
Since $A(w)\ge3/2$ and for $D<2$,
\[
 1+w^2\le1+\left(1-\frac{2}{3e^2}\right)^2<\frac{15}{8},
\]
we obtain from \eqref{uw:eq:common} that
\[
 c_{ij}(u)\le m(D_{ij}(u)).
\]

For each retained pair $e=(x,y)$, let $v=v_e(u)$ and denote
by $I_e^+$ and $I_e^-$ the sets of positive and negative
indices in later pairs, respectively. For each retained pair $e=(x,y)$, denote $v=v_e(u)=u\Delta_{xy}$
and choose
\[
 \lambda_y(u)=
 \begin{cases}
  1,&T\le v<V,\\[4pt]
  m(v)/2,&v\ge V.
 \end{cases}
\]
Let
\[
 \begin{aligned}
 N_e(v)
 &=c\lambda_y(u)p_y(u)
 -\alpha\mathbf1_{\{v<V\}}I_x(u)\\
 &\quad+(c_{xy}(u)-\lambda_y(u))\pi_{xy}(u)^2\\
 &\quad+\sum_{i\in I_e^+}
 (c_{iy}(u)-\lambda_y(u))\pi_{iy}(u)^2,\\[4pt]
 O_e(v)
 &=\sum_{j\in I_e^-}
 (c_{xj}(u)-\lambda_j(u))\pi_{xj}(u)^2.
 \end{aligned}
\]
By the greedy matching procedure given above, \eqref{uw:eq:combined} becomes
\[
 \tr g(\mathcal Y(u))-u\frac{\mathrm d\Psi(u)}{\mathrm du}
 \le\sum_{e:\,v_e(u)\ge T}
 \bigl(N_e(v_e(u))+O_e(v_e(u))\bigr).
\]

If $I_e^-\ne\varnothing$, let
\begin{equation}\label{uw:eq:nearest}
 \rho_e=\min_{j\in I_e^-}\frac{\Delta_{xj}}{\Delta_{xy}},
 \qquad r_e=T(\rho_e-1),\qquad \eta_e=e^{-r_e}.
\end{equation}
Otherwise, let $\eta_e=0$.
We have
\[
 \int_0^\infty
 \left(\tr g(\mathcal Y(u))
 -u\frac{\mathrm d\Psi(u)}{\mathrm du}\right)
 \frac{\mathrm du}{u}\le
 \sum_e\left(
 \int_T^\infty N_e(v)\frac{\mathrm dv}{v}
 +\int_T^\infty O_e(v)\frac{\mathrm dv}{v}
 \right).
\]

For convenience, let
\[
 \beta=1-\frac{V^2}{1-V},\qquad
 \nu=\min\left\{4,\frac{V}{2T}\right\}.
\]
Since $0<V<1/2$, we have $1/2<\beta<1$ and $0<\nu\le4$.
For $\delta,t\ge0$, let
\[
 \mathcal B_\alpha(\delta,t)
 =\delta^2+t^2-\frac{(t+\delta\sqrt{\beta})^2}{3-\beta},\qquad
 \mathcal A(\alpha)
 =\frac{\mu}{4}\left(
 \mathcal B_\alpha\left(\sqrt{\frac{\alpha}{14}},1+c\right)
 +\frac{\alpha c^2}{7(1-\alpha)}\right).
\]
In the following lemma, we establish upper bounds for the
integrals of $N_e(v)$ and $O_e(v)$ which are independent of $s$.

\begin{lemma}\label{uw:lem:pairs}
For each pair $e$, we have
\begin{align}
 \int_T^\infty N_e(v)\frac{\mathrm dv}{v}
 &\le \mathcal A(\alpha)+\frac{m(0)(1+c)^2}{12}\left(\log(4/V)-1\right),\label{uw:eq:incoming}\\
 \int_T^\infty O_e(v)\frac{\mathrm dv}{v}
 &\le\frac{V\eta_e^\nu}{4}\left(2\log(2/V)-\gamma\right).
 \label{uw:eq:outgoing}
\end{align}
\end{lemma}
\begin{proof}
Let $X(v)=W_x(u)$, $Y(v)=W_y(u)$ and
\[
 M_S(v)=I+\sum_{k\in S}W_k(u)W_k(u)^{\mathsf T},
 \qquad M(v)=M_{\{x,y\}}(v),
\]
where $S$ is a subset of the retained indices.
For a positive definite matrix $N$, denote
$|z|_N^2=z^{\mathsf T}Nz$.
Since
\[
 Q(u)^{-1}-M_S(v)
 =\sum_{k\notin S}W_k(u)W_k(u)^{\mathsf T},
\]
we have
\begin{equation}\label{uw:eq:square}
 \sum_{k\notin S}|W_k(u)^{\mathsf T}Q(u)z|^2
 +z_0^{\mathsf T}Q(u)z=(z+z_0)^{\mathsf T}Q(u)z-|Q(u)z|_{M_S(v)}^2\le\frac14|z+z_0|_{M_S(v)^{-1}}^2.
\end{equation}for any vectors $z,z_0$. Since $|X(v)|=1$, $|Y(v)|^2\le2$ and
$X(v)\cdot Y(v)=\sqrt2\,e^{-v/2}$, we have
\begin{equation}\label{uw:eq:inverse}
 |tY(v)-\sqrt2\,\delta X(v)|_{M(v)^{-1}}^2
 \le\delta^2+t^2-
 \frac{(t+\delta e^{-v/2})^2}{3-e^{-v}}.
\end{equation}

Let $\mathbb E$ denote the average on $[T,V]$ with respect to
$\mathrm dv/v$. Hence,
\[
 \mathbb E[e^{-v/2}]\ge e^{-\mathbb E v/2}>\sqrt\beta.
\]
From Jensen's inequality
and \eqref{uw:eq:inverse} we deduce that
\begin{equation}\label{uw:eq:average}
 \mathbb E|tY(v)-\sqrt2\,\delta X(v)|_{M(v)^{-1}}^2
 \le\mathcal B_\alpha(\delta,t).
\end{equation}

Now we proceed to prove \eqref{uw:eq:incoming}.
For $T\le v<V$, we have $\lambda_y(u)=1$,
$c_{xy}(u)\le\alpha$ and $c_{iy}(u)-1\le7/8$
for each $i\in I_e^+$. Applying \eqref{uw:eq:square} with $S=\{x,y\}$,
$z=Y(v)-\sqrt{\alpha/7}\,X(v)$ and $z_0=cY(v)$, we obtain
\[
 N_e(v)\le\frac14\left(
 \left|(1+c)Y(v)-\sqrt{\frac{\alpha}{7}}\,X(v)\right|_{M(v)^{-1}}^2
 +\frac{\alpha c^2}{7(1-\alpha)}\right).
\]
By \eqref{uw:eq:average} with constant weight, we have
\begin{equation}\label{eq:esti1}
 \int_T^V N_e(v)\frac{\mathrm dv}{v}
 \le\frac\mu4\left(
 \mathcal B_\alpha\left(\sqrt{\frac{\alpha}{14}},1+c\right)
 +\frac{\alpha c^2}{7(1-\alpha)}\right)
 =\mathcal A(\alpha).
\end{equation}

For $v\ge V$, all later pairs are long.
Since $D_{iy}(u)\ge v$ for $i\in I_e^+\cup\{x\}$, we have
\[
 c_{iy}(u)-\lambda_y(u)\le\frac{m(v)}2.
\]
Applying \eqref{uw:eq:square} with $S=\{y\}$,
$z=Y(v)$ and $z_0=cY(v)$ yields
\[
 N_e(v)
 \le\frac{(1+c)^2m(v)}8
 \frac{|Y(v)|^2}{1+|Y(v)|^2}
 \le\frac{(1+c)^2m(v)}{12}.
\]
Moveover,
\begin{equation}\label{eq:esti2}
 \int_V^\infty N_e(v)\frac{\mathrm dv}{v}\le\frac{(1+c)^2m(0)}{12}.
\end{equation}
Combining \eqref{eq:esti1} and \eqref{eq:esti2} yields \eqref{uw:eq:incoming}.

To prove \eqref{uw:eq:outgoing}, it suffices to consider
$I_e^-\ne\varnothing$. Let $\chi_x(v)=|X(v)|_{M(v)^{-1}}^2$.
Applying \eqref{uw:eq:square} with $S=\{x,y\}$,
$z=X(v)$ and $z_0=\mathbf0$ and using
\eqref{uw:eq:inverse}, we obtain
\begin{equation}\label{uw:eq:sum-squares}
 \sum_{j\in I_e^-}\pi_{xj}(u)^2
 \le p_x(u)-\frac{p_x(u)^2}{\chi_x(v)}
 \le\frac{\chi_x(v)}4,\qquad
 \chi_x(v)
 \le\frac{3-2e^{-v}}{6-2e^{-v}}
 =\frac1{2+C_v}.
\end{equation}

For $T\le v<V$, let
\[
 h(v)=(\alpha-\rho_e vL(v))_+.
\]
Since $D_{xj}(u)\ge\rho_e v$ for $j\in I_e^-$,
it follows from \eqref{uw:eq:sum-squares} that
\[
 O_e(v)\le\frac14h(v)\chi_x(v).
\]
If $h(v)$ is not identically zero, applying
\eqref{uw:eq:average} with the nonincreasing weight $h(v)$ gives
\[
 \mathbb E\chi_x(v)
 \le\mathcal B_\alpha(1/\sqrt2,0)
 =\frac{3-2\beta}{6-2\beta}<V,
\]
where the last inequality follows from $\gamma^2<1/2$.
Hence, in either case, we have
\[
 \int_T^V O_e(v)\frac{\mathrm dv}{v}
 \le\frac V4\int_T^V h(v)\frac{\mathrm dv}{v}.
\]
If $T+r_e\ge1$, then $h(v)=0$ on $[T,V)$. Otherwise, let
$z_e\in(0,\mu]$ satisfies $(T+r_e)(1+z_e)e^{z_e}=1$.
Since $T(1+\mu)e^\mu=1$ and $4z\le(1+z)e^z$ for $z\ge0$, we have
\[
 4r_e=4\int_{z_e}^\mu\frac{(2+z)e^{-z}}{(1+z)^2}\,\mathrm dz
 \le\log\frac{\mu^2(1+z_e)}{z_e^2(1+\mu)}.
\]
Substituting $z=\log(v/T)$ into the inequality above yields
\[
 \int_T^V h(v)\frac{\mathrm dv}{v}
 =\frac{\alpha z_e^2}{1+z_e}
 \le\frac{\alpha\mu^2}{1+\mu}e^{-4r_e}
 =2\gamma^2\eta_e^4.
\]
Consequently,
\[
 \int_T^V O_e(v)\frac{\mathrm dv}{v}
 \le\frac{V\gamma^2\eta_e^4}{2}
 \le\frac{V\eta_e^\nu}{4}.
\]

For $v\ge V$, we assume that $B(w_x(u))>A(w_x(u))v$.
Otherwise, $O_e(v)\le0$.
By \eqref{uw:eq:AB}, we have $B(w_x(u))\le 2A(w_x(u))$.
Since $2\nu T\le V\le v$, it follows that
\[
 \nu T\bigl(B(w_x(u))-A(w_x(u))v\bigr)
 \le 2\nu T A(w_x(u))
 \le A(w_x(u))v.
\]
Since $r_e=T(\rho_e-1)$, it follows that
\[
 \bigl(B(w_x(u))-A(w_x(u))\rho_e v\bigr)_+\le\bigl(B(w_x(u))-A(w_x(u))v\bigr)\eta_e^\nu.
\]
Let
\[
 G(v)=\frac{B(w_x(u))-A(w_x(u))v}{2-v},\qquad
 R_x(v)=(1+w_x(u))^2\sum_{j\in I_e^-}\pi_{xj}(u)^2.
\]
By \eqref{uw:eq:sum-squares} and
$p_x(u)=w_x(u)/(1+w_x(u))$, we obtain
\[
 R_x(v)\le w_x(u)(1-w_x(u))-C_vw_x(u)^2.
\]
Combining this inequality with \eqref{uw:eq:common} at $D=v$,
we obtain
\begin{equation}\label{uw:eq:joint}
 \begin{aligned}
 VG(v)+R_x(v)
 &\le V(1+w_x(u))
 -\frac{(2C_vw_x(u)-\gamma(1-w_x(u)))^2}{4C_v}\\
 &\le V(1+w_x(u)).
 \end{aligned}
\end{equation}
By the arithmetic-geometric mean inequality, we have
\[
 G(v)\sum_{j\in I_e^-}\pi_{xj}(u)^2
 =\frac{G(v)R_x(v)}{(1+w_x(u))^2}\le\frac V4.
\]
Consequently,
\[
 O_e(v)\le\frac{V\eta_e^\nu}{4}(2-v)_+
 \qquad(v\ge V).
\]
Combining the estimates on $[T,V]$ and $[V,\infty)$ yields
\[
 \int_T^\infty O_e(v)\frac{\mathrm dv}{v}
 \le\frac{V\eta_e^\nu}{4}
 \left(1+\int_V^2(2-v)\frac{\mathrm dv}{v}\right)
 =\frac{V\eta_e^\nu}{4}
 \left(2\log(2/V)-\gamma\right).
\]
This proves \eqref{uw:eq:outgoing}.
\end{proof}

When $u$ decreases, a pair $e=(x,y)$ is removed at $v_e(u)=T$.
If several pairs are removed at the same value of $u$, we remove them
in the order in which they were matched. We estimate the change in
$\Psi(u)$ by deleting $W_x(u)$ before $W_y(u)$. At the point
of removal, let $\ell_i=L(v_i(u))$ for positive indices and $\ell_j=0$
for negative indices. To estimate the change in $\Psi(u)$ caused by removing a pair,
we establish an upper bound for the increase in $\Psi(u)$
upon deleting a single column of $W(u)$.

\begin{lemma}\label{uw:lem:deletion}
Let $w$ be a column of $W(u)$ with weight $\ell$. Let $d=1-\ell/2$ and
\[
 N=I+\sum_k(1-\ell_k/2)W_k(u)W_k(u)^{\mathsf T},\qquad h=w^{\mathsf T}N^{-1}w,
\]
where the sum is over the remaining columns. Let $\widetilde{\Psi}(u)$ denote the value of $\Psi(u)$ after
deleting the column $w$. We have
\[
 \widetilde{\Psi}(u)-\Psi(u)\le d\phi(dh),
\]
where
\[
 \phi(t)=\frac{2(\sqrt{1+t}-1)}{\sqrt{1+t}+1}
 \qquad (t\ge0).
\]
\end{lemma}
\begin{proof}
Let
\[
 \widetilde Q(u)=(Q(u)^{-1}-ww^{\mathsf T})^{-1},
 \qquad z=w^{\mathsf T}\widetilde Q(u)w.
\]
We have
\[
 Q(u)=\widetilde Q(u)
 -\frac{\widetilde Q(u)ww^{\mathsf T}\widetilde Q(u)}{1+z}.
\]
If $w=W_i(u)$, then
\[
 \pi_{ii}(u)=w^{\mathsf T}Q(u)w
 =z-\frac{z^2}{1+z}=\frac{z}{1+z}.
\]
Since
\[
 \sum_k\ell_k W_k(u)W_k(u)^{\mathsf T}
 =2\bigl(\widetilde Q(u)^{-1}-N\bigr)
\]
where the sum runs over the remaining columns, we obtain
\[
 \widetilde{\Psi}(u)-\Psi(u)
 =\frac{\sum_k\ell_k
 |W_k(u)^{\mathsf T}\widetilde Q(u)w|^2-\ell z}{1+z}=\frac{2\bigl(dz-w^{\mathsf T}
 \widetilde Q(u)N\widetilde Q(u)w\bigr)}{1+z}.
\]
By the Cauchy--Schwarz inequality, we have
\[
 z^2\le (w^{\mathsf T}N^{-1}w)
 \bigl(w^{\mathsf T}\widetilde Q(u)N\widetilde Q(u)w\bigr)
 =h\,w^{\mathsf T}\widetilde Q(u)N\widetilde Q(u)w.
\]
It follows that
\[
 \widetilde{\Psi}(u)-\Psi(u)
 \le\frac{2(dz-z^2/h)}{1+z}=d\phi(dh)
 -\frac{2(1+z-\sqrt{1+dh})^2}{h(1+z)}\le d\phi(dh).
\]
\end{proof}
Combining the preceding integral estimates with the bound on the
change in $\Psi(u)$ under column deletion, we are in the position to prove
Theorem~\ref{uw:thm:main}.
\begin{proof}[Proof of Theorem~\ref{uw:thm:main}]
The lower bound follows from \eqref{hyp:unit-sharpness}.
For the upper bound, we choose the smallest $\alpha$ satisfying
the hypothesis of Lemma~\ref{uw:lem:rows} and obtain from
\eqref{uw:eq:levels} that
\[
 \alpha=\frac{16}{27},\qquad V=\frac8{27},\qquad
 \mu=\frac{19}{8},\qquad T=\frac8{27}e^{-19/8},\qquad
 \gamma=\frac{19}{27}.
\]
Replacing $\beta$ by $7/8$ in $\mathcal B_\alpha(\delta,t)$ and using $c=7/20$,
we obtain
\[
 \mathcal A\left(\frac{16}{27}\right)
 <\frac6{13}.
\]

For each pair $e=(x,y)$, denote $J_e$ the change in $\Psi(u)$
upon deleting $W_x(u)$ and $W_y(u)$ successively at
$u=T/\Delta_{xy}$. As $u\to0^+$, no pairs are retained. As $u\to\infty$, the negative
columns tend to zero and the Gram matrix of the positive columns
tends to $I_s$. Hence, $p_i(u)\to1/2$ and $L(v_i(u))\to2$ for each $i$,
which implies $\Psi(u)\to s$.
Since the jump of $\Psi(u)$ upon inserting $e$ is $-J_e$,
integrating over the intervals between successive insertions yields
\[
 \int_0^\infty\frac{\mathrm d\Psi(u)}{\mathrm du}\,\mathrm du
 =s+\sum_e J_e.
\]
Combining \eqref{uw:eq:omit} and \eqref{uw:eq:combined}, we obtain
\begin{equation}\label{uw:eq:total}
 2\log\mathcal F_s(a,b,q)+s\log2
\le s(4\sqrt T-T)+s+\sum_e\left(
 \int_T^\infty N_e(v)\frac{\mathrm dv}{v}
 +\int_T^\infty O_e(v)\frac{\mathrm dv}{v}
 +J_e\right).
\end{equation}

We estimate $J_e$ by applying Lemma~\ref{uw:lem:deletion}
to $X(T)=W_x(u)$ and $Y(T)=W_y(u)$ successively.
The corresponding values of $d$ are $\gamma$ and $1$.
Denote the two values of $h$ by $h_x$ and $h_y$, respectively.
Since $V=8/27$ and $T=Ve^{-19/8}$, we have
$1-4T>3V$ and $\nu=4$.

For $h_x$, retaining only $Y(T)Y(T)^{\mathsf T}$ in $N-I$
and using $|X(T)\cdot Y(T)|^2=2e^{-T}$, we obtain
\[
 h_x
 \le X(T)^{\mathsf T}
 (I+Y(T)Y(T)^{\mathsf T})^{-1}X(T)
 \le1-\frac23e^{-T}<\frac{\gamma}{2}.
\]
If $\eta_e>0$, let $j$ attain the minimum in
\eqref{uw:eq:nearest}. The column $W_j(u)$ is still present
when we delete $Y(T)$. Since
\[
 D_{yj}(u)
 \le2\bigl(D_{xy}(u)+D_{xj}(u)\bigr)
 =4T+2r_e,
\]
retaining only $W_j(u)W_j(u)^{\mathsf T}$ in $N-I$ yields
\[
 h_y
 \le |Y(T)|^2
 -\frac{|Y(T)\cdot W_j(u)|^2}{1+|W_j(u)|^2}
 \le2-\frac43e^{-4T}\eta_e^2
 \le2-4V\eta_e^2.
\]
For $\eta_e=0$, the last inequality follows from
$h_y\le|Y(T)|^2\le2$.
By the monotonicity of $\phi(t)$, we obtain
\begin{equation}\label{uw:eq:jump}
 J_e\le\gamma\phi(\gamma^2/2)+\phi(2-4V\eta_e^2).
\end{equation}

Then we estimate $J_e$ and the integral of $O_e(v)$ jointly.
For $0<z\le1$, we have
\[
 \frac{\phi(2)-\phi(2-4Vz)}{z^2}
 =\frac{16V}
 {(1+\sqrt3)
 (\sqrt z+\sqrt{3z-4Vz^2})
 (\sqrt{3z}+\sqrt{3z-4Vz^2})}.
\]
On the other hand, by \eqref{uw:eq:outgoing} with $\nu=4$, we have
\[
 \int_T^\infty O_e(v)\frac{\mathrm dv}{v}
 \le\frac{V\eta_e^4}{4}
 \left(6\log3-4\log2-\gamma\right)
 \le\frac{4\eta_e^4}{8+5\sqrt3}.
\]
Substituting $z=\eta_e^2$ and combining the above estimates
with \eqref{uw:eq:jump}, we obtain
\[
 J_e+\int_T^\infty O_e(v)\frac{\mathrm dv}{v}
 \le\gamma\phi(\gamma^2/2)+\phi(2).
\]

Finally, substituting this inequality and
\eqref{uw:eq:incoming} into \eqref{uw:eq:total}
and using $\mathcal A(16/27)+\phi(2)<1$, we obtain
\[
 \frac{2\log\mathcal F_s(a,b,q)+s\log2}{s}
 \le 2+4\sqrt T-T+\gamma\phi(\gamma^2/2)
 +\frac{729}{2560}
 \left(3\log3-\log2-1\right)
 <\log24.
\]
It follows from \eqref{hyp:replication-bound} and
\eqref{uw:eq:sup-bridge} that
\[
 C(h)\le C(u_s)
 <(4\sqrt3)^s.\qedhere
\]
\end{proof}

\begin{remark}\label{uw:rem:gaussian}
In an earlier version of this paper, we used Gaussian overlap integrals to prove the weaker bound
$\log C(u_s)\le s\log\log s+O(s)$. For each negative index, summing over all $s$ positive indices
introduced a factor $s$ in the Gaussian tail estimate. Splitting the integral at $\sqrt{2\log s}$ gave
the term $\log\log s$ per index. In the present proof, we match indices of opposite signs and use
the Gram matrix to estimate the mixed terms jointly.
\end{remark}

\section{The bounded ratios of pure clique-web type}\label{sec:cw7}\label{sec:cw-family}
In this section, we prove the sharp bound for $CW_7^1$ and construct lower bounds
for general pure clique-web ratios. At first, we define the ratios and establish their spherical representation.

\begin{figure}[htbp]
\centering
\begin{minipage}{.47\textwidth}\centering
\begin{tikzpicture}[scale=1.1,every node/.style={font=\small}]
\coordinate (v1) at (90.00000000:1.45);
\coordinate (v2) at (38.57142857:1.45);
\coordinate (v3) at (-12.85714286:1.45);
\coordinate (v4) at (-64.28571429:1.45);
\coordinate (v5) at (-115.71428571:1.45);
\coordinate (v6) at (-167.14285714:1.45);
\coordinate (v7) at (-218.57142857:1.45);
\draw[line width=.65pt] (v1) -- (v3);
\draw[line width=.65pt] (v1) -- (v4);
\draw[line width=.65pt] (v1) -- (v5);
\draw[line width=.65pt] (v1) -- (v6);
\draw[line width=.65pt] (v2) -- (v4);
\draw[line width=.65pt] (v2) -- (v5);
\draw[line width=.65pt] (v2) -- (v6);
\draw[line width=.65pt] (v2) -- (v7);
\draw[line width=.65pt] (v3) -- (v5);
\draw[line width=.65pt] (v3) -- (v6);
\draw[line width=.65pt] (v3) -- (v7);
\draw[line width=.65pt] (v4) -- (v6);
\draw[line width=.65pt] (v4) -- (v7);
\draw[line width=.65pt] (v5) -- (v7);
\fill (v1) circle (1.8pt);
\node at (90.00000000:1.72) {1};
\fill (v2) circle (1.8pt);
\node at (38.57142857:1.72) {2};
\fill (v3) circle (1.8pt);
\node at (-12.85714286:1.72) {3};
\fill (v4) circle (1.8pt);
\node at (-64.28571429:1.72) {4};
\fill (v5) circle (1.8pt);
\node at (-115.71428571:1.72) {5};
\fill (v6) circle (1.8pt);
\node at (-167.14285714:1.72) {6};
\fill (v7) circle (1.8pt);
\node at (-218.57142857:1.72) {7};
\end{tikzpicture}

$W_7^1$ (14 edges)
\end{minipage}
\hfill
\begin{minipage}{.47\textwidth}\centering
\begin{tikzpicture}[scale=1.1,every node/.style={font=\small}]
\coordinate (v1) at (90.00000000:1.45);
\coordinate (v2) at (38.57142857:1.45);
\coordinate (v3) at (-12.85714286:1.45);
\coordinate (v4) at (-64.28571429:1.45);
\coordinate (v5) at (-115.71428571:1.45);
\coordinate (v6) at (-167.14285714:1.45);
\coordinate (v7) at (-218.57142857:1.45);
\draw[line width=.65pt] (v1) -- (v2);
\draw[line width=.65pt] (v1) -- (v7);
\draw[line width=.65pt] (v2) -- (v3);
\draw[line width=.65pt] (v3) -- (v4);
\draw[line width=.65pt] (v4) -- (v5);
\draw[line width=.65pt] (v5) -- (v6);
\draw[line width=.65pt] (v6) -- (v7);
\fill (v1) circle (1.8pt);
\node at (90.00000000:1.72) {1};
\fill (v2) circle (1.8pt);
\node at (38.57142857:1.72) {2};
\fill (v3) circle (1.8pt);
\node at (-12.85714286:1.72) {3};
\fill (v4) circle (1.8pt);
\node at (-64.28571429:1.72) {4};
\fill (v5) circle (1.8pt);
\node at (-115.71428571:1.72) {5};
\fill (v6) circle (1.8pt);
\node at (-167.14285714:1.72) {6};
\fill (v7) circle (1.8pt);
\node at (-218.57142857:1.72) {7};
\end{tikzpicture}

$AW_7^1$ (7 edges)
\end{minipage}
\caption{The web $W_7^1$ and antiweb $AW_7^1$ on the same cyclically
ordered vertex set. The web $W_7^1$ is a $4$-regular graph while the antiweb $AW_7^1$ is
$2$-regular.}\label{fig:web-antiweb}
\end{figure}
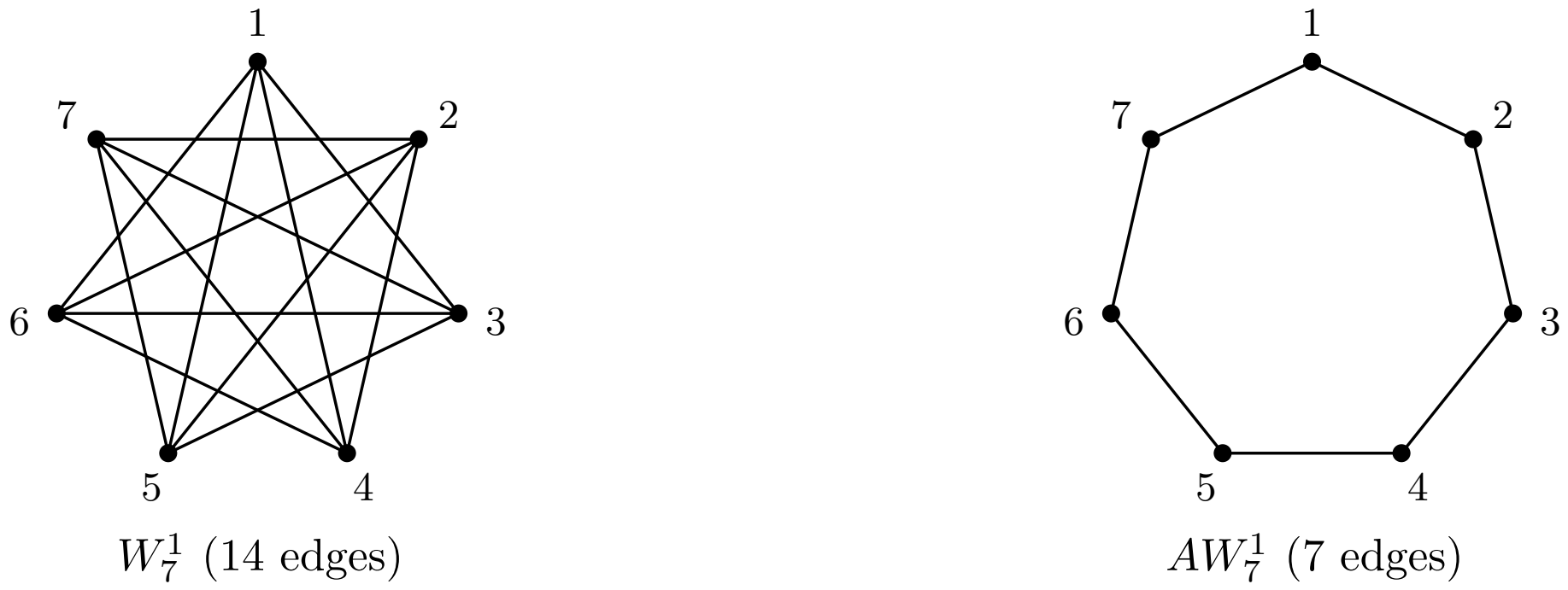

For integers $r\ge0$ and $q\ge2$, set
\begin{equation}\label{cw:parameters}
 p=q+2r+1,\qquad n=p+q=2q+2r+1,
 \qquad A=[p],\quad B=\{p+1,\ldots,n\}.
\end{equation}
The vertices of $A$ are cyclically ordered, with the distance
$d_p(i,j)=\min\{|i-j|,p-|i-j|\}$. Following
\cite[Definitions~29.1.1--29.1.2]{DL}, the definitions of the antiweb and web are given by
\begin{align}
 AW_p^r&=\{ij:1\le d_p(i,j)\le r\},\label{cw:antiweb-def}\\
 W_p^r&=\{ij:r+1\le d_p(i,j)\le\lfloor p/2\rfloor\},\label{cw:web-def}
\end{align}
where $ij$ denotes an unordered pair.
Each vertex of the web has degree $p-2r-1=q$. For example, Figure~\ref{fig:web-antiweb}
shows the complementary web and antiweb on the same cyclic vertex set for $p=7,r=1$.

The pure clique--web inequality is
\begin{equation}\label{cw:cut}
\sum_{ij\in W_p^r}x_{ij}
+\sum_{\substack{i<j\\i,j\in B}}x_{ij}
-\sum_{\substack{i\in A\\j\in B}}x_{ij}
\le0
\qquad (x\in\operatorname{Cut}_n).
\end{equation}
For $P\in\mathcal L_n^+$, recall that the pure clique-web ratio is given by \eqref{cw:ratio} and the corresponding optimal bounding constant is denoted by
\begin{equation}\label{cw:constant}
C_{n,r}=\sup_{P\in\mathcal L_n^+}R_{n,r}(P).
\end{equation}
There are $pq$ edges between $A$ and $B$, $pq/2$ web edges in $A$,
and $\binom{q}{2}$ edges in $B$. Since $p=q+2r+1$, the normalization
exponent is $q(r+1)$ and the corresponding normalized optimal bounding
constant is
\[
F_{n,r}=C_{n,r}^{1/[q(r+1)]}.
\]
For the special case $r=1$, $n\ge7$ is odd and $q(r+1)=n-3$.

As in Section~\ref{sec:r2-proof}, we express $R_{n,r}(P)$ in spherical coordinates.
For $P\in\mathcal L_n^+$, choose $h=p+1\in B$ as the
anchor vertex for normalization and label the remaining
vertices of $B$ by $j_a=h+a$ for $1\le a\le q-1$.
Consider the matrix
\begin{equation}\label{eq:widehatP}
\widehat P
:=P-\operatorname{diag}
 (p_{11},\ldots,p_{pp},\underbrace{0,\ldots,0}_{q})
\end{equation}
whose zero diagonal entries are indexed by the vertices
of $A$ while all other entries agree with those of $P$. According to \eqref{cw:ratio}, the equation $R_{n,r}(\widehat P)=R_{n,r}(P)$ holds.
Since the diagonal matrix in \eqref{eq:widehatP} is positive semidefinite and $P$ is Lorentzian, $\widehat P$ has
at most one positive eigenvalue. Together with the fact that
\[
e_h^{\mathsf T}\widehat P e_h=p_{hh}>0,
\]
we obtain that $\widehat P$ has exactly one positive eigenvalue. Define the diagonal matrix $\Lambda=\operatorname{diag}(\lambda_i)$ whose entries are
$\lambda_h=p_{hh}^{-1/2}$ and
$\lambda_i=\sqrt{p_{hh}}/p_{ih}$ for $i\ne h$.
The diagonal scaling $\widetilde P=\Lambda\widehat P\Lambda$ preserves
inertia and yields
\[
 \widetilde p_{hh}=\widetilde p_{ih}=1,\qquad
 \widetilde p_{ij}=\frac{p_{hh}\widehat p_{ij}}{p_{ih}p_{jh}}
 \quad(i,j\ne h).
\]
For convenience, we reorder the rows and columns of $\widetilde P$ so that the
anchor vertex $h$ comes first, followed by the vertices
of $A$ and then $j_1,\ldots,j_{q-1}$. The matrix after reordering is expressed as
\[
\widetilde P=
\begin{pmatrix}
1 & \mathbf1_{n-1}^{\mathsf T}\\
\mathbf1_{n-1} & Q
\end{pmatrix},
\]
where $\mathbf1_{n-1}\in\mathbb R^{n-1}$ is the all-ones vector
and $Q$ is the principal submatrix indexed by the remaining
vertices. Since the anchor vertex contributes one positive eigenvalue,
its Schur complement $Q-\mathbf1_{n-1}\mathbf1_{n-1}^{\mathsf T}$ is negative
semidefinite. The matrix $G:=\mathbf1_{n-1}\mathbf1_{n-1}^{\mathsf T}-Q\succeq\mathbf{0}$ has a Gram factorization
$G=V^{\mathsf T}V$. The columns of $V$ are vectors
$\xi_i\in\mathbb R^{n-1}$ indexed by $i\ne h$. For the anchor vertex we set $\xi_h=\mathbf{0}$ and obtain
\[
\widetilde p_{ij}=1-\xi_i\cdot \xi_j
\qquad (1\le i,j\le n).
\]
To distinguish the vertices in $A$ from those in $B$, we set $y_i=\xi_i$ for $i\in A$ and $w_a=\xi_{j_a}$ for
$1\le a\le q-1$. Since
$\widetilde p_{ii}=0$ for $i\in A$ and
$\widetilde p_{j_a j_a}>0$, we have
\[
|y_i|=1,\qquad |w_a|<1.
\]
Thus, the vertices of $A$ are represented by points on the
unit sphere while the remaining vertices of $B$ are
represented by points in the open unit ball. The points on the unit sphere are distinct, since
$1-y_i\cdot y_j=\widetilde p_{ij}>0$ for $i\ne j$.
Every factor involving the anchor vertex $h$
equals $1$.
Let $y=(y_1,\ldots,y_p)$ and
$w=(w_1,\ldots,w_{q-1})$.
Substituting these entries into \eqref{cw:ratio}, we obtain
\begin{equation}\label{cw:full-sphere}
 R_{n,r}(P)=\Phi_{p,q,r}(w;y):=
 \frac{\prod\limits_{ij\in W_p^r}(1-y_i\cdot y_j)
 \prod\limits_a(1-|w_a|^2)^{r+1}\prod\limits_{a<b}(1-w_a\cdot w_b)}
 {\prod\limits_{i,a}(1-y_i\cdot w_a)},
\end{equation}
where $1\le i\le p$ and $1\le a<q$. For an arbitrary matrix $P\in\mathcal L_n^+$, there exists a spherical configuration $(w;y)$
with the same ratio. Conversely, any such configuration can be approximated by matrices in $\mathcal L_n^+$ as follows.

For $0<\rho<1$, set $\xi_h^{(\rho)}=\mathbf{0}$,
$\xi_i^{(\rho)}=\rho y_i$ for $i\in A$ and
$\xi_{j_a}^{(\rho)}=w_a$ for $1\le a\le q-1$. Define
\[
P_\rho:=\bigl(1-\xi_i^{(\rho)}\cdot \xi_j^{(\rho)}\bigr)_{i,j=1}^n.
\]
All these vectors have norm less than one. The Cauchy--Schwarz inequality leads to strict positivity of every entry of
$P_\rho$. As in the preceding reduction, the Schur complement at $h$
is $-V_\rho^{\mathsf T}V_\rho\preceq\mathbf{0}$, where $V_\rho$
has columns $\xi_i^{(\rho)}$ for $i\ne h$. Since
$(P_\rho)_{hh}=1$, $P_\rho$ has exactly one positive
eigenvalue. Hence, $P_\rho\in\mathcal L_n^+$.

As $\rho\rightarrow1$, we have \[
(P_\rho)_{ij}\longrightarrow 1-\xi_i\cdot \xi_j
\qquad (1\le i,j\le n),
\]
where $\xi_h=\mathbf{0}$, $\xi_i=y_i$ for $i\in A$, and
$\xi_{j_a}=w_a$. Since $1-y_i\cdot w_a\ge1-|w_a|>0$, continuity gives
$R_{n,r}(P_\rho)\to\Phi_{p,q,r}(w;y)$ as $\rho\rightarrow1$. Since \[
C_{n,r}
=\sup_{P\in\mathcal L_n^+}R_{n,r}(P)
=\sup\Phi_{p,q,r}(w;y),
\]
it suffices to consider the
supremum of $\Phi_{p,q,r}(w;y)$ over the spherical configurations $(w;y)$.
\subsection{The optimal bounding constant for \texorpdfstring{$CW_7^1$}{CW7(1)}}
For $n=7$, the web is $E=\{13,14,24,25,35\}$ and the ratio is
\[
 R_{7,1}(P)=\frac{p_{66}^2p_{77}^2p_{67}\prod_{ij\in E}p_{ij}}
 {\prod_{i=1}^5p_{i6}p_{i7}}.
\]

For $CW_7^1$, the tuple $(p,q,r)$ in \eqref{cw:full-sphere} is $(5,2,1)$. Vertex
$h=6$ is chosen as the anchor vertex and the
vector corresponding to vertex $7$ is denoted by $w$ for simplicity. Denote by $w_{\mathcal U}$ the orthogonal projection of $w$ onto
$\mathcal U=\operatorname{span}\{y_1,\ldots,y_5\}$. Since
$w_{\mathcal U}\cdot y_i=w\cdot y_i$ for every $i$ and $|w_{\mathcal U}|\le|w|$,
replacing $w$ by $w_{\mathcal U}$ does not change all denominator factors
$1-w\cdot y_i$ and increases the numerator
factor $(1-|w|^2)^2$. Hence, it suffices to prove the upper
bound when $w\in \mathcal U$.

For convenience, we relabel the positive
vertices in the order $(1,3,5,2,4)$ such that the web is a
cycle graph $C_5$ with
edges $12,23,34,45,51$.
With indices modulo five, set
\begin{equation}\label{cw7:phi}
\delta=1-|w|^2,\qquad
a_i=1-w\cdot y_i,\qquad
\Delta_{ij}=1-y_i\cdot y_j,\qquad
\Phi(w;y)=\frac{\delta^2\prod\limits_{i=1}^5\Delta_{i,i+1}}
{\prod\limits_{i=1}^5a_i}.
\end{equation}
The aim is to prove $\Phi(w;y)\le\Theta^5$ for unit vectors
$y_1,\ldots,y_5\in\mathbb R^5$ and $|w|<1$.

The estimates
\eqref{eq:uniform-pair} and \eqref{eq:uniform-Dij}
in Section~\ref{sec:r2-proof} together with
$a_i\ge1-|w|$ yield
\begin{equation}\label{cw7:basic}
\frac{\delta \Delta_{ij}}{a_i a_j}\le2,\qquad
\frac{\delta}{a_i}\le1+|w|<2,\qquad
\Delta_{ij}\le4(a_i+a_j)\quad(|w|\ge1/2).
\end{equation}
Suppose that $|w|=0$. In the relabelled order, the adjacency matrix of vertices is
\[
A_{C_5}=
\begin{pmatrix}
0&1&0&0&1\\
1&0&1&0&0\\
0&1&0&1&0\\
0&0&1&0&1\\
1&0&0&1&0
\end{pmatrix}.
\]
Since the least eigenvalue of $A_{C_5}$ is $-2\cos(\pi/5)$, we have
\[
\chi^{\mathsf T}A_{C_5}\chi
=2\sum_{i=1}^5 \chi_i \chi_{i+1}
\ge -2\cos\frac{\pi}{5}\sum_{i=1}^5 \chi_i^2
\qquad (\chi\in\mathbb R^5),
\]
where $\chi_6=\chi_1$ since indices are interpreted modulo five. Denote the $\ell$th coordinate of $y_i$ by $y_{i\ell}$ and apply this inequality to
$\chi=(y_{1\ell},\ldots,y_{5\ell})^{\mathsf T}$
for each coordinate $\ell$. By summing over $\ell$ and using
$|y_i|=1$, we obtain
\[
2\sum_{i=1}^5 y_i\cdot y_{i+1}
\ge -2\cos\frac{\pi}{5}\sum_{i=1}^5 |y_i|^2
=-10\cos\frac{\pi}{5}.
\]
Consequently, the AM--GM inequality leads to
\[
\Phi(w;y)=\prod_{i=1}^5\Delta_{i,i+1}
\le\left(\frac15\sum_{i=1}^5\Delta_{i,i+1}\right)^5
\le(1+\cos\frac{\pi}{5})^5=\Theta^5.
\]
Equality holds at $w=\mathbf{0}$ and
\[
y_i=\left(\cos\frac{4\pi(i-1)}{5},\sin\frac{4\pi(i-1)}{5},
0,0,0\right).
\]
Now we discuss the case that $|w|\to1$ in the following lemma.

\begin{lemma}\label{lem:cw7-boundary}
Let $(w^{(\nu)};y^{(\nu)})_{\nu\ge1}$ be a sequence of spherical configurations
where $w^{(\nu)}$ lies in the open unit ball of $\mathbb R^5$ and
$y^{(\nu)}=(y_1^{(\nu)},\ldots,y_5^{(\nu)})$ is a tuple of five unit
vectors in $\mathbb R^5$. If $|w^{(\nu)}|\to1$, then
\[
 L:=\limsup_{\nu\to\infty}\Phi(w^{(\nu)};y^{(\nu)})\le16.
\]
\end{lemma}
\begin{proof}
By compactness, we choose a subsequence along which  $\Phi(w^{(\nu)};y^{(\nu)})\to L$,
$w^{(\nu)}\to e^*$ and $y_i^{(\nu)}\to y_i^*$ for $1\le i\le5$.
Since $|w^{(\nu)}|\to1$, we have $|e^*|=1$.
Let $S$ consist of the indices for which $y_i^*=e^*$, equivalently
$a_i\to0$. If $S$ is empty, then all denominators have positive limits
and $\delta\to0$, leading to $L=0$.

If $1\le |S|\le 4$, choose an edge crossing from $S$ to
its complement. Suppose that $1\in S$ and $5\notin S$. Since both numerator and denominator tend to $1-y_5^*\cdot e^*>0$, we have $\Delta_{51}/a_5\to1$.
Pairing the four vertices other than $5$ along the disjoint edges $12$ and $34$ yields
\begin{equation}\label{eq:factor6}
 \Phi(w;y)=
 \frac{\delta\Delta_{12}}{a_1a_2}
 \frac{\delta\Delta_{34}}{a_3a_4}
 \Delta_{23}\Delta_{45}\frac{\Delta_{51}}{a_5}.
\end{equation}
By \eqref{cw7:basic}, each paired factor is at most $2$ and two
unpaired factors $\Delta_{23},\Delta_{45}$ are also at most $2$. This implies that $L\le16$.

If $S$ contains all indices, assume $a_5=\max_i a_i$ after relabeling and choosing a subsubsequence. For $|w|\ge1/2$, we have
$\Delta_{ij}\le4(a_i+a_j)\le8a_5$ by \eqref{cw7:basic}. The factorization \eqref{eq:factor6} yields
$\Phi\le4(8a_5)^3/a_5\to0$.
\end{proof}

Applying Lemma \ref{lem:cw7-boundary} we deduce the following result.

\begin{proof}[Proof of Theorem~\ref{thm:cw7}]
Suppose $\sup\Phi(w;y)>\Theta^5$. Let
$(w^{(\nu)};y^{(\nu)})_{\nu\ge1}$ be a maximizing sequence.
By compactness, there is a subsequence along which
\[
 w^{(\nu_j)}\to w_*,\qquad
 y_i^{(\nu_j)}\to y_i^* \quad (1\le i\le5),
\]
where $|w_*|\le1$ and $|y_i^*|=1$ for each $i$.
Moreover, Lemma~\ref{lem:cw7-boundary} implies $|w_*|<1$. Let $y^*=(y_1^*,\ldots,y_5^*)$. Since
$1-w_*\cdot y_i^*\ge1-|w_*|>0$ for every $i$, the function $\Phi(w;y)$
is continuous at $(w_*;y^*)$. Thus,
\[
 \Phi(w_*;y^*)
 =\lim_{j\to\infty}\Phi(w^{(\nu_j)};y^{(\nu_j)})
 =\sup_{(w;y)}\Phi(w;y)>\Theta^5.
\]
It follows that $(w_*;y^*)$ is a global maximizer. Since
$\Phi(\mathbf 0;y^*)\le\Theta^5$, we have $w_*\ne\mathbf 0$.

If two adjacent vertices $i$ and $i+1$ correspond to the same unit
vector, then $\Delta_{i,i+1}=1-y_i\cdot y_{i+1}=1-|y_i|^2=0$.
Since $\Delta_{i,i+1}$ is a factor of the numerator in \eqref{cw7:phi}
and every denominator factor satisfies $a_j\ge 1-|w|>0$, we obtain
$\Phi(w;y)=0$.

If two nonadjacent vertices correspond to the same unit vector,
then we assume $y_1=y_3$ after a cyclic relabeling and obtain
\[
 \Phi(w;y)=
 \Delta_{12}\,\frac{\delta\Delta_{12}}{a_1a_2}\,
 \Phi_3(w;(y_1,y_4,y_5))\le 2\cdot2\cdot4=16.
\]
where $\delta\Delta_{12}/a_1a_2\le 2$ follows from \eqref{cw7:basic} and $\Phi_3(w;(y_1,y_4,y_5))\le 4$ can be obtained from the $m=3$ case in the proof of Theorem~\ref{thm:intro-second}. Hence, all five points are distinct at the maximizer.

Let $Y=(y_1,\ldots,y_5)$, $Z=(w\ Y)$ and $G=Z^{\mathsf T}Z$.
For a spherical configuration in $\mathbb R^6$, let $w_\parallel$ be the orthogonal
projection of $w$ onto $\operatorname{span}\{y_1,\ldots,y_5\}$.
Since $w_\parallel\cdot y_i=w\cdot y_i$ for every $i$ and
$|w_\parallel|\le |w|$, we have $\Phi(w;y)\le\Phi(w_\parallel;y)$.
All six vectors in $(w_\parallel;y_1,\ldots,y_5)$ lie in
$\operatorname{span}\{y_1,\ldots,y_5\}$, which has dimension at most five.
Hence, the maximum of $\Phi(w;y)$ in $\mathbb R^5$ is also its maximum
in $\mathbb R^6$.

Let $d_i=1/a_i$ and $d=(d_1,\ldots,d_5)^{\mathsf T}$. Denote the weighted Laplacian of the five-cycle by $L$. With indices
read modulo five, its entries are
\[
 L_{ij}=
 \begin{cases}
  \dfrac{1}{\Delta_{i,i-1}}+\dfrac{1}{\Delta_{i,i+1}}, & j=i,\\[5pt]
  -\dfrac{1}{\Delta_{ij}}, & j=i-1 \text{ or } j=i+1,\\[5pt]
  0, & \text{otherwise}.
 \end{cases}
\]
Consider any real symmetric matrix
$B=(B_{rs})_{r,s=0}^5$ satisfying
\[
 \max_{0\le r,s\le5}|B_{rs}-G_{rs}|<\varepsilon ,
\]
where
\[
 \varepsilon=\frac12\min\left\{
 \delta,\ \min_{1\le i\le5}a_i,\
 \min_{1\le i<j\le5}\Delta_{ij}\right\}.
\] Define
\[
 F(B)=2\log(1-B_{00})
      +\sum_{i=1}^5\log(1-B_{i,i+1})
      -\sum_{i=1}^5\log(1-B_{0i}),
\]
where the cycle indices are read modulo five. By \eqref{cw7:phi},
we have $F(G)=\log\Phi(w;y)$. For any symmetric matrix $H$,
\[
 \left.\frac{\mathrm d}{\mathrm dt}F(G+tH)\right|_{t=0}
 =-\frac{2H_{00}}{\delta}
   +\sum_{i=1}^5 d_iH_{0i}
   -\sum_{i=1}^5\frac{H_{i,i+1}}{\Delta_{i,i+1}}.
\]

As in the proof of Lemma~\ref{lem:uniform-variations}, we define
\[
 \Lambda(B)=\operatorname{diag}(1,B_{11}^{-1/2},\ldots,B_{55}^{-1/2}),
 \qquad \widehat B=\Lambda(B)B\Lambda(B),\qquad f(B)=F(\widehat B).
\]
For a symmetric matrix $E$, let $B(t)=G+tE$ and
$J=\operatorname{diag}(0,E_{11},\ldots,E_{55})$. Since $\Lambda(G)=I_6$,
\[
 \begin{aligned}
 \left.\frac{\mathrm d}{\mathrm dt}\Lambda(B(t))\right|_{t=0}
 &=-\frac12J,\\
 \left.\frac{\mathrm d}{\mathrm dt}\widehat{B(t)}\right|_{t=0}
 &=E-\frac12(JG+GJ).
 \end{aligned}
\]
Substituting $H=E-(JG+GJ)/2$ into the derivative of $F$ and using
$G_{0i}=1-a_i$ and $G_{ij}=1-\Delta_{ij}$ on the two edges incident
to each vertex $i$, we obtain
\[
 \begin{aligned}
 \left.\frac{\mathrm d}{\mathrm dt}f(G+tE)\right|_{t=0}
 &=-\frac{2E_{00}}{\delta}+\sum_{i=1}^5 d_iE_{0i}
   -\sum_{i=1}^5\frac{E_{i,i+1}}{\Delta_{i,i+1}}\\
 &\quad-\frac12\sum_{i=1}^5(1+d_i-L_{ii})E_{ii}\\
 &=-\operatorname{tr}(KE),
 \end{aligned}
\]
where
\[
 K=\begin{pmatrix}2/\delta&-d^{\mathsf T}/2\\-d/2&A/2\end{pmatrix},
 \qquad A=I_5+\operatorname{diag}(d)-L.
\]

For every positive semidefinite $B$ satisfying the above entrywise bound,
$\widehat B$ is the Gram matrix of an admissible configuration in
$\mathbb R^6$. Since $f$ attains its maximum at $G$ and
$G+t vv^{\mathsf T}$ is positive semidefinite for $t\ge0$ and every $v\in\mathbb R^6$, we have
\[
 \left.\frac{\mathrm d}{\mathrm dt}f(G+t vv^{\mathsf T})\right|_{t=0^+}
 =-v^{\mathsf T}Kv\le0.
\]
Thus $K\succeq\mathbf{0}$. Since $(1+t)G$ is positive semidefinite, we also have
\[
 \left.\frac{\mathrm d}{\mathrm dt}f((1+t)G)\right|_{t=0}
 =-\operatorname{tr}(KG)=0.
\]
Recall that the induced Frobenius norm is denoted by
$\|A\|_F=\sqrt{\langle A,A\rangle_F}$. Using $G=Z^{\mathsf T}Z$, we obtain
\[
 0=\operatorname{tr}(KG)=\|ZK^{1/2}\|_F^2.
\]
Hence $ZK^{1/2}=\mathbf{0}$ and $KZ^{\mathsf T}=\mathbf{0}$.
The row of $KZ^{\mathsf T}=\mathbf{0}$ corresponding to $w$ reads
\[
 \frac{2}{\delta}w^{\mathsf T}
 -\frac12 d^{\mathsf T}Y^{\mathsf T}=\mathbf{0},
\]
which means $Yd=4w/\delta$. Its inner product with $w$ yields
\begin{equation}\label{cw7:first}
 \sum_{i=1}^5\frac1{a_i}=1+\frac4\delta .
\end{equation}
The remaining rows yield $AY^{\mathsf T}=dw^{\mathsf T}$. Since $A\mathbf1_5=\mathbf1_5+d$,
we obtain $Y\mathbf1_5=(\mathbf1_5^{\mathsf T}d)w-Yd=w$.
Since $K\succeq\mathbf{0}$ and $K_{00}=2/\delta>0$, the Schur
complement of $K_{00}$ in $K$ satisfies
\begin{equation}\label{cw7:stress}
 \mathcal T:=\frac{A}{2}
 -\left(-\frac d2\right)\frac{\delta}{2}
  \left(-\frac{d^{\mathsf T}}2\right)
 =\frac{A}{2}-\frac{\delta}{8}dd^{\mathsf T}\succeq\mathbf{0}.
\end{equation}
Using $AY^{\mathsf T}=dw^{\mathsf T}$ and $Yd=4w/\delta$, we obtain
\begin{equation}\label{cw7:stress-kernel}
 \mathcal T Y^{\mathsf T}
 =\frac12 AY^{\mathsf T}-\frac{\delta}{8}d(Yd)^{\mathsf T}
 =\frac12 dw^{\mathsf T}-\frac12 dw^{\mathsf T}=\mathbf{0}.
\end{equation}
Let $b=\mathbf1_5-\delta d/4$. Using $A\mathbf1_5=\mathbf1_5+d$ and
$d^{\mathsf T}\mathbf1_5=1+4/\delta$ from \eqref{cw7:first}, we obtain
\begin{equation}\label{cw7:stress-rowsums}
 \mathcal T\mathbf1_5
 =\frac12(\mathbf1_5+d)
  -\frac{\delta}{8}d\left(1+\frac4\delta\right)
 =\frac12 b>\mathbf{0}.
\end{equation}
If $\rank Y\ge3$, then $\rank\mathcal T\le2$ by \eqref{cw7:stress-kernel}.
By \eqref{cw7:stress}, $\mathcal T$ can be represented as the Gram matrix of $g_1,\ldots,g_5\in\mathbb R^2$.
Their sum $g$ satisfies $g_i\cdot g=b_i/2>0$ by \eqref{cw7:stress-rowsums}.
Choose orthonormal coordinates with first basis vector $e_1=g/|g|$.
In these coordinates, the first coordinate of each $g_i$ is
\[
 g_i\cdot e_1=\frac{g_i\cdot g}{|g|}
 =\frac{b_i}{2|g|}>0.
\] In these coordinates, let $g_i=(u_i,v_i)$ where
$u_i=g_i\cdot g/|g|>0$. For distinct nonadjacent vertices $i,j$,
we have $A_{ij}=0$ and
\[
 v_i v_j=g_i\cdot g_j-u_i u_j
 =\mathcal T_{ij}-u_i u_j
 =-\frac{\delta d_i d_j}{8}-u_i u_j<0.
\]
Thus, $v_i$ and $v_j$ have opposite signs, a contradiction. It follows that $\rank Y\le2$ and the five
distinct unit vectors span a plane.

Now we can rotate this plane such that $w=(c,0)$. For convenience, we denote
$y_i=(\cos\theta_i,\sin\theta_i)$ and $\zeta_i=e^{\mathrm i\theta_i}$. The equation $\sum_i \zeta_i=c$ follows from the identity $\sum_i y_i=w$.
Let
\[
\sigma_2=\sum_{1\le i<j\le5}\zeta_i \zeta_j,\qquad
\sigma_3=\sum_{1\le i<j<k\le5}\zeta_i \zeta_j \zeta_k,\qquad
\sigma_5=\prod_{i=1}^{5}\zeta_i.
\]
Since $|\zeta_i|=1$ and $\sum_{i=1}^{5}\zeta_i=c\in\mathbb R$, we have
\[
\sum_{1\le i<j<k<\ell\le5}\zeta_i \zeta_j \zeta_k \zeta_\ell
=\sigma_5\sum_{i=1}^{5}\overline{\zeta_i}
=c\sigma_5,
\qquad
\sigma_3=\sigma_5\overline{\sigma_2}.
\] Thus, the root polynomial can be expanded as
\begin{equation}\label{cw7:rootpoly}
 \mathcal P(\zeta):=\prod_i(\zeta-\zeta_i)=\zeta^5-c\zeta^4+\sigma_2\zeta^3-\sigma_3\zeta^2+c\sigma_5\zeta-\sigma_5.
\end{equation}
Let $s=c/(1+\sqrt{1-c^2})\in(0,1)$. The logarithmic derivative of the root polynomial satisfies
\begin{equation}\label{eq:DPs}
 \frac{\mathcal P'(s)}{\mathcal P(s)}
 =\sum_i\frac{s-\overline{\zeta_i}}{|s-\zeta_i|^2}
 =\frac{s(1+4/\delta)-4c/\delta}{1+s^2}
 =-\frac{s(3+5s^2)}{1-s^4}.
\end{equation}
Combining \eqref{cw7:rootpoly}, \eqref{eq:DPs},
$\sigma_3=\sigma_5\overline {\sigma_2}$ and $|\sigma_5|=1$, we obtain
\begin{equation}\label{cw7:AB}
\sigma_2=-\frac{H_1(c)+H_2(c)\sigma_5}{H_0(c)},
\qquad
\sigma_3=-\frac{H_2(c)+H_1(c)\sigma_5}{H_0(c)},
\end{equation}
where
\[
H_0(c)=c^4-9c^2+16,\qquad
H_1(c)=c^4-c^2+8,\qquad
H_2(c)=c(6+3c^2-c^4).
\]

Let
\[
 p_i^+=\cot\frac{\theta_i-\theta_{i+1}}2,\qquad
 p_i^-=\cot\frac{\theta_i-\theta_{i-1}}2 .
\]
For each $i$, vary $\theta_i$ while keeping $w$ and all other angles
fixed. At the maximizer, we have that
\[
 0=\frac{\partial}{\partial\theta_i}
     \log\Phi(w;y_1,\ldots,y_5)=\sum_{j\in\{i-1,i+1\}}
     \frac{\sin(\theta_i-\theta_j)}{1-\cos(\theta_i-\theta_j)}
     -\frac{c\sin\theta_i}{a_i}=p_i^++p_i^--\frac{c\sin\theta_i}{a_i}.
\]
Let $z=\zeta_i$, $u=\zeta_{i-1}$ and $v=\zeta_{i+1}$. Using $\cot((\theta_i-\theta_j)/2)=
\mathrm i(\zeta_i+\zeta_j)/(\zeta_i-\zeta_j)$, we have
\begin{equation}\label{cw7:stay}
 L_0(z)+L_1(z)(u+v)+L_2(z)uv=0,
\end{equation}
where
\begin{equation}\label{eq:LMN}
 L_0(z)=-cz^4+4z^3-3cz^2,\quad
 L_1(z)=-cz(z^2-1),\quad L_2(z)=3cz^2-4z+c .
\end{equation}
Let $\theta_1^*,\ldots,\theta_5^*$ be the angles
of the given global maximizer. To vary all five angles simultaneously,
we set
\[
 a_i(t)=1-c\cos\theta_i(t),\qquad
 p_i^\pm(t)=\cot\!\left(\frac{\theta_i(t)-\theta_{i\pm1}(t)}{2}\right),
\]
with indices read modulo $5$ and consider the initial value problem
\[
 \frac{\mathrm d\theta_i(t)}{\mathrm dt}
 =a_i(t)\bigl(p_i^+(t)-p_i^-(t)\bigr),\qquad
 \theta_i(0)=\theta_i^*,\qquad 1\le i\le5.
\]
Since the five initial points are distinct, the right-hand side is
smooth near $(\theta_1^*,\ldots,\theta_5^*)$. Thus, the system has a
unique local solution on $(-\varepsilon,\varepsilon)$ for some
$\varepsilon>0$. This solution defines the curve
\[
 \Gamma(t)=\bigl(w;y_1(t),\ldots,y_5(t)\bigr),\qquad
 y_i(t)=\bigl(\cos\theta_i(t),\sin\theta_i(t)\bigr).
\]
By continuity, there exists $\varepsilon$ such that the five
points remain distinct. If $p_i^+(0)=p_i^-(0)$, then
$\theta_{i+1}^*\equiv\theta_{i-1}^*\pmod{2\pi}$, contrary to
distinctness. Thus,
$\frac{\mathrm d\theta_i(t)}{\mathrm dt}|_{t=0}\ne0$ for $1\le i\le5$. It follows that the curve $t\mapsto\Gamma(t)$ is nonconstant. A direct calculation gives
\[
\begin{aligned}
 &\frac{\mathrm d}{\mathrm dt}
   \log\Phi\bigl(w;y_1(t),\ldots,y_5(t)\bigr)\\
 &\quad=\sum_{i=1}^5
 \left(p_i^+(t)+p_i^-(t)-\frac{c\sin\theta_i(t)}{a_i(t)}\right)
 a_i(t)\bigl(p_i^+(t)-p_i^-(t)\bigr)\\
 &\quad=\sum_{i=1}^5 p_i^+(t)
 \left[
   \bigl(a_i(t)-a_{i+1}(t)\bigr)p_i^+(t)
   -c\bigl(\sin\theta_i(t)+\sin\theta_{i+1}(t)\bigr)
 \right].
\end{aligned}
\]
Since
\[
\begin{aligned}
 \bigl(a_i(t)-a_{i+1}(t)\bigr)p_i^+(t)
 &=c\bigl(\cos\theta_{i+1}(t)-\cos\theta_i(t)\bigr)
   \cot\!\left(\frac{\theta_i(t)-\theta_{i+1}(t)}{2}\right)\\
 &=c\bigl(\sin\theta_i(t)+\sin\theta_{i+1}(t)\bigr),
\end{aligned}
\]
for every $|t|<\varepsilon$, we have
\[
 \Phi\bigl(w;y_1(t),\ldots,y_5(t)\bigr)
 =\Phi\bigl(w;y_1(0),\ldots,y_5(0)\bigr).
\]
Since $\Gamma(0)$ is a global maximizer, each $\Gamma(t)$ is also a
global maximizer.

Substituting the expressions for $\sigma_2$ and $\sigma_3$ from
\eqref{cw7:AB} into \eqref{cw7:rootpoly}, we obtain the monic polynomial
\[
 P_{\sigma_5}(X)
 =X^5-cX^4
  -\frac{H_1(c)+H_2(c)\sigma_5}{H_0(c)}X^3
  +\frac{H_2(c)+H_1(c)\sigma_5}{H_0(c)}X^2
  +c\sigma_5 X-\sigma_5.
\]
Since $H_0(c)>0$, the coefficients of $P_{\sigma_5}(X)$ are polynomials
in $\sigma_5$. At each value $\sigma_5=\sigma_5(t)$ on the curve,
\[
 P_{\sigma_5(t)}(X)=\prod_{i=1}^5\bigl(X-\zeta_i(t)\bigr).
\]
If $\sigma_5(t)$ take only finitely many values, then such polynomials $P_{\sigma_5}(X)$ are finite and ordered tuples
of roots are finite. This contradicts the fact that
$(\zeta_1(t),\ldots,\zeta_5(t))$ is continuous and nonconstant on
$(-\varepsilon,\varepsilon)$. Hence, $\sigma_5(t)$ takes infinitely
many values.

Recall that $z=\zeta_i(t)$ is a root of $P_{\sigma_5}(X)$. Let $r_1,\ldots,r_4$
be the remaining roots with multiplicity counted. For each $\sigma_5$, let $z$ be a root of $P_{\sigma_5}(X)$ and
$r_1,\ldots,r_4$ be the remaining roots counted with multiplicity.
By comparing coefficients in
$P_{\sigma_5}(X)=(X-z)\prod_{j=1}^4(X-r_j)$, we can express the
elementary symmetric functions of $r_1,\ldots,r_4$ as polynomials
in $\sigma_5$ and $z$. Denote the product
over the six pairs of roots by
\begin{equation}\label{cw7:S}
 S(\sigma_5,z):=
 \prod_{1\le j<\ell\le4}
 \bigl[L_0(z)+L_1(z)(r_j+r_\ell)+L_2(z)r_jr_\ell\bigr].
\end{equation}
For each $i$, applying \eqref{cw7:stay} to vertex $i$ yields that
the factor in \eqref{cw7:S} for $\zeta_{i-1}(t)$ and $\zeta_{i+1}(t)$ equals zero. Hence,
\[
 S\bigl(\sigma_5(t),\zeta_i(t)\bigr)=0
 \qquad (1\le i\le5).
\]
Since the five roots are distinct, $P_{\sigma_5(t)}(z)$ divides
$S(\sigma_5(t),z)$ as a polynomial in $z$. This means that every coefficient of the remainder
is zero when $\sigma_5=\sigma_5(t)$. In particular, the remainder is zero at $\sigma_5=0$, which proves
\[
 P_0(z)\mid S(0,z).
\]

At $\sigma_5=0$, we have
\[
 P_0(X)=\frac{X^2p(X)}{H_0(c)},\qquad
 p(X)=H_0(c)X^3-cH_0(c)X^2-H_1(c)X+H_2(c).
\]
Since $0<c<1$, it can be checked that $p(X)$ has three real roots $z,u,v$ satisfying
\[
 -1<z<0<u<c<v<1.
\]
Since $P_0(X)=X^2(X-z)(X-u)(X-v)$, the five roots of $P_0(X)$ are $0,0,u,v$ and $z$. Moreover,
$P_0(X)\mid S(0,X)$ implies $S(0,z)=0$. Among the six pairs, five contain at least one zero root while the remaining pair is $(u,v)$. For each of the five
pairs containing a zero, the corresponding factor in $S(0,z)$ has
the form $L_0(z)+rL_1(z)$ with $r\in\{0,u,v\}$. By
\eqref{eq:LMN}, one can see $L_0(z)<0$ and $L_1(z)<0$. This implies that each of these
factors is negative .

For the remaining pair $u,v$, the coefficient of $X^2$ in $p(X)$
yields $z+u+v=c$. Hence,
\[
-cz-uv=(c-u)(v-c)>0.
\]
Since $L_2(z)=3cz^2-4z+c>0$, we have
\[
\begin{aligned}
 L_0(z)+L_1(z)(u+v)+L_2(z)uv
 &<L_0(z)+(c-z)L_1(z)-czL_2(z)\\
 &=4(1-c^2)z^3<0.
\end{aligned}
\]
All the six factors in $S(0,z)$ are negative, contradicting $S(0,z)=0$.
In this way, a maximizer with value greater than $\Theta^5$ is excluded. Hence,
$\Phi(w;y_1,\ldots,y_5)\le\Theta^5$ and the reduction in
\eqref{cw:full-sphere} yields $C_{7,1}\le\Theta^5$.

For $w=\textbf{0}$ and
\[
 y_i=\left(\cos\frac{4\pi(i-1)}5,\,
           \sin\frac{4\pi(i-1)}5,\,0,\,0,\,0\right),
 \qquad 1\le i\le5,
\]
we have $\Phi(w;y_1,\ldots,y_5)=\Theta^5$.
Together with the upper bound, this proves $C_{7,1}=\Theta^5$.

\end{proof}

\subsection{The construction for lower bound}\label{sec:cw-general}\label{sec:cw-insert}\label{sec:cw-higher}
Now we prove the lower bound for $q=2$ and extend it
to all $q\ge2$ by adding one positive vertex and one negative vertex
at each step.
\begin{theorem}\label{thm:cw-uniform}
For integers $q\ge2$ and $r\ge1$ that satisfy
$p=q+2r+1$, $n=p+q=2q+2r+1$,
\begin{equation}\label{cw:uniform}
 C_{n,r}\ge2^{q(r+1)-4}\Theta^5,\qquad
 F_{n,r}\ge2\left(\frac{625+275\sqrt5}{1024}\right)^{1/[q(r+1)]}>2.
\end{equation}
\end{theorem}
Let
\[
A=\{0,\ldots,p-1\},\qquad B=\{p,\ldots,n-1\},
\]
where we subtract one from each original label and retain the cyclic order on $A$.
We construct two sets $A_0=\{0,\ldots,r-1\}$ and $A_1=A\setminus A_0$ and assign the lightlike vector
$a=(1,u)$ to every vertex in $A_0$ where $u\in\mathbb R^2$ is a unit vector. For each $j\in A_1\cup B$,
we assign $v_j=(t_j,x_j)$ where
\[
t_j>0,\qquad t_j^2-|x_j|^2=1.
\]
and define
\[
\ell_j:=t_j-u\cdot x_j>0,\qquad
Q_{ij}:=t_it_j-x_i\cdot x_j
\quad(i,j\in A_1\cup B).
\]
The resulting Lorentz Gram matrix is
\[
P=
\begin{pmatrix}
\mathbf{0}_{r\times r}&\mathbf1_r\ell^{\mathsf T}\\
\ell\mathbf1_r^{\mathsf T}&Q
\end{pmatrix},
\]
where
$\ell=(\ell_j)_{j\in A_1\cup B}$.

Then, the pure clique-web ratio can be reduced to
\[
R_{n,r}(P)=
\frac{
\displaystyle
\prod_{\substack{i\in A_0,\ j\in A_1\\ij\in W_p^r}}\ell_j
\prod_{\substack{i<j,\ i,j\in A_1\\ij\in W_p^r}}Q_{ij}
\prod_{\substack{b<c\\b,c\in B}}Q_{bc}
}{
\displaystyle
\prod_{b\in B}\ell_b^{\,r}
\prod_{i\in A_1}\prod_{b\in B}Q_{ib}
}.
\]

We take $\varepsilon>0$ and replace every copy of $a$ by
$a_\varepsilon=(\sqrt{1+\varepsilon},u)$. Since
$\langle a_\varepsilon,a_\varepsilon\rangle_L=\varepsilon>0$,
all entries of the resulting
Gram matrix $P_\varepsilon$ are strictly positive. Let $V_\varepsilon\in\mathbb R^{n\times3}$ be the matrix whose row
indexed by $j$ is $(\sqrt{1+\varepsilon},u^{\mathsf T})$ for
$j\in A_0$ and $(t_j,x_j^{\mathsf T})$ for $j\in A_1\cup B$.
By the definition of the Lorentz inner product, there exist a matrix $V_\varepsilon$ such that
\[
 P_\varepsilon
 =V_\varepsilon\operatorname{diag}(1,-1,-1)V_\varepsilon^{\mathsf T}.
\] Hence, $P_\varepsilon\in\mathcal L_n^+$.
By taking the limit $\varepsilon\rightarrow0$, we have
\[
R_{n,r}(P_\varepsilon)\longrightarrow R_{n,r}(P).
\]
Let $D_{q,r}$ denote the supremum of $R_{n,r}(P)$ over all
configurations described above. Then,
\[
D_{q,r}\le C_{2q+2r+1,r}.
\]
\begin{lemma}\label{lem:cw-insert}
For integers $r\ge1$ and $q\ge2$, we have
\[D_{q+1,r}\ge2^{r+1}D_{q,r}.\]
\end{lemma}
\begin{proof}
Fix any configuration in the definition of $D_{q,r}$ with
$p=q+2r+1$ positive vertices and $q$ negative vertices.
Let $P$ be its Lorentz Gram matrix and $R=R_{n,r}(P)$,
where $n=p+q$. Retaining the old labels, we insert a positive vertex
$\iota_+$ between $r-1$ and $r$ and add one
negative vertex. For $0<\varepsilon<1$, assign the respective vectors
$(1,(1-\varepsilon^2)u)$ and $(1,(1-\varepsilon)u)$ to the new positive vertex and the new negative vertex, respectively.
We denote the corresponding ratio by $R'$ and scale the vector $(1,(1-\varepsilon^2)u)$ at the new positive vertex
and the vector $(1,(1-\varepsilon)u)$ at the new negative vertex to
Lorentz norm one. The resulting configuration is admissible in the
definition of $D_{q+1,r}$ and has the same ratio $R'$ as before scaling.

The old antiweb edges that become web edges are
$(i,r+i)$ for $0\le i<r$, while all old web edges persist. Let $N=\{r,\ldots,2r-1\}$.
In the cyclic order of the positive vertices, the $r$ vertices before $\iota_+$ form $A_0=\{0,\ldots,r-1\}$ and the
$r$ vertices after $\iota_+$ form $N=\{r,\ldots,2r-1\}$. The web neighbors of $\iota_+$ are precisely the vertices in $A_1\setminus N$.
\begin{figure}[htbp]
\centering
\begin{minipage}[t]{0.48\textwidth}
\centering
\begin{tikzpicture}[
  vertex/.style={
    circle,draw,fill=white,
    minimum size=5mm,inner sep=0pt
  }
]
  \path[use as bounding box]
    (-2,-2.65) rectangle (2,2.15);

  \node at (0,1.95) {Before insertion};

  \draw[gray,thin] (0,0) circle (1.4);

  \draw[very thick]
    (90:1.4) arc[
      start angle=90,
      end angle={90-720/7},
      radius=1.4
    ];

  \foreach \i in {0,...,6}{
    \node[vertex] at ({90-360*\i/7}:1.4) {$\i$};
  }
  \node at (0,-2.20) {$d_7(0,2)=2,\ (0,2)\in AW_7^2$};
\end{tikzpicture}
\end{minipage}
\hfill
\begin{minipage}[t]{0.48\textwidth}
\centering
\begin{tikzpicture}[
  vertex/.style={
    circle,draw,fill=white,
    minimum size=5mm,inner sep=0pt
  },
  newvertex/.style={
    vertex,double,double distance=0.7pt
  }
]
  \path[use as bounding box]
    (-2,-2.65) rectangle (2,2.15);

  \node at (0,1.95) {After insertion};

  \draw[gray,thin] (0,0) circle (1.4);

  \draw[very thick]
    (90:1.4) arc[
      start angle=90,
      end angle={90-720/7},
      radius=1.4
    ];

  \foreach \i in {0,...,6}{
    \node[vertex] at ({90-360*\i/7}:1.4) {$\i$};
  }

  \node[newvertex] at ({90-540/7}:1.4) {$\iota_+$};
  \node at (0,-2.20) {$d_{\mathrm{new}}(0,2)=3,\ (0,2)\in W_8^2$};
\end{tikzpicture}
\end{minipage}

\caption{Insertion of a positive vertex for $r=2$ and $p=7$. Here $d_{\mathrm{new}}$ is the cyclic distance after insertion.}
\label{fig:cw-insertion}
\end{figure}
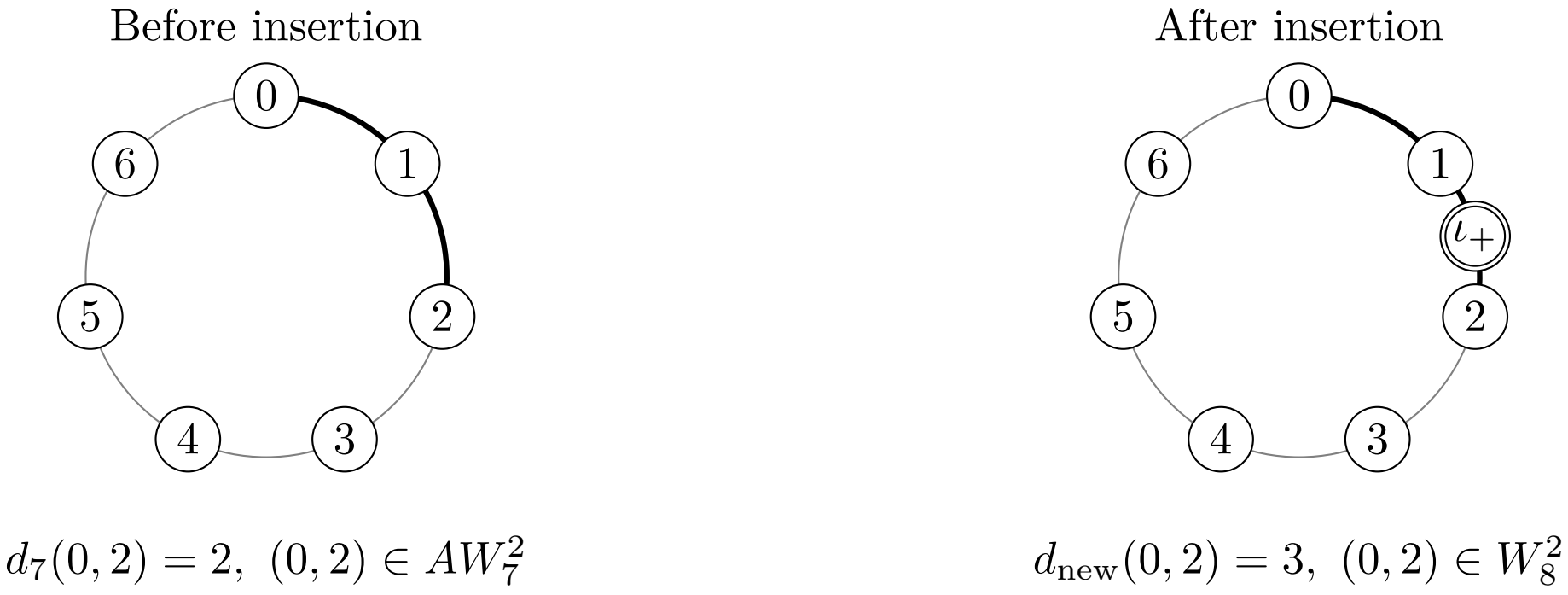
For $j\in A_1\cup B$, let $L_j(s)=t_j-(1-s)u\cdot x_j$
with $L_j(0)=\ell_j>0$. The new web edges contribute
$\prod_{j\in N}\ell_j\prod_{j\in A_1\setminus N}L_j(\varepsilon^2)$.
The new negative diagonal entry equals $\varepsilon(2-\varepsilon)$
and its cross entries at $A_0$ and $\iota_+$ equal $\varepsilon$
and $\varepsilon(1+\varepsilon-\varepsilon^2)$, respectively.
Substituting these entries into \eqref{cw:ratio}, we obtain
\begin{equation}\label{cw:multiplier}
 \frac{R'}R=
 \frac{(2-\varepsilon)^{r+1}}{1+\varepsilon-\varepsilon^2}
 \prod_{j\in N}\frac{\ell_j}{L_j(\varepsilon)}
 \prod_{j\in A_1\setminus N}\frac{L_j(\varepsilon^2)}{L_j(\varepsilon)}
 \prod_{b\in B}\frac{L_b(\varepsilon)}{L_b(\varepsilon^2)} .
\end{equation}
Hence,
\begin{equation}\label{cw:ordered-limit}
 \lim_{\varepsilon\rightarrow0} R'/R=2^{r+1}.
\end{equation}
Since $D_{q+1,r}\ge R'$ for each $\varepsilon$, the claim is proved by taking limit
and supremum.
\end{proof}

\begin{proof}[Proof of Theorem~\ref{thm:cw-uniform}]
For $q=2$, we have $p=2r+3$. Assign $(1,\mathbf{0})$ to both
negative vertices and $(1,y_i)$ to each positive vertex. Set $y_i=u$ for $i\in A_0$ and $y_i=-u$ for
$r+2\le i\le 2r$ where $u=(1,0)$. Since $0,r-1\in A_0$, we have $y_0=y_{r-1}=(1,0)$.
Assign the other four directions by
\[
\begin{aligned}
 y_{r+1}  &=\left(\cos\frac{4\pi}{5},\,\sin\frac{4\pi}{5}\right),
 & y_{2r+2}&=\left(\cos\frac{8\pi}{5},\,\sin\frac{8\pi}{5}\right),\\
 y_r      &=\left(\cos\frac{12\pi}{5},\,\sin\frac{12\pi}{5}\right),
 & y_{2r+1}&=\left(\cos\frac{16\pi}{5},\,\sin\frac{16\pi}{5}\right).
\end{aligned}
\]
In the sequence
\[
 0,\quad r+1,\quad 2r+2,\quad r,\quad 2r+1,\quad r-1,
\]
each successive label differs from the preceding one by $r+1$
modulo $p=2r+3$. Thus, each consecutive pair is a web edge.
The corresponding directions differ in angle by $4\pi/5$ modulo
$2\pi$, and each of the five edges contributes
\[
 1-\cos(4\pi/5)=1+\cos(\pi/5)=\Theta.
\]
Their product is $\Theta^5$. Each vertex $j$ with
$r+2\le j\le 2r$ has its two web neighbors $j-r-1$ and $j-r-2$
in $A_0$. Thus, each of the remaining $2(r-1)$ edges contributes
$1-(-u)\cdot u=2$.

For $i\in A_1$, we replace $(1,y_i)$ by $(1,\rho y_i)$ where $0<\rho<1$
and use diagonal scaling to them such that the Lorentz norm of the resulting vectors equal to one. The resulting configurations are
admissible for $D_{2,r}$, and their ratios tend to
$\Theta^5\,2^{2(r-1)}$ as $\rho\rightarrow1$. Hence
$D_{2,r}\ge4^{r-1}\Theta^5$.
By repeated application of Lemma~\ref{lem:cw-insert}, we obtain
\[
 C_{n,r}\ge D_{q,r}\ge
 2^{(q-2)(r+1)}4^{r-1}\Theta^5=2^{q(r+1)-4}\Theta^5.
\]
Raising this bound to the power $1/[q(r+1)]$ yields \eqref{cw:uniform}.
\end{proof}

Moreover, another lower bound can be given by a regular-polygon construction.
\begin{proposition}\label{prop:cw-poly}
For integers $q\ge2$ and $r\ge1$ with $p=q+2r+1$ and
$n=p+q$, the following lower bound holds:
\begin{equation}\label{cw:poly}
C_{n,r}\ge L_{p,r}^{\rm poly}:=
\left(
\frac{p}
{2^{\frac{p-1}{2}}\prod\limits_{d=1}^r(1-\cos(2\pi d/p))}
\right)^p.
\end{equation}
\end{proposition}

\begin{proof}
Let $w_a=\mathbf{0}$ for $1\le a<q$ in \eqref{cw:full-sphere}.
Set
$y_j=e^{2\pi\mathrm i j/p}$ for $0\le j<p$, with indices read modulo $p$.
Since $1-|w_a|^2=1-w_a\cdot w_b=1-y_j\cdot w_a=1$, by \eqref{cw:full-sphere} we get
\[
 \Phi_{p,q,r}(w;y)=\prod_{ij\in W_p^r}(1-y_i\cdot y_j).
\]

To evaluate this product, we differentiate
$X^p-1=(X-y_i)\prod_{j\ne i}(X-y_j)$ with respect to $X$
and set $X=y_i$. Since $|y_i|=1$, we obtain
\[
 \prod_{j\ne i}(y_i-y_j)=p\,y_i^{p-1},
 \qquad
 \prod_{j\ne i}|y_i-y_j|=p.
\]
Since $1-y_i\cdot y_j=|y_i-y_j|^2/2$,
\[
 \prod_{0\le i<j<p}(1-y_i\cdot y_j)
 =\frac{\prod_{0\le i<j<p}|y_i-y_j|^2}{2^{p(p-1)/2}}
 =\frac{p^p}{2^{p(p-1)/2}}.
\]

The pairs omitted from $W_p^r$ are precisely those at cyclic
distances $d=1,\ldots,r$. Since $d<p/2$ and each
has the inner product $y_j\cdot y_{j+d}=\cos(2\pi d/p)$, we have that for each such $d$, the $p$ pairs
$\{j,j+d\}$ ($0\le j<p$) are distinct. Thus, we obtain
\[
 \Phi_{p,q,r}(w;y)
 =\frac{\displaystyle\prod_{0\le i<j<p}(1-y_i\cdot y_j)}
         {\displaystyle\prod_{d=1}^{r}\prod_{j=0}^{p-1}
                    (1-y_j\cdot y_{j+d})}=\left(
    \frac{p}{2^{\frac{p-1}{2}}\displaystyle\prod_{d=1}^{r}
                    (1-\cos(2\pi d/p))}
   \right)^p.
\]
For the matrices $P_\rho\in\mathcal L_n^+$ obtained by replacing
each $y_j$ by $\rho y_j$, we have
\[
 C_{n,r}\ge\lim_{\rho\rightarrow1}R_{n,r}(P_\rho)
 =\Phi_{p,q,r}(w;y)=L_{p,r}^{\rm poly},
\]
which proves \eqref{cw:poly}.
\end{proof}

\begin{proof}[Proof of Theorem~\ref{thm:lower-cwnr}]
Combining the lower bounds in \eqref{cw:uniform} and \eqref{cw:poly} yields
\[C_{n,r}\ge\max\{2^{q(r+1)-4}\Theta^5,L_{p,r}^{\rm poly}\}.\]
For $p=5$ and $r=1$, both bounds equal $\Theta^5=C_{7,1}$ by
Theorem~\ref{thm:cw7}.
\end{proof}

\paragraph{Use of AI.}
We used OpenAI's ChatGPT-6 Astra and ChatGPT-6.2 Astra to assist with calculations and explore
ideas for some of the proofs. In the proofs of two hypermetric type and pure clique--web type, we chose the method of reduction and completed the proof with the help of ChatGPT-6.2 Astra. We proposed the recursive
strategy and applied it in the proof of Theorem~\ref{thm:intro-second} with the assistance of ChatGPT-6.2 Astra. Motivated by the bounds we obtained for the two hypermetric families and numerical search with ChatGPT-6 Astra,
we formulated Conjecture~\ref{conj:hypermetric-intro}. The equivalent form of Conjecture~\ref{conj:hypermetric-intro} and an upper bound in Theorem~\ref{uw:thm:main} are proved with the calculation in ChatGPT-6.3 Astra. We independently checked the calculations and proofs
and take full responsibility for the content of this paper.


\clearpage
\begin{thebibliography}{99}
\bibitem{AHK18}
K. Adiprasito, J. Huh and E. Katz,
\emph{Hodge theory for combinatorial geometries},
Ann. Math. (2) \textbf{188} (2018), no.~2, 381--452.

\bibitem{ALOV24}
N. Anari, K. Liu, S. Oveis Gharan and C. Vinzant,
\emph{Log-concave polynomials III: Mason's ultra-log-concavity conjecture for independent sets of matroids},
Proc. Amer. Math. Soc. \textbf{152} (2024), no.~5, 1969--1981.

\bibitem{AOV21}
N. Anari, S. Oveis Gharan and C. Vinzant,
\emph{Log-concave polynomials, I: Entropy and a deterministic approximation algorithm for counting bases of matroids},
Duke Math. J. \textbf{170} (2021), no.~16, 3459--3504.

\bibitem{BK}
L. Baldi and M. Kummer,
\emph{A note on bounded ratios},
arXiv:2609.03934v1 [math.CO], 2026.

\bibitem{BRS}
A. Bathija, P. Rohatgi and D. Soskin,
\emph{Bounded ratios for Lorentzian polynomials},
arXiv:2609.05341v3 [math.CO], 14 September 2026.

\bibitem{BF08}
A. Boocher and B. Froehle,
\emph{On generators of bounded ratios of minors for totally positive matrices},
Linear Algebra Appl. \textbf{428} (2008), no.~7, 1664--1684.

\bibitem{BH}
P. Br\"and\'en and J. Huh,
\emph{Lorentzian polynomials},
Ann. Math. (2) \textbf{192} (2020), no.~3, 821--891.

\bibitem{BL26}
P. Br\"and\'en and J. Leake,
\emph{Lorentzian polynomials on cones},
Forum Math. Sigma \textbf{14} (2026), e16, 34 pp.

\bibitem{CCFS}
V. Calvo Cortes, H. Frost and B. Sturmfels,
\emph{Kinematic stratifications},
Discrete Comput. Geom. \textbf{76} (2026), 2184--2206.

\bibitem{CGLWW26}
D. Chen, B. Gan, I. Liu, Z. Wang and C. Wu,
\emph{Bounded ratios of Lorentzian polynomials I: The ternary theory and optimal bounding constants},
arXiv:2609.06145v3 [math.CO], 2026.

\bibitem{CGLWW26II}
D. Chen, B. Gan, I. Liu, Z. Wang and C. Wu,
\emph{Bounded ratios of Lorentzian polynomials II: The complete quadratic local-to-global classification},
arXiv:2609.07098v1 [math.CO], 2026.

\bibitem{DL}
M. M. Deza and M. Laurent,
\emph{Geometry of Cuts and Metrics},
Algorithms and Combinatorics, vol.~15,
Springer-Verlag, Berlin, 1997.

\bibitem{FGJ03}
S. M. Fallat, M. I. Gekhtman and C. R. Johnson,
\emph{Multiplicative principal-minor inequalities for totally nonnegative matrices},
Adv. Appl. Math. \textbf{30} (2003), no.~3, 442--470.

\bibitem{FJ00}
S. M. Fallat and C. R. Johnson,
\emph{Determinantal inequalities: ancient history and recent advances},
in \emph{Algebra and its Applications}, Contemp. Math., vol.~259,
Amer. Math. Soc., Providence, RI, 2000, pp.~199--212.

\bibitem{Farouki}
R. T. Farouki,
\emph{The Bernstein polynomial basis: A centennial retrospective},
Comput. Aided Geom. Design \textbf{29} (2012), 379--419.

\bibitem{GGS26}
M. Gekhtman, Z. Greenberg and D. Soskin,
\emph{Multiplicative inequalities in cluster algebras of finite type},
Algebr. Comb. \textbf{9} (2026), no.~1, 51--74.

\bibitem{HJ08}
H. T. Hall and C. R. Johnson,
\emph{Bounded ratios of products of principal minors of positive definite matrices},
arXiv:0806.2645v1 [math.CO], 2008.

\bibitem{HHSw}
D. Huang, J. Huh, D. Soskin and B. Wang,
\emph{Bounded ratios for Lorentzian matrices},
Commun. Amer. Math. Soc. to appear.

\bibitem{HK12}
J. Huh and E. Katz,
\emph{Log-concavity of characteristic polynomials and the Bergman fan of matroids},
Math. Ann. \textbf{354} (2012), no.~3, 1103--1116.


\bibitem{Lopez14}
R. L\'opez,
\emph{Differential geometry of curves and surfaces in Lorentz-Minkowski space},
Int. Electron. J. Geom. \textbf{7} (2014), no.~1, 44--107.

\bibitem{Schneider}
R. Schneider,
\emph{Convex Bodies: The Brunn--Minkowski Theory}, 2nd ed.,
Encyclopedia of Mathematics and its Applications, vol.~151,
Cambridge University Press, Cambridge, 2014.

\bibitem{SvH19}
Y. Shenfeld and R. van Handel,
\emph{Mixed volumes and the Bochner method},
Proc. Amer. Math. Soc. \textbf{147} (2019), no.~12, 5385--5402.

\bibitem{SG25}
D. Soskin and M. Gekhtman,
\emph{On bounded ratios of minors of totally positive matrices},
Linear Algebra Appl. \textbf{715} (2025), 46--67.

\bibitem{Yu15}
J. Yu,
\emph{Tropicalizing the positive semidefinite cone},
Proc. Amer. Math. Soc. \textbf{143} (2015), no.~5, 1891--1895.

\end{thebibliography}
\end{document}